\documentclass[11pt]{article}
\usepackage[T1]{fontenc}
\usepackage{lmodern,amsmath,amssymb,amsthm}
\usepackage[margin=30mm]{geometry}
\usepackage{microtype}
\usepackage[hidelinks]{hyperref}
\hypersetup{pdftitle={The Erdős–Pósa property of long cycles},
pdfauthor={On-Hei Solomon Lo and Fuhong Ma},
pdfsubject={An exact transversal bound for sufficiently large cycle lengths},
pdfkeywords={long cycles, vertex transversals, Erdős–Pósa property},bookmarksnumbered=true}
\newtheorem{theorem}{Theorem}[section]
\newtheorem{conjecture}[theorem]{Conjecture}
\newtheorem{lemma}[theorem]{Lemma}
\newtheorem{proposition}[theorem]{Proposition}
\newtheorem{corollary}[theorem]{Corollary}
\title{The Erd\H{o}s--P\'osa property of long cycles}
\author{On-Hei Solomon Lo\thanks{School of Mathematical Sciences, Key Laboratory of Intelligent Computing and Applications (Tongji University), Ministry of Education, Tongji University, Shanghai 200092, China.}
\and
Fuhong Ma\thanks{Corresponding author. School of Mathematics and Statistics, Shandong University of Technology, Zibo 255000, China. Email: mafuhongsdnu@163.com}}
\date{}
\begin{document}
\maketitle
\begin{abstract}
For an integer $\ell\ge3$, a cycle is long if it has at least $\ell$ edges.
Birmel\'e conjectured that in every graph without two vertex-disjoint long cycles, some set of at
most $\ell$ vertices intersects every long cycle. We prove this conjecture for all sufficiently
large $\ell$. The complete graph on $2\ell-1$ vertices shows that the bound is sharp.
\end{abstract}

\section{Introduction}\label{sec:intro}
All graphs in this paper are finite, and they are simple unless explicitly described as multigraphs.
A cycle is \emph{long} if it has length at least a fixed integer $\ell\ge3$.
A \emph{transversal} of the long cycles of a graph $G$ is a set of vertices meeting each long
cycle. Write $\tau_\ell(G)$ for its minimum possible size. Disjoint cycles are vertex-disjoint.

Erd\H{o}s and P\'osa~\cite{cEP} proved that, for every positive integer $k$, every graph either contains $k$ vertex-disjoint cycles or has a set of $O(k\log k)$ vertices meeting every cycle. They also showed that this bound is optimal up to a constant factor. For a graph $G$ with no $k$ disjoint cycles of length at least $\ell$, a result of Thomassen~\cite{cThomassen} bounds $\tau_\ell(G)$ in terms of $k$ and $\ell$. Birmel\'e, Bondy and Reed~\cite{cBBR} obtained the polynomial bound $O(\ell k^2)$, using the case $k=2$ as the base of their induction. Fiorini and Herinckx~\cite{cFH} improved the bound to $O(\ell k\log k)$, and Mousset, Noever, \v{S}kori\'c and Weissenberger~\cite{cMNSW} proved the bound $O(k\ell+k\log k)$, which is optimal up to a constant factor.

For $k=2$, the bound of Birmel\'e, Bondy and Reed is already linear in $\ell$. The question is how large $\tau_\ell(G)$ can be in this case. The complete graph on $2\ell-1$ vertices has no two disjoint long cycles. Deleting $\ell-1$
vertices leaves a copy of $K_\ell$, while deleting $\ell$ vertices leaves fewer than $\ell$
vertices. Thus $\tau_\ell(K_{2\ell-1})=\ell$. Bondy~\cite{cBondy}
attributes the following conjecture to Birmel\'e. It also appears as Conjecture~1 of Birmel\'e,
Bondy and Reed~\cite{cBBR}.

% Attribution: Birmel\'e.
\begin{conjecture}\label{conj:birm}
If $G$ contains no two disjoint cycles of length at least $\ell$, then $\tau_\ell(G)\le\ell$.
\end{conjecture}

Lov\'asz's characterization~\cite{cLovasz} of graphs with no two vertex-disjoint cycles implies the conjecture for $\ell=3$. The cases $\ell=4$ and $\ell=5$ were proved by Birmel\'e, as noted in~\cite{cBBR}. For general $\ell$, Birmel\'e, Bondy and Reed~\cite{cBBR} established the upper bound $2\ell+3$, which was subsequently improved to $5\ell/3+29/2$ by Meierling, Rautenbach and Sasse~\cite{cMRS}, and then to $(3\ell+7)/2$ by Ma and Zu~\cite{cMZ}.

We prove that Birmel\'e's conjecture holds for all sufficiently large $\ell$.

\begin{theorem}\label{thm:main}
There is an integer $\ell_0$ such that for every integer $\ell\ge\ell_0$, every graph $G$ with no
two disjoint cycles of length at least $\ell$ satisfies $\tau_\ell(G)\le\ell$.
\end{theorem}

\subsection*{Proof overview}\label{sec:overview}\addcontentsline{toc}{subsection}{Proof overview}
Suppose that counterexamples exist for arbitrarily large $\ell$, and consider one such graph $G$.
Each of its long cycles meets every other long cycle. An $\ell$-cycle would therefore give a
transversal of size $\ell$ at once. Our first aim is to find a cycle of length $\ell$ or $\ell+1$
while prescribing a short path that it must contain. In a counterexample only length $\ell+1$ is
possible. By prescribing the path, we will use a shortest odd cycle to save the one
extra edge. Once this shows that the block containing the long cycles is bipartite, we again
prescribe a path to find an $(\ell+1)$-cycle whose vertex set is still a transversal after one vertex
is omitted.

\paragraph{A prescribed path and two consecutive lengths.}
Corollary~\ref{cor:f-geodesic} bounds the number of vertices needed to hit the long cycles of a
subgraph that meet a shortest path in that subgraph. Suppose many vertices are needed. On an
initial segment of the path we find many vertices with distinct neighbours outside the segment.
These neighbours form a free set for the bramble of cycles avoiding the segment. This means that
deleting fewer vertices than the size of the set leaves a chosen neighbour in the component
containing the surviving bramble members. A clique minor rooted at some of these neighbours gives
disjoint joins between vertices near opposite ends of the segment. Since the segment is a shortest
path, each join is at least as long as the portion between its ends. Alternating enough of these
joins with disjoint portions of the segment gives two disjoint long cycles. Consequently the
cycles meeting a shortest path have a transversal of size at most $\psi=o(\ell)$. We will also
need two disjoint paths between two prescribed sets of two vertices. Whenever such a linkage
exists and the pairing is not prescribed, we can choose the paths so that the cycles meeting their union
have a transversal of size at most $2\psi$. The proof contracts the component containing the
bramble members that avoid a first shortest path, applies Menger's theorem, and, if one of the two
new paths uses the contracted vertex, lifts its passage through the component along a shortest
path there.

Theorem~\ref{thm:forcing-length} gives an absolute $\varepsilon>0$ such that, for all sufficiently
large $\ell$, the following holds. If $G$ has no two disjoint long cycles and
$\tau_\ell(G)\ge(1-\varepsilon)\ell$, then every subpath $P$ of a long cycle with
$|V(P)|\le\varepsilon\ell$ lies on a cycle of length $\ell$ or $\ell+1$. To see how the length is
controlled, consider the limiting case in the proof, where $|V(P)|=o(\ell)$ and $\tau_\ell(G)\ge\ell-o(\ell)$. The long cycles avoiding $P$ have large transversal
number in a single block. Following the original cycle in each direction from $P$ gives a path
through $P$ between two vertices of this block. We can close it inside the block to obtain a cycle
of length $\ell+o(\ell)$. The shortest-path estimate is what controls this first excess. If a path
chosen to be shortest subject to a lower length threshold exceeded that threshold by too much, two
overlapping subpaths would have shortcuts. Combining the shortcuts would shorten the path while
respecting its threshold.

We now reserve an interval around $P$ and construct a chain of disjoint cycles along another part
of the cycle. Each cycle in the chain can be traversed along either of two arcs. On an even cycle
the difference between the two arc lengths is even. On an odd cycle it is odd, so we place the odd
cycles in pairs and switch both members of a pair together. We choose the entry and exit vertices
to prescribe these differences one group at a time. If the preceding groups realize every even
loss from $0$ to $w$, a new group with even loss at most $w+2$ extends the interval without
leaving a gap. In this way we can shorten the chain by every even number in an interval of length
proportional to $\ell$. At one end a fixed subpath crosses $P$ between the two reserved portions,
so every choice of arcs preserves $P$. Disjoint attachments allow us to close the chain through a
block in which the long cycles still have large transversal number. With all longer arcs chosen,
the resulting cycle has length $\ell+s$, where $s=o(\ell)$. Switching arcs removes the largest
even integer at most $s$. The resulting cycle contains $P$ and has one of the two required
lengths.

\paragraph{The bipartite reduction.}
Suppose now that $G$ is the block containing all the long cycles of a counterexample. The
prescribed-path theorem yields an $(\ell+1)$-cycle, so $\tau_\ell(G)=\ell+1$. More precisely, for
a sufficiently small absolute constant $c_1>0$, suppose $|V(P)|+|Z|\le c_1\ell$ and $P$ is a subpath of a long cycle in $G-Z$. Since $\tau_\ell(G-Z)\ge\tau_\ell(G)-|Z|$, the prescribed-path theorem still gives an $(\ell+1)$-cycle through $P$ in $G-Z$. The equality
for $\tau_\ell(G)$ explains why we can prescribe the ends of an arc on a short cycle $R$. If $S$ is a separator and $M$ is the component of $G-S$ containing the surviving long cycles, then $|V(C)\setminus V(M)|\le |S|$ for every $(\ell+1)$-cycle $C$. Indeed, $S\cup(V(C)\cap V(M))$ meets every long cycle. Take a maximum family of disjoint paths attaching $R$ to the block containing the
long cycles outside $R$. Given two attached vertices, a long path inside the block closes either
arc between them into a long cycle avoiding the interior of the other arc. We may therefore delete
that interior and extend the chosen arc to an $(\ell+1)$-cycle. If the family had only $q<|V(R)|$
members, a separator of size $q$ would separate the surviving vertices of $R$ from the surviving
vertices of the block. Choose an unattached vertex and a gap between consecutive attachments whose
interior misses it. The complementary arc contains all $q$ attachment vertices and the chosen
vertex. Extending this arc to an $(\ell+1)$-cycle contradicts the separator bound. Thus every
vertex of $R$ has an attachment, and all these paths may be chosen disjointly.

If $G$ contained an odd cycle, take a shortest one $O$. Two shortest paths cover its vertices. The
cycles meeting $O$ therefore have a transversal of size at most $2\psi$, and the bound on a path
outside a block of large transversal number gives $|V(O)|\le6\psi=o(\ell)$. We may consequently
prescribe two attachment vertices that divide $O$ into arcs of lengths $j+1$ and $j$. Extend the longer arc to an $(\ell+1)$-cycle avoiding the internal vertices of the shorter arc. Replacing the
longer arc by the shorter one now gives an $\ell$-cycle, a contradiction. We have proved that $G$
is bipartite. Its $(\ell+1)$-cycle then shows that $\ell$ is odd.

For the rest of the proof, consider a vertex $x$ on an $(\ell+1)$-cycle $C$. A long cycle meeting $C$ only at $x$ must use two distinct neighbours of $x$ outside $C$. Thus $V(C)\setminus\{x\}$ is the desired transversal whenever $|N_G(x)\setminus V(C)|\le1$. It suffices to find a short cycle
$R$ containing $x$ and all but at most two of its neighbours. For an edge $e$ of $R$ incident with
$x$, Lemma~\ref{lem:forcing-small} extends $R-e$ to an $(\ell+1)$-cycle. The path replacing $e$
supplies a further neighbour of $x$. We also need a complementary extension for the dense case.
Restrict the edges at the internal vertices of the prescribed path and subdivide one of its edges.
If the modified graph had no two disjoint long cycles, the prescribed-path theorem there would
give either an $\ell$-cycle in the original graph after suppression or a transversal of size at
most $\ell$. Thus the modified graph has two disjoint long cycles. Suppressing the new vertex
gives an $(\ell-1)$-cycle through $R-e$ disjoint from a long cycle in $G$.

\paragraph{Connectivity and the dense case.}
Write $k=\kappa(G)$ and $n=|V(G)|$. Lemmas~\ref{lem:c-minconnect} and~\ref{lem:c-order} show that
$k$ grows faster than every fixed power of $\log n$. Lemma~\ref{lem:sparse-linkage} also bounds
the total order of disjoint paths joining $h\le k'/100$ prescribed pairs in a $k'$-connected
subgraph by $O(h+\ell h/k')$. This length bound comes from excluding two disjoint long cycles. If
$k$ is a positive fraction of $\ell$, then $n=O(\ell)$, so $k$ is linear in $n$. In this case
Section~\ref{sec:dense} constructs a path of logarithmic order that can absorb any unused pair of
vertices from opposite bipartition classes, keeping its ends and all its original vertices. Two
local exchanges release one vertex of each class, and two matchings on a short cycle put both
back. Place this path on an $(\ell-1)$-cycle disjoint from a long cycle $D$. If a vertex of each
class lies outside both cycles, absorption extends the first cycle to length $\ell+1$ while
avoiding $D$. If $D$ is too long to guarantee such a pair, split it into two paths and close them
through two disjoint portions of the absorbing path, each of which contains a neighbour of every
vertex. Both cases give two disjoint long cycles. Thus $k=o(\ell)$.

\paragraph{A short cycle through a neighbourhood.}
Lemma~\ref{lem:c-balanced} now finds a vertex of degree exactly $k$. To do so, it bounds the
number of vertices outside the component containing the long cycles after deletion of a small
separator. The counting argument uses pairs of neighbours with few common neighbours. Each such
pair can receive only bounded total weight from the vertices at which it is counted. For a minimum
separator the vertices left outside the component containing the long cycles belong to one
bipartition class. A vertex there has all its neighbours in the separator and hence has degree
$k$. The same estimates will control deletions from random induced subgraphs. Fix $x$ with $d_G(x)=k$. The construction in Proposition~\ref{prop:tour-order} covers $N_G(x)$ by
disjoint paths of total order $O(k)$, possibly setting aside a dense part for the final closure.
Each end has its own set of unused neighbours, called its buffer. The construction gives
$n=\Omega(k^2)$, which together with the order bound of Lemma~\ref{lem:sparse-order} yields
$k=O(\ell^{3/4})$. For $h$ at most a sufficiently small fixed multiple of $k$, the closing
construction of Corollary~\ref{cor:cover-reserve} adds $O(k+\ell h/k)$ vertices. It therefore
suffices to reduce $h$ to a small fraction of $k$ while keeping the vertices already used a small
fraction of $\ell$.

To reduce the number of paths, Section~\ref{sec:sampling} proves minimum-degree and
large-component estimates for random induced subgraphs. They hold for every permitted deletion set
in the same sample, including sets chosen after earlier joins. In Section~\ref{sec:join} we
first make all available short joins. Orient the remaining paths and divide them into a fixed
number of equal layers, apart from a bounded number of paths set aside. For each pair of
consecutive layers use a separate random vertex class. After setting aside $o(k)$ ends on each
side, build a small clique minor in that class near each remaining exit of the earlier layer and
entrance of the next one. Each minor lies in a ball of logarithmic radius about a vertex of the
corresponding buffer. The short joins already made ensure that these balls are disjoint.

For a sufficiently large fixed integer $r$, each model has $r+1$ branches. One branch provides
the attachment to the path end, and each of the other $r$ branches provides a terminal. The large-component estimate and Menger's theorem give disjoint connections
between the two sets of terminals, leaving only $O(\sqrt{k})$ terminals unlinked on either side
among the selected minors. To bound their total order, merge connections whose ends lie in the
same minor until their number is at most the number of minors. The resulting paths contain all
vertices of the original connections. The merged paths lie outside the random sample $R_g$ from
which the closing reserve was chosen. The sample is highly connected, and every vertex outside it
has many neighbours in it. These properties allow us to divide the merged paths into a bounded
number of groups and apply Lemma~\ref{lem:sparse-closing} to each group. Thus their total order is
$O(\ell)$, a bound which also holds for the original connections. The original connections define
a bipartite multigraph on the minors. Completing it to an $r$-regular multigraph and averaging
over its perfect matchings gives a matching with few missing joins and total order $O(\ell/r)$ for
each pair of consecutive layers. Extending the selected connections to the actual path ends within
their clique models uses $O_r(k\log n)$ further vertices per layer pair, which is $o(\ell)$ for
fixed $r$. Every selected join goes forward one layer. At most one join enters each path and at
most one leaves it. The union is a path forest. With sufficiently many layers, the size of one
layer plus the few missed joins is a small fraction of $k$. Taking $r$ sufficiently large keeps
the total order small enough for the final closure. We obtain the required short cycle through $x$
and every neighbour of $x$, contradicting $\tau_\ell(G)=\ell+1$.

\subsection*{Organization of the paper}\addcontentsline{toc}{subsection}{Organization of the paper}
Section~\ref{sec:prelim} gives the notation and external results used in the proofs and establishes the free-set selection lemma.
Section~\ref{sec:prescribed} proves the prescribed-path theorem and reduces a putative
counterexample to one bipartite block. Section~\ref{sec:structure} bounds its connectivity and
order and supplies short linkages between prescribed pairs. Section~\ref{sec:dense} excludes
connectivity proportional to $\ell$. Section~\ref{sec:neighbourhood} finds a vertex of degree
equal to the connectivity and constructs a path cover of its neighbourhood.
Section~\ref{sec:layers} proves the sampling estimates needed to join that cover and completes the
proof of Theorem~\ref{thm:main}.

\section{Preliminaries}\label{sec:prelim}

If $J$ has no two disjoint long cycles and $S\subseteq V(J)$ satisfies $|S|<\tau_\ell(J)$, then $J-S$ contains a long cycle and all its long cycles lie in one component. This observation is the starting point for the bramble arguments below. We also collect the path, matching and sampling results used to construct cycles through prescribed vertices.
\subsection{Notation, transversals and separations}
The order of a graph $J$ is $|V(J)|$, also written $|J|$. The length of a path or cycle is its
number of edges. A single vertex is a path of length zero. The internal vertices of a path are its
vertices other than its ends. Paths and cycles called disjoint are vertex-disjoint. Paths with the
same two ends are internally disjoint if they have no other vertex in common. For vertices $u,v$
of a path $P$, write $P[u,v]$ for its subpath between them. The two subpaths of a cycle between
distinct vertices are its arcs. An $s$-cycle has length $s$. The total order of a path family is the sum of the orders of its members.

For $X\subseteq V(J)$, write $J[X]$ for the subgraph induced by $X$. For any vertex set $X$, put $J-X=J[V(J)\setminus X]$. A subgraph in a set expression stands for its vertex set. Thus
$J-H=J-V(H)$ for a subgraph $H$, and intersections of subgraphs in set expressions are
intersections of their vertex sets. We use $J-e$ to denote deletion of an edge. Write $N_J(v)$ for
the open neighbourhood of a vertex, $d_J(v)$ for its degree, $\delta(J)$ for the minimum degree,
and $N_J(X)=\bigcup_{v\in X}N_J(v)$. Subscripts are omitted when the graph is clear. Distance
between two nonempty sets is the minimum length of a path joining them, with value $\infty$ when
there is no such path. A ball of radius $r$ about $v$ is induced by the vertices at distance at
most $r$ from $v$.

A graph is $k$-connected if it has more than $k$ vertices and remains connected after fewer than
$k$ vertices are deleted. Its connectivity $\kappa(J)$ is the largest such $k$, with value zero
for a disconnected graph or a graph of order at most one. A separating set (or vertex cut) is a
vertex set whose deletion disconnects the graph. The order of a separating set is its cardinality.
A block is a maximal $2$-connected subgraph, a bridge with its two ends, or an isolated vertex.
The block-cut tree of a connected graph has a node for each block and each cutvertex, with an edge
recording each incidence of a cutvertex with a block. Two distinct blocks meet in at most one
vertex, and a vertex shared by two blocks is a cutvertex.

An $A$--$B$ path has one end in $A$ and the other in $B$. For an unrestricted connection we may
trim at terminal contacts so that its interior avoids $A\cup B$. A common terminal gives a path of
length zero. An $A$--$B$ separator is a vertex set whose deletion leaves no path between the
surviving terminals in $A$ and $B$. A linkage consists of vertex-disjoint paths between terminals.
We specify when the pairing is prescribed.

For a family $\mathcal B$ of nonempty vertex sets in $J$, let $\mathfrak{o}(\mathcal B)$ be the
minimum size of a set meeting every member, with $\mathfrak{o}(\varnothing)=0$. For any vertex set $U$, put $\mathcal B(U)=\{D\in\mathcal B:D\cap U\ne\varnothing\}$, $\mathcal B[U]=\{D\in\mathcal B:D\subseteq U\}$, and $\mathcal B-U=\{D\in\mathcal B:D\cap U=\varnothing\}$.
We apply the same notation to cycles using their vertex sets. The families $\mathcal B(U)$ and $\mathcal B-U$ partition
$\mathcal B$, and $U$ itself is a transversal of $\mathcal B(U)$. If $\mathcal L$ is the family of
long cycles, then $\mathfrak{o}(\mathcal L)=\tau_\ell(J)$. Taking a transversal of each part of
the partition and forming their union gives
\[
\mathfrak{o}(\mathcal B-U)\ge\mathfrak{o}(\mathcal B)-\mathfrak{o}(\mathcal B(U))\ge\mathfrak{o}(\mathcal B)-|U|.
\]

The following observation lets us restrict a pairwise intersecting family of cycles to a single block without decreasing its transversal number.

\begin{lemma}\label{lem:cycle-block}
	Let $J$ be a graph and let $\mathcal C$ be a nonempty family of pairwise intersecting cycles in $J$. Then some block of $J$ contains a subfamily $\mathcal C'\subseteq\mathcal C$ with $\mathfrak{o}(\mathcal C')=\mathfrak{o}(\mathcal C)$. Moreover, if $\mathfrak{o}(\mathcal C)>1$, we may take $\mathcal C'=\mathcal C$.
\end{lemma}
\begin{proof}
	If all cycles in $\mathcal C$ lie in the same block, we are done. Otherwise, let $C_1,C_2\in\mathcal C$ lie in distinct blocks. Since they intersect, they share a unique cutvertex $v$, and $C_1-v$ and $C_2-v$ lie in distinct components of $J-v$. As every cycle in $\mathcal C$ meets both $C_1$ and $C_2$, it must contain $v$. Thus $\mathfrak{o}(\mathcal C)=1$, and we may take $\mathcal C'=\{C_1\}$.
\end{proof}

\subsection{Paths, matchings and circumference}
We use two forms of Menger's theorem. When joining two sets of terminals, we allow the separator to contain terminals. When joining two specified vertices, the paths may share their ends.
\begin{theorem}[Menger {\cite{cBM}}]\label{tool:menger}
For $A,B\subseteq V(J)$ the maximum number of disjoint $A$--$B$ paths equals the minimum size of
an $A$--$B$ separator, allowing terminals in the separator. For nonadjacent distinct vertices
$s,t$, the maximum number of internally disjoint $s$--$t$ paths equals the minimum size of an
$s$--$t$ separator disjoint from $\{s,t\}$.
\end{theorem}
We also use the fan version of Menger's theorem. Let $J$ be a $k$-connected graph, let $W\subseteq V(J)$ and $v\in V(J)\setminus W$, and let $1\le j\le\min\{k,|W|\}$. Then there exist $j$ paths from $v$ to distinct vertices of $W$, pairwise disjoint except at $v$ and with no internal vertices in $W$. To see this, add a new vertex $w$ adjacent to every vertex of $W$. By the $k$-connectivity of $J$ and the assumption $|W|\ge j$, no set of fewer than $j$ vertices disjoint from $\{v,w\}$ separates $v$ from $w$. Theorem~\ref{tool:menger} therefore gives $j$ internally disjoint $v$--$w$ paths. Traversing each of these paths from $v$ to its first vertex in $W$ yields the desired paths.

For a vertex set $A$, an $A$-path is a path with two distinct ends in $A$ and no internal vertex in $A$. Gallai's theorem will be used to show that, if there are few disjoint $A$-paths, a small deletion leaves the surviving vertices of $A$ in different components.
\begin{theorem}[Gallai {\cite{cGallai}}]\label{tool:gallai}
If a graph contains at most $r$ vertex-disjoint $A$-paths, there is a set of at most $2r$ vertices
meeting every $A$-path.
\end{theorem}

In the final construction, paths between two layers define the edges of a bipartite multigraph. The following consequence of Hall's theorem lets us choose many of these paths with distinct ends and small total order.

\begin{theorem}[Hall {\cite{cBM}}]\label{tool:hall}
A bipartite graph with classes $A,B$ has a matching covering $A$ if and only if $|N(S)|\ge |S|$
for every $S\subseteq A$. In particular, for every positive integer $r$, the edges of an $r$-regular bipartite multigraph with equally large classes can be partitioned into $r$ perfect matchings.
\end{theorem}

For some joins we also need to prescribe which terminals are paired. A graph is $h$-linked if it has at least $2h$ vertices and, for every pairing of $2h$ distinct vertices, there are $h$ disjoint paths joining the prescribed pairs.
\begin{theorem}[Bollob\'as and Thomason {\cite{BollobasThomasonLinked}}]\label{tool:linked}
Every $22h$-connected graph is $h$-linked, for every integer $h\ge1$.
\end{theorem}

To bound the order of a counterexample, we construct a spanning $3$-connected subgraph whose maximum degree we can bound in terms of $\ell$. The next theorem converts an upper bound on the lengths of its cycles into an upper bound on its order.

% Source: Jackson and Wormald, Theorem 1(a) (cJW).
\begin{theorem}[Jackson and Wormald {\cite{cJW}}]\label{tool:jackson-wormald}
Let $F$ be a $3$-connected graph on $n$ vertices with maximum degree at most $d$. Every edge of
$F$ lies on a cycle of length at least
\[
1+\tfrac12 n^{\log 2/\log(6d^2)}.
\]
\end{theorem}

\subsection{Brambles, treewidth and clique minors}
We use a bramble to keep track of the part of the graph containing the long cycles that survive a deletion. Free sets specify vertices from which we can reach that part.

Two vertex sets \emph{touch} if they intersect or there is an edge with one end in each set. A \emph{bramble} $\mathcal B$ in a graph $J$ is a family of nonempty connected vertex sets of $J$ that pairwise touch. Its order is $\mathfrak{o}(\mathcal B)$. For $S\subseteq V(J)$ with $|S|<\mathfrak{o}(\mathcal B)$, the family $\mathcal B-S$ is nonempty. Its members still touch pairwise in $J-S$, so they lie in a single component. Write $K_{\mathcal B}(S)$ for the vertex set of this component. A set $Z\subseteq V(J)$ with $|Z|\le\mathfrak{o}(\mathcal B)$ is \emph{free} for $\mathcal B$ if $Z\cap K_{\mathcal B}(S)\ne\varnothing$ for every $S\subseteq V(J)$ with $|S|<|Z|$. In a graph with no two vertex-disjoint long cycles, the vertex sets of all long cycles form a bramble.

A minor of a graph is obtained by deleting vertices and edges and contracting edges, with loops deleted and parallel edges replaced by single edges. A $K_t$-model in a graph consists of $t$ pairwise disjoint nonempty connected vertex sets, called branch sets, such that every two branch sets are joined by an edge. A $K_t$-model is rooted at a set $Z$ of $t$ vertices if each branch set contains exactly one vertex of $Z$. Two models are disjoint if every branch set of one is disjoint from every branch set of the other. Every cycle in a minor lifts to a cycle of at least the same length in the original graph. Indeed, choose an edge between the corresponding branch sets for each edge of the cycle and, within each branch set, join the ends of the two chosen edges by a path, possibly of length zero. Moreover, vertex-disjoint cycles in the minor lift to vertex-disjoint cycles in the original graph, since they use disjoint branch sets. Consequently, the property of having no two vertex-disjoint long cycles is preserved under taking minors.

A tree decomposition of $J$ assigns a bag $X_u\subseteq V(J)$ to each vertex $u$ of a tree. Every
graph vertex belongs to bags forming a nonempty subtree, and the ends of every edge occur together
in some bag. The treewidth $\operatorname{tw}(J)$ is the minimum possible value of
$\max_u|X_u|-1$. The $g\times g$ grid is the graph with vertex set $\{1,\ldots,g\}^2$ in which two vertices are adjacent if and only if their coordinates agree in one position and differ by one in the other.

% Source: Seymour and Thomas, (1.4) (fST).
\begin{theorem}[Seymour and Thomas {\cite{fST}}]\label{tool:bramble}
The maximum order of a bramble in a nonempty graph $J$ is $\operatorname{tw}(J)+1$.
\end{theorem}

Our first use of a clique minor requires its branches to contain prescribed vertices. The next theorem either supplies such a model or preserves the bramble order in a minor that excludes a larger clique. In the latter case, the grid theorem below bounds the treewidth, since a sufficiently large grid contains two disjoint long cycles.

% Source: Gollin, Hendrey, Oum and Reed, Corollary 31 (fGHOR).
\begin{theorem}[Gollin, Hendrey, Oum and Reed {\cite{fGHOR}}]\label{tool:rooted-alternative}
Let $\mathcal B$ be a bramble of order $r\ge3h$ in $J$, where $h\ge1$, and let $Z$ be a free
$h$-set for $\mathcal B$. Then $J$ contains a $K_h$ model rooted at $Z$ or has a minor with no
$K_{3h}$ minor and with a bramble of order at least $r$.
\end{theorem}
% Source: Gorsky, Stamoulis, Thilikos and Wiederrecht, Theorem 1.1 (fGSTW).
\begin{theorem}[Gorsky, Stamoulis, Thilikos and Wiederrecht {\cite{fGSTW}}]\label{tool:grid}
There is an absolute constant $c$ such that, for all positive integers $t,g$, every graph with
neither a $K_t$ minor nor a $g\times g$ grid minor has treewidth at most $c(t^2g+t^{2304})$.
\end{theorem}
In Section~\ref{sec:layers} we need a different guarantee. There the clique size is fixed, and the number of vertices used by each model must be small.

% Source: Fiorini, Joret, Theis and Wood, Theorem 1.1 (fFJTW).
\begin{theorem}[Fiorini, Joret, Theis and Wood {\cite{fFJTW}}]\label{tool:small-model}
For every $t\ge2$ there are constants $a_t,b_t>0$ such that every $n$-vertex graph of average
degree at least $a_t$ has a $K_t$ model with at most $b_t\log(2n)$ vertices in the union of its
branches.
\end{theorem}

\subsection{Selecting free vertices}\label{sec:free-selection}
In Section~\ref{sec:foundation} we select vertices on a segment of a shortest path and give each a distinct neighbour outside the segment. To select these neighbours, we extend the definition of freeness to vertices outside the graph of the bramble.

Fix an induced subgraph $J$ of a graph $G$ and a bramble $\mathcal D$ in $J$ with $r=\mathfrak{o}(\mathcal D)>0$. Put $V=V(G)$ and $U=V\setminus V(J)$, and write $N_J(v)=N_G(v)\cap V(J)$ for $v\in V$. For $S\subseteq V$ with $|S|<r$, put $K=K_{\mathcal D}(S\cap V(J))$ and define
\[
R(S)=K\cup\{u\in U\setminus S:N_J(u)\cap K\ne\varnothing\}.
\]
Thus an undeleted vertex in $U$ belongs to $R(S)$ if it has a neighbour in $K$. Call $Z\subseteq V$ with $|Z|\le r$ \emph{free} if $Z\cap R(S)\ne\varnothing$ for every $S\subseteq V$ with $|S|<|Z|$. For $Z\subseteq V(J)$ this agrees with freeness for $\mathcal D$ in $J$, since $R(S)\cap V(J)=K_{\mathcal D}(S\cap V(J))$. We write $\operatorname{rk}(W)$ for the rank of a set $W$ in a matroid, the maximum size of an independent subset of $W$.

% Descriptive title: Selection of free vertices.
\begin{lemma}\label{lem:f-selection}
Every subset of a free set is free. Let $\theta\ge1$ be an integer with $2(\theta-1)<r$. The free sets of size at most $\theta$ are the independent sets of a matroid on $V$. In this matroid, for $W\subseteq V$ and every integer $1\le h\le\theta$, we have $\operatorname{rk}(W)\ge h$ if and only if $W\cap R(S)\ne\varnothing$ for every $S\subseteq V$ with $|S|<h$.
\end{lemma}
\begin{proof}
Suppose $S\subseteq T\subseteq V$ and $|T|<r$. Then $\mathcal D-T\ne\varnothing$. A member of $\mathcal D-T$ lies in both $K_{\mathcal D}(T\cap V(J))$ and $K_{\mathcal D}(S\cap V(J))$. The first set induces a connected subgraph of $J-S$, so it is contained in the second. Hence $R(T)\subseteq R(S)$. In particular, if $Z$ is free, so is every subset $Z'\subseteq Z$. Indeed, if $Z'$ missed $R(S)$ for some $|S|<|Z'|$, then $T=S\cup(Z\setminus Z')$ would have size less than $|Z|$, and $R(T)$ would miss all of $Z$ because it is contained in $R(S)$ and disjoint from $T$.

For augmentation, fix a free $j$-set $Z$ with $j<\theta$. Call $X\subseteq V$ \emph{blocked} if $X\cap R(S)=\varnothing$ for some $S\subseteq V$ with $|S|\le j$. We claim that the union of two blocked sets containing $Z$ is also blocked. For $A\subseteq V$ put
\[
\partial A=\{v\in A:N_J(v)\setminus A\ne\varnothing\}.
\]
The boundary sizes satisfy
\[
|\partial(A_1\cap A_2)|+|\partial(A_1\cup A_2)|\le |\partial A_1|+|\partial A_2|.
\]
Indeed, $|\partial A|$ is $|A|$ minus the number of vertices $v$ with $\{v\}\cup N_J(v)\subseteq A$. Each such neighbourhood contained in either $A_i$ is counted in the union, and one contained in both is counted also in the intersection.

Let $X_1,X_2$ be blocked sets containing $Z$, choose witnessing sets $S_1,S_2$, and write $A_i=V\setminus R(S_i)$. Then $X_i\subseteq A_i$ and $\partial A_i\subseteq S_i$, since $N_J(v)\subseteq A_i$ for $v\in A_i\setminus S_i$. Since $|S_1\cup S_2|\le2j<r$, choose $D\in\mathcal D-(S_1\cup S_2)$. Then $D\cap(A_1\cup A_2)=\varnothing$.

Consider $A=A_1\cap A_2$ or $A=A_1\cup A_2$. If $|\partial A|\le j$, then $\partial A$ witnesses that $A$ is blocked. Indeed, every path in $J$ from $A\cap V(J)$ to $D$ meets $\partial A$, so the component containing $D$ after deleting $\partial A\cap V(J)$ lies outside $A$. Also $N_J(u)\subseteq A$ for every $u\in(U\cap A)\setminus\partial A$. Hence $A\cap R(\partial A)=\varnothing$. In particular, $|\partial(A_1\cap A_2)|\ge j$, since $A_1\cap A_2$ contains the free $j$-set $Z$. The boundary inequality now gives $|\partial(A_1\cup A_2)|\le j$. Thus $A_1\cup A_2$ is blocked, and so is $X_1\cup X_2$.

It follows that whenever $Z\cup W$ meets $R(S)$ for every $|S|\le j$, some $w\in W\setminus Z$ makes $Z\cup\{w\}$ free. Indeed, $Z\cup W$ meets $R(Z)$, which is disjoint from $Z$, so $W\setminus Z$ is nonempty. If every $Z\cup\{w\}$ were blocked, their union $Z\cup W$ would be blocked as well. Taking $W$ to be a larger free set gives the matroid augmentation axiom. The empty set is free, and heredity was proved above.

For the rank criterion, a free $h$-subset of $W$ meets each $R(S)$ with $|S|<h$. Conversely, if $W$ meets all these sets, the augmentation just proved lets us start with the empty set and add vertices of $W$ until we have a free $h$-set.
\end{proof}

We use Lemma~\ref{lem:f-selection} to choose distinct neighbours as representatives and to retain free vertices after a deletion.

\begin{corollary}\label{cor:free-selection}
Let $\mathcal B$ be a bramble in a graph $G$, and let $h$ be a positive integer.
\begin{enumerate}
\renewcommand{\labelenumi}{\textup{(\roman{enumi})}}
\renewcommand{\theenumi}{\roman{enumi}}
\item\label{lem:f-expose} Let $U\subseteq V(G)$. Suppose $\mathfrak{o}(\mathcal B(U))\ge h$ and $\mathfrak{o}(\mathcal B-U)\ge 2h-1$. Then there are distinct vertices $u_1,\ldots,u_h$ in $U$ with distinct neighbours $z_1,\ldots,z_h$ in $G-U$, respectively, such that $\{z_1,\ldots,z_h\}$ is free for $\mathcal B-U$ in $G-U$.
\item\label{lem:f-puncture} Suppose $\mathfrak{o}(\mathcal B)\ge 2h-1$ and $Z$ is a free $h$-set for $\mathcal B$. If $Y\subseteq V(G)$ has size $e<h$, then $Z\setminus Y$ contains an $(h-e)$-set free for $\mathcal B-Y$ in $G-Y$.
\end{enumerate}
\end{corollary}
\begin{proof}
For \textup{(\ref{lem:f-expose})}, take $J=G-U$ and $\mathcal D=\mathcal B-U$ in Lemma~\ref{lem:f-selection}. Since $\mathfrak{o}(\mathcal D)\ge2h-1$, we may take $\theta=h$. Fix $S\subseteq V(G)$ with $|S|<h$. The two order assumptions give $D\in\mathcal B(U)-S$ and $D'\in\mathcal D-S$. Since $D$ and $D'$ touch, $G[D\cup D']$ contains a path from $D\cap U$ to $D'$. After its last vertex $u$ in $U$, the path lies in $J-S$ and reaches $D'$. The neighbour of $u$ on this last segment therefore belongs to $K_{\mathcal D}(S\cap V(J))$, so $u\in U\cap R(S)$. Thus $\operatorname{rk}(U)\ge h$ by Lemma~\ref{lem:f-selection}. Choose a free $h$-set $Z\subseteq U$.

For $u\in Z\cap U$, put $Z'=Z\setminus\{u\}$. For any $S\subseteq V(G)$ with $|S|<h$, either $Z'$ meets $R(S)$ or $u\in R(S)$. In the latter case $u$ has a neighbour in $K_{\mathcal D}(S\cap V(J))$. Thus $Z'\cup N_J(u)$ meets every such $R(S)$, and $\operatorname{rk}(Z'\cup N_J(u))\ge h$. The independent set $Z'$ has size $h-1$, so matroid augmentation gives a vertex in $N_J(u)\setminus Z'$ that can replace $u$ in $Z$ while preserving freeness. Repeating the replacement for each of the original $h$ vertices gives distinct representatives in $J$ forming a free set for $\mathcal D$.

For \textup{(\ref{lem:f-puncture})}, adding $Y$ to a transversal of $\mathcal B-Y$ gives $\mathfrak{o}(\mathcal B-Y)\ge\mathfrak{o}(\mathcal B)-e\ge 2h-1-e>2(h-e-1)$. Fix $S\subseteq V(G)\setminus Y$ with $|S|<h-e$. Since $(\mathcal B-Y)-S=\mathcal B-(S\cup Y)$ and $(G-Y)-S=G-(S\cup Y)$, we have $K_{\mathcal B-Y}(S)=K_{\mathcal B}(S\cup Y)$. As $|S\cup Y|<h$ and $Z$ is free,
\[
(Z\setminus Y)\cap K_{\mathcal B-Y}(S)=Z\cap K_{\mathcal B}(S\cup Y)\ne\varnothing.
\]
The rank criterion in $G-Y$, with $\theta=h-e$ and no external vertices, now gives the required free $(h-e)$-set.
\end{proof}

\subsection{Random vertex sets and asymptotic notation}\label{sec:random-sets}
We apply vertex sampling after the reduction to a $2$-connected bipartite counterexample $G$. Write $k=\kappa(G)$ and $n=|V(G)|$. In Section~\ref{sec:separations}, Lemma~\ref{lem:c-minconnect} gives $k\ge\ell^\alpha$ for some absolute $\alpha>0$, and Lemma~\ref{lem:c-order} gives $\log n=O((\log\ell)^2)$. Hence $k/\log n\to\infty$ along the sequence of counterexamples. In Section~\ref{sec:short-links} we use this growth to reserve a random set of vertices for joining paths. The set must induce a highly connected graph, and each path end outside the set must have many neighbours in it.

All logarithms are natural unless a base is indicated. Our asymptotic statements refer to sequences with $\ell\to\infty$ unless specified otherwise. A $p$-sample of a graph $J$ is a vertex set $R$ obtained by including each vertex of $J$ independently with probability $p$. We also call $J[R]$ a $p$-sample. In $O_p(\cdot)$ and $\Omega_p(\cdot)$ the implied constants are deterministic and may depend on the fixed sampling probability $p$. These constants are uniform over the graphs in the sequence and over any deletion sets for which the estimate is asserted simultaneously.

% Source locator: Censor-Hillel, Ghaffari, Giakkoupis, Haeupler and Kuhn, Theorem 1.
\begin{theorem}[Censor-Hillel, Ghaffari, Giakkoupis, Haeupler and Kuhn {\cite{CHGGHK}}]\label{tool:sampling}
There are absolute constants $c_0,a,b>0$ such that, if $J$ is a $k$-connected graph on $n$ vertices
and $p\ge c_0\sqrt{\log n/k}$ with $p\le1$, a $p$-sample has connectivity at least $akp^2$ with
probability at least $1-\exp(-bkp^2)$.
\end{theorem}

To estimate the number of sampled neighbours of each vertex, we use the following Chernoff bounds (see, for example,~\cite{cJLR}).
\begin{theorem}\label{tool:chernoff}
If $X$ is a sum of independent Bernoulli random variables with mean $\mu$ and $0<\delta\le1$, then $\Pr\{X\le(1-\delta)\mu\}\le e^{-\delta^2\mu/2}$ and $\Pr\{X\ge(1+\delta)\mu\}\le e^{-\delta^2\mu/3}$.
\end{theorem}

Now let $R$ be a $p$-sample of a $k$-connected graph $J$ on $n$ vertices, where $p\in(0,1)$ is fixed and $k/\log n\to\infty$. Then $c_0\sqrt{\log n/k}\to0$, so Theorem~\ref{tool:sampling} gives $\kappa(J[R])\ge akp^2$ with probability tending to one. For $v\in V(J)$, $|N_J(v)\cap R|$ has mean $p d_J(v)$. Taking $\delta=1/2$ in Theorem~\ref{tool:chernoff}, using $d_J(v)\ge k$ and summing over $v$ gives
\[
\Pr\bigl\{\exists v\in V(J): |N_J(v)\cap R|<p d_J(v)/2\bigr\}
\le n\exp(-pk/8)=o(1).
\]
Thus the same set $R$ has both required properties with probability tending to one. Applying the same estimates to $V(J)\setminus R$, which is a $(1-p)$-sample, gives both properties for both parts simultaneously by a union bound.

\section{Cycles through a prescribed path}\label{sec:prescribed}
The main result of this section is Theorem~\ref{thm:forcing-length}. In a graph $G$ with no two
disjoint long cycles and with $\tau_\ell(G)$ close to $\ell$, it puts any prescribed short
subpath of a long cycle on a cycle of length $\ell$ or $\ell+1$. We first bound the transversal
number of bramble members meeting a shortest path. The bound controls the error when we close the
prescribed path. A sequence of choices between arcs then reduces this error to one. Finally,
protecting the interior of a complementary arc allows us to rule out an odd cycle in the block of
a counterexample.

Throughout this section, $\ell\ge3$ and $G$ contains no two disjoint long cycles. Let $\mathcal L$ denote the family of long cycles of $G$. The arguments also apply in subgraphs of $G$, with distances, components and brambles taken in the subgraph under consideration.

\subsection{Free vertices and shortest paths}\label{sec:foundation}

For a subgraph $H$ of $G$, a bramble $\mathcal D$ in $H$ and a shortest path $P$ in $H$, Corollary~\ref{cor:f-geodesic} bounds $\mathfrak{o}(\mathcal D(P))$. The same bound, up to a factor of two, applies to a suitable pair of disjoint paths when their end sets are prescribed but the pairing is not. If $\mathfrak{o}(\mathcal D(P))$ were too large, Corollary~\ref{cor:free-selection}\textup{(\ref{lem:f-expose})} would give a subpath $A$ of $P$ containing many distinct vertices with distinct neighbours in $H-A$ that form a free set for $\mathcal D(P)-A$. A clique model rooted at these neighbours would then allow us to construct two disjoint long cycles using disjoint portions of $A$.

We first record an observation about closing paths through a clique model. Suppose disjoint paths, each of
length at least two, have all their ends in pairwise distinct branches of one clique minor, with
the interiors avoiding all the branches containing ends. To close any nonempty subfamily into a
cycle, orient its paths, order them cyclically, and join consecutive ends by an edge between their
branches and paths inside those branches. Every terminal branch is used in just one join, so the
joins are disjoint and avoid the given paths except at their ends. Disjoint subfamilies thus give
disjoint cycles, including when a subfamily consists of a single path.

A useful instance starts with disjoint paths from distinct vertices of a path $P$ to distinct
terminal branches of a clique model. Suppose $P$ avoids those branches, and each of the joining
paths meets $P$ only at its start and the terminal branches only at its end. Pair consecutive
starts along $P$, leaving out the last one if necessary. The intervening segments of $P$ join the
paths in pairs, giving disjoint paths between distinct terminal branches to which the closing
observation applies.

\begin{lemma}\label{lem:f-rootclique}
There is an absolute constant $\Lambda\ge3$ such that, for every positive integer $h$, if a
bramble $\mathcal B$ in $G$ satisfies $\mathfrak{o}(\mathcal B)>\Lambda h^{2304}\sqrt{\ell}$, then $G$ contains a $K_h$ minor rooted at any prescribed free $h$-set for $\mathcal B$.
\end{lemma}
\begin{proof}
By Theorem~\ref{tool:grid}, there is an absolute constant $c_0>0$ such that every graph containing
neither a $K_s$ minor nor a $g\times g$ grid minor has treewidth at most $c_0(s^2g+s^{2304})$. Set
$c_1=c_0(72+3^{2304})$ and $\Lambda=\max\{3,c_1+1\}$.

Let $r=\mathfrak{o}(\mathcal B)$, and let $Z$ be an $h$-element set free for $\mathcal B$ in $G$.
Suppose that $G$ has no $K_h$ minor rooted at $Z$. Since $r>\Lambda h^{2304}\sqrt{\ell}\ge3h$ and $Z$ is free, Theorem~\ref{tool:rooted-alternative} applies. Its rooted-model alternative is excluded by assumption, so $G$ has a minor $H$ with no $K_{3h}$ minor and with a bramble of order at least $r$. By Theorem~\ref{tool:bramble}, $\operatorname{tw}(H)\ge r-1$.

Set $a=2\lceil\sqrt{\ell}\rceil$ and $g=2a$. The $g\times g$ grid contains two vertex-disjoint
$a\times a$ subgrids, each with a Hamilton cycle of length $a^2\ge\ell$ because $a$ is even. Thus
$H$ has no $g\times g$ grid minor, since lifting these cycles would give two disjoint long cycles
in $G$.

Applying the treewidth bound with $s=3h$, and using $g\le8\sqrt{\ell}$ and $h\ge1$, we obtain
\[
\begin{aligned}
r-1 \le c_0\bigl((3h)^2g+(3h)^{2304}\bigr) \le c_0\bigl(72h^2\sqrt{\ell}+3^{2304}h^{2304}\bigr)
\le c_1h^{2304}\sqrt{\ell}.
\end{aligned}
\]
But $r>\Lambda h^{2304}\sqrt{\ell}$ and $\Lambda\ge c_1+1$ give $r-1>c_1h^{2304}\sqrt{\ell}$, a contradiction.
\end{proof}

For each positive integer $h$, define
\begin{equation}\label{eq:rooted-minor-threshold}
\Phi_\ell(h)=\Lambda h^{2304}\sqrt{\ell},
\end{equation}
where $\Lambda$ is the constant in Lemma~\ref{lem:f-rootclique}. Thus $\Phi_\ell(h)\ge3h$.

We now apply Corollary~\ref{cor:free-selection}\textup{(\ref{lem:f-expose})} to an initial segment of a shortest path. Vertices near opposite ends of the
segment are far apart in the graph. A rooted clique minor will join them in pairs, giving enough
long paths to form two disjoint long cycles.

\begin{corollary}\label{cor:f-geodesic}
There are absolute constants $c>0$ and $\eta\in(0,1)$ with the following properties. Put
$\psi=\psi(\ell)=\lceil c\ell^{1-\eta}\rceil$. Let $H$ be a subgraph of $G$ and $\mathcal D$ a
bramble in $H$. Every shortest path $P$ in $H$ satisfies $\mathfrak{o}(\mathcal D(P))\le\psi$. Let
$U,W\subseteq V(H)$ be two-element sets, possibly intersecting. If two disjoint paths in $H$ link
$U$ to $W$, then there is such a linkage with union $Q$ satisfying $\mathfrak{o}(\mathcal
D(Q))\le2\psi$. The pairing of the vertices of $U$ with those of $W$ is unrestricted.
\end{corollary}
\begin{proof}
We first consider a single shortest path $P$.

Put $r=\mathfrak{o}(\mathcal D(P))$. Suppose $r>c\ell^{1-\eta}$, where $0<\eta<1/(2\cdot2304+2)$ and $c$ is a sufficiently large absolute constant. Put $m=\lfloor r/4\rfloor$. Orient $P$ and take an initial segment $A$ of $P$ with $\mathfrak{o}(\mathcal
D(A))=m$. Such a segment exists because this order starts at zero for the empty set, increases by
at most one when a vertex is added, and reaches $r$. Put $J=H-A$ and $\mathcal E=\mathcal D(P)-A$. Since $A\subseteq P$, the members of $\mathcal D(P)$ meeting $A$ form exactly $\mathcal D(A)$. Thus $\mathfrak{o}(\mathcal E)\ge r-m\ge2m-1$. Corollary~\ref{cor:free-selection}\textup{(\ref{lem:f-expose})}, applied to $\mathcal D(P)$ in $H$,
gives distinct vertices $a_1,\ldots,a_m$ in their order on $A$, with distinct neighbours
$z_1,\ldots,z_m$ in $J$ forming a free set for $\mathcal E$.

Call the first and last $\lfloor m/4\rfloor$ vertices among the $a_i$ the low and high roots,
respectively. The subpath of $A$ between a low root and a high root contains at least $m/2$ edges.
Since $A$ is a subpath of a shortest path in $H$, every path in $H$ between these two roots has at
least $m/2$ edges. This is the required length bound, which also holds for paths with interiors in
$J$.

Set $s=\lceil\ell/m\rceil$. We require $4s$ low roots and $4s$ high roots, and a clique minor
rooted at their $8s$ representatives. To justify the constant choice, first increase $c$ to ensure
$m\ge16$ and $m\ge r/8$ for $\ell\ge3$. Then $s\le1+8\ell/r=O(\ell^\eta)$ with a constant
independent of $c\ge1$. Also $\mathfrak{o}(\mathcal E)\ge r/2$. The exponents $\eta$ and
$1/2+2304\eta$ are strictly less than $1-\eta$. Hence, by increasing $c$ again if needed, we have
$4s\le\lfloor m/4\rfloor$ and $\Phi_\ell(8s)<\mathfrak{o}(\mathcal E)$ for every $\ell\ge3$ by the
definition~\eqref{eq:rooted-minor-threshold} of $\Phi_\ell$. Choose the $8s$ roots. Their
representatives form a subset of the free $m$-set $\{z_1,\ldots,z_m\}$, so they too form a free set by Lemma~\ref{lem:f-selection}. Lemma~\ref{lem:f-rootclique}
supplies a $K_{8s}$ minor in $J$ rooted at these representatives.

Pair consecutive selected roots within each end group along $A$. The resulting $2s$ low pairs and
$2s$ high pairs determine $4s$ disjoint subpaths of $A$. Split these into two collections, each
with $s$ low and $s$ high subpaths. In each collection order the subpaths cyclically, alternating
low and high, and orient them arbitrarily. Join the last end of each to the first end of the next,
using the two representative edges, paths in the corresponding branches, and an edge between the
branches. Every root is used as an end of exactly one joining path, so each of the $8s$ branches
is used once. All these joins are therefore disjoint and have interiors outside $A$. Each join has
one low and one high end, so has length at least $m/2$. In each collection the subpaths of $A$ and
their joins form a simple cycle. The two cycles are disjoint and each has length at least
$2s(m/2)\ge\ell$. This contradicts our hypothesis. Thus $r\le c\ell^{1-\eta}\le\psi$.

Now suppose two disjoint paths link $U$ and $W$. Take a shortest $U$--$W$ path $P$ in $H$, allowing $|E(P)|=0$. By the first assertion, $\mathfrak{o}(\mathcal D(P))\le\psi$. If $\mathcal D-P=\varnothing$, this bound applies to all of $\mathcal D$, so any feasible linkage suffices. Otherwise the members of $\mathcal D-P$ lie in a single component $M$ of $H-P$, since they are connected and touch pairwise there. We use $M$ as a single vertex for the purposes of
finding a linkage, so that at most one of the two new paths can enter it.

Add two new vertices $s,t$ to $H$, adjacent respectively to all vertices
of $U,W$, and call the resulting graph $J$. Contract $M$ to a vertex $m$.
We claim that $J/M$ has two internally disjoint $s$--$t$ paths. Indeed,
deleting $m$ leaves the path $sPt$. For any other vertex
$v\notin\{s,t,m\}$, the given linkage provides an $s$--$t$ path in
$J-v$, whose image contains an $s$--$t$ path in $(J/M)-v$.
Thus no single vertex other than $s,t$ separates these two nonadjacent vertices in $J/M$. The
vertex form of Menger's theorem (Theorem~\ref{tool:menger}) gives the claimed paths.

At most one of these paths uses $m$. If it does, take original edges representing the two edges by
which the path enters and leaves $m$. Join their ends in $M$ by a shortest path $Q_0$ of $H[M]$, allowing $|E(Q_0)|=0$ when the ends coincide. The other path avoids $M$. If
neither path uses $m$, both already lie in $J-V(M)$.

In either case we have two internally disjoint $s$--$t$ paths in $J$. Their first vertices after
$s$ are distinct and exhaust $U$, and their last vertices before $t$ exhaust $W$. In particular,
if $u\in U\cap W$, the path starting at $u$ after $s$ must also be the one ending at $u$ before
$t$, by internal disjointness. This path is $sut$, and deleting $s,t$ leaves a singleton at $u$.
Thus deleting $s,t$ gives a linkage in $H$ with the required end sets.

Let $Q$ be the union of the linkage. If one path used $m$, then $Q\cap V(M)=V(Q_0)$. Since $\mathcal D-P$ is a bramble in $H[M]$, the first assertion applied there gives $\mathfrak{o}((\mathcal D-P)(Q_0))\le\psi$. If neither path used $m$, then $Q$ misses every member of $\mathcal D-P$. Combining the transversals in either case gives
\[
\mathfrak{o}(\mathcal D(Q))\le\mathfrak{o}(\mathcal D(P))+\mathfrak{o}((\mathcal D-P)(Q))\le2\psi.
\]
\end{proof}

\subsection{Forcing two consecutive lengths}\label{sec:forcing}

Throughout this section, $G$ has no two disjoint long cycles and $\psi=\psi(\ell)=o(\ell)$ is the bound in Corollary~\ref{cor:f-geodesic}.

To close a prescribed path into a long cycle, we need a path
between two given vertices of a block. We first show that the block contains a sufficiently long
path between them. We then bound how far the shortest path meeting a given length threshold can
exceed that threshold.

\begin{lemma}\label{lem:forcing-rooted}
Suppose that $G$ is $2$-connected and contains a family $\mathcal C$ of long cycles with $r=\mathfrak{o}(\mathcal C)>0$. For any distinct $x,y\in V(G)$, there is an $x$--$y$ path in $G$ of
length at least $\lceil\ell/2\rceil+r-1$.
\end{lemma}
\begin{proof}
We use induction on $|V(G)|$.

If $r=1$, choose $C\in\mathcal C$. By $2$-connectivity of $G$, there are disjoint paths $P_x,P_y$
in $G$ from $x,y$ to distinct vertices $x',y'\in V(C)$, respectively, with interiors outside $C$.
Either path may have length zero. The longer $x'$--$y'$ arc of $C$ has length at least
$\lceil\ell/2\rceil$, so its union with $P_x$ and $P_y$ gives the required $x$--$y$ path.

Now suppose $r\ge2$. A transversal of $\mathcal C-\{x\}$ together with $x$ meets all of $\mathcal C$, so $\mathfrak{o}(\mathcal C-\{x\})\ge r-1$. By Lemma~\ref{lem:cycle-block}, some block $B$ of $G-x$ contains a subfamily $\mathcal C'\subseteq\mathcal C-\{x\}$ with $\mathfrak{o}(\mathcal C')\ge r-1$. This block contains
a cycle, so it is $2$-connected.

By $2$-connectivity of $G$, choose disjoint paths $P_x,P_y$ in $G$ from $x,y$ to distinct vertices
$x',y'\in V(B)$, respectively, with interiors outside $B$. The path $P_y$ may have length zero,
while $P_x$ has length at least one because $x\notin V(B)$. Applying the induction hypothesis to
$\mathcal C'$ in $B$ gives an $x'$--$y'$ path $Q$ in $B$ with
\[
|E(Q)|\ge\lceil\ell/2\rceil+\mathfrak{o}(\mathcal C')-1\ge\lceil\ell/2\rceil+r-2.
\]
The union $P_x\cup Q\cup P_y$ is an $x$--$y$ path in $G$ of length at least $\lceil\ell/2\rceil+r-1$, as required.
\end{proof}

\begin{lemma}\label{lem:forcing-open}
Let $x,y\in V(G)$ be distinct, let $m\ge1$ be an integer, and let $\mathcal C$ be a family of long
cycles in $G$ with $r=\mathfrak{o}(\mathcal C)$. Let $\mathcal P_m$ be the family of all $x$--$y$ paths in $G$ of
length at least $m$. Suppose that $\mathcal P_m\ne\varnothing$ and every member of $\mathcal P_m$
intersects every member of $\mathcal C$. Set
$s=\min_{P\in\mathcal P_m}|E(P)|-m$ and $a=m+\psi-r+1$. Then $r\le m+\psi$. Moreover, if $m\ge2a$,
then $s<4a$.
\end{lemma}
\begin{proof}
Choose $P=p_0\cdots p_{m+s}\in\mathcal P_m$ of minimum length, with $p_0=x$ and $p_{m+s}=y$. We
first prove $r\le m+\psi$. Set $U=\{p_0,\ldots,p_{m-1}\}$ and $P^+=P[p_m,p_{m+s}]$. The path $P^+$
is a shortest $p_m$--$y$ path in $G-U$. Indeed, a shorter path in $G-U$, together with the prefix
$P[p_0,p_m]$, would give an $x$--$y$ path of length at least $m$ and less than $m+s$,
contradicting the choice of $P$.

Every member of $\mathcal C-U$ meets $P$ by the hypothesis on $\mathcal P_m$, and hence meets $P^+$. If $\mathcal C-U$ is nonempty, it is a bramble in $G-U$, so Corollary~\ref{cor:f-geodesic} gives $\mathfrak{o}(\mathcal C-U)\le\psi$. The inequality also holds when $\mathcal C-U$ is empty, since its order is then zero. Adding $U$ to a transversal of $\mathcal C-U$ gives $r\le |U|+\psi=m+\psi$. This proves the first assertion and gives $a\ge1$.

Assume now that $m\ge2a$.
Suppose $s\ge4a$, and consider the two overlapping windows $R_1=P[p_0,p_{s+a}]$ and $R_2=P[p_a,p_{s+2a}]$. For either window $R$, let $X=V(P)\setminus V(R)$, so $|X|=m-a$. Then $\mathfrak{o}(\mathcal C-X)\ge r-|X|=\psi+1$, and every member of $\mathcal C-X$ meets $R$. By Corollary~\ref{cor:f-geodesic}, $R$ cannot be a shortest path in $G-X$.
A shorter path between its ends contains a subpath $Q$ whose ends
$p_i,p_j$ lie on $R$, whose interior avoids $P$, and whose length
$q$ is smaller than $j-i$, where $i<j$. Indeed, let $t_0,\ldots,t_b$ be the indices on $P$ of the
contacts in the order in which the shorter path visits them. If each portion between consecutive
contacts had length at least $|t_{i+1}-t_i|$, its total length would be at least
$\sum_{i=0}^{b-1}|t_{i+1}-t_i|\ge |t_b-t_0|=|E(R)|$. This also covers contacts that occur out of
order on $R$.
Replacing $P[p_i,p_j]$ by $Q$ shortens $P$, so minimality among paths
of length at least $m$ forces $j-i\ge s+q+1$.

Write $i_k,j_k,q_k,Q_k$ for the data obtained from $R_k$. The two
windows have the same length and the second is shifted $a$ places to
the right. Since each shortcut spans at least $s+q_k+1$ places,
\[
i_1+q_1<a\le i_2<2a<s<j_1\le s+a<j_2-q_2.
\]
For the first window, $j_1\le s+a$ and $j_1-i_1\ge s+q_1+1$ give $i_1+q_1<a$. For the second,
$j_2\le s+2a$ gives $i_2<2a$, while $i_2\ge a$ gives $j_2-q_2>s+a$. In addition $j_1>s$. Thus the
ends alternate. Their left and right gaps, respectively
$u=i_2-i_1$ and $v=j_2-j_1$, satisfy $q_1<u<2a$ and $q_2<v<2a$.
The upper bounds follow from $i_1\ge0$ and $j_2\le s+2a$.

If the shortcuts are disjoint, follow $Q_1$, then $P[p_{i_2},p_{j_1}]$
backwards, then $Q_2$, keeping the original prefix and suffix.
This path saves $u+v-q_1-q_2$ edges, strictly between zero and $4a$.
If the shortcuts meet at a vertex $z$, split both there. Their two
initial pieces give a walk between $p_{i_1}$ and $p_{i_2}$, and their
two final pieces give a walk between $p_{j_1}$ and $p_{j_2}$. The total
length of these walks is $q_1+q_2<u+v$. One is shorter than its
corresponding gap on $P$. Replacing that gap by a simple path contained
in the walk saves a positive number of edges less than $2a$. Its interior
avoids $P$. In either case the resulting $x$--$y$ path is shorter than
$P$ and still has length at least $m$, since $s\ge4a$. This contradiction
proves the assertion.
\end{proof}

\begin{lemma}\label{lem:outside-path}
Let $B$ be a $2$-connected subgraph of $G$ containing a family $\mathcal C$ of long cycles with $r=\mathfrak{o}(\mathcal C)>\max\{\lceil\ell/2\rceil,\psi+1\}$. If $Q$ is an $x$--$y$ path in $G$ with $|E(Q)|\ge2$, $x\ne y$ and $V(Q)\cap V(B)=\{x,y\}$, then
\begin{equation}\label{eq:outside-path-length}
|E(Q)|\le\ell-r+\psi.
\end{equation}
\end{lemma}
\begin{proof}
Lemma~\ref{lem:forcing-rooted} supplies an $x$--$y$ path in $B$
of length at least $\lceil\ell/2\rceil+r-1\ge\ell$. Put $m=\max\{1,\ell-|E(Q)|\}$. Every $x$--$y$
path in $B$ of length at least $m$ forms a long cycle with $Q$. Since each member of $\mathcal C$
lies in $B$, it meets this cycle on the $x$--$y$ path. Lemma~\ref{lem:forcing-open} in $B$ now
gives $m\ge r-\psi>1$. Hence $m=\ell-|E(Q)|$, which gives \eqref{eq:outside-path-length}.
\end{proof}

We will use the following estimate here and in Section~\ref{sec:tour}.
\begin{lemma}\label{lem:weights}
Let $w_1,\ldots,w_m$ be nonnegative weights, where $m\ge1$, and let $t>0$. If no two disjoint subsets of indices each have total weight at least $t$, then deleting one largest weight leaves a sum less than $2t$.
\end{lemma}
\begin{proof}
Let $w$ be a largest weight. If the entire sum is less than $t$, the conclusion follows
immediately. Otherwise take weights in any order until their sum first reaches $t$. The preceding
sum was less than $t$, so this group has weight less than $t+w$. Its complement has weight less
than $t$ by hypothesis. Subtracting $w$ from the total therefore leaves less than $2t$.
\end{proof}

We apply the estimate to find short disjoint paths for one of several prescribed pairings.

\begin{lemma}\label{lem:forcing-links}
Let $A$ be a path and $H$ a subgraph of $G$ disjoint from $A$ containing a family $\mathcal C$ of
long cycles. Let $q$ be a positive even integer and $t\ge4$ an integer. For pairwise disjoint
$q$-sets $S_1,\ldots,S_t\subseteq V(A)$, let $M_i$ be a pairing of $S_i$. Suppose the vertices
$a\in S=\bigcup_i S_i$ have distinct specified neighbours $z_a$ in $H$, forming a free set for
$\mathcal C$ in $H$. If $\mathfrak{o}(\mathcal C)>\Phi_\ell(qt)$, some $M_i$ can be joined by
disjoint paths with interiors in $H$ of total interior order less than $4\ell/(t-3)$.
\end{lemma}
\begin{proof}
By Lemma~\ref{lem:f-rootclique}, there is a $K_{qt}$ minor in $H$ rooted at the $z_a$. Take a
spanning tree $T_a$ of each branch and, for every two distinct branches, choose an edge
$x_{ab}x_{ba}$ between them, with $x_{ab}\in T_a$. For every pair $\{a,b\}$ of every $M_i$, name
its ends so that the tree path from $z_a$ to $x_{ab}$ is at least as long as that from $z_b$ to
$x_{ba}$. Let $L_{ab}$ be the path consisting of $az_a$, $T_a[z_a,x_{ab}]$ and $x_{ab}x_{ba}$, and
give it weight $w_{ab}=|E(L_{ab})|$. These paths are disjoint, and each terminal tree $T_b$ meets
their union only in its designated terminal $x_{ba}$.

In their order along $A$, pair the starts of consecutive paths $L_{ab}$ and join each pair by its
intervening subpath of $A$. Discard the last path if it is unpaired. Give each resulting path
$R_j$ the sum of the weights of its two constituent paths. By the closing observation above, every
nonempty group closes into a cycle of length at least its total weight, and disjoint groups give
disjoint cycles. Thus no two disjoint groups have weight at least $\ell$. By
Lemma~\ref{lem:weights}, after removing a heaviest $R_j$ the remaining total weight is less than
$2\ell$.

At most three paths $L_{ab}$ have been discarded. Exclude every column $M_i$ containing a
discarded pair. At least $t-3$ complete columns remain, of total weight less than $2\ell$. For
each of their pairs, extend $L_{ab}$ in $T_b$ to $z_b$ and then to $b$. The resulting paths within
any column are disjoint and use at most $2w_{ab}$ vertices of $H$ per pair. Averaging over the
complete columns proves the claim.
\end{proof}

In the proof of the prescribed-path theorem we first close a path through the prescribed subpath
to obtain a cycle of length $\ell+o(\ell)$ along a putative counterexample sequence. We build a
chain of cycles along this initial cycle, using Lemma~\ref{lem:forcing-links} to keep the joins
short. Switching between the two arcs of each cycle in the chain then allows us to adjust the
final length.

\begin{theorem}\label{thm:forcing-length}
There are absolute constants $\varepsilon>0$ and $\ell_0$ with the following property. Suppose
$\ell\ge\ell_0$, $G$ has no two disjoint long cycles, and $\tau_\ell(G)\ge(1-\varepsilon)\ell$. If
$P$ is a subpath of a long cycle and $|V(P)|\le\varepsilon\ell$, then some cycle of length $\ell$
or $\ell+1$ contains $P$ as a subpath.
\end{theorem}
\begin{proof}
Suppose the theorem fails. Taking $\varepsilon=1/i$ and $\ell_0=i$ for each integer $i\ge3$ gives
a sequence with $\ell\to\infty$, $\tau_\ell(G)\ge\ell-o(\ell)$ and $|V(P)|=o(\ell)$ in which no
cycle of either length contains $P$.

We first place $P$ on a cycle of length $\ell+o(\ell)$. Choose $D_*\in\mathcal L$ containing $P$ and put
\[
r=\mathfrak{o}(\mathcal L-P)\ge\tau_\ell(G)-|V(P)|\ge\ell-o(\ell).
\]
For large $\ell$ we have $r>1$, so Lemma~\ref{lem:cycle-block} puts all of $\mathcal L-P$ in a single $2$-connected block $B$ of $G-P$. Since $V(D_*)\cap V(B)$ meets every member of $\mathcal L-P$, we have $|V(D_*)\cap V(B)|\ge r$. From each end of $P$ follow $D_*$ away from $P$ until first reaching $B$. If $P$ is a single
vertex, take the two directions around $D_*$ from that vertex. The first contacts $x,y$ are
distinct because at least two vertices of $D_*$ belong to $B$. Together with $P$, the two portions
give an $x$--$y$ path $J$ of length at least two with interior outside $B$.
Lemma~\ref{lem:outside-path} gives $|E(J)|\le\ell-r+\psi=o(\ell)$.

Put $m_0=\ell-|E(J)|$. Lemma~\ref{lem:forcing-rooted} gives an $x$--$y$ path in $B$ of length at
least $\lceil\ell/2\rceil+r-1\ge\ell$. Every $x$--$y$ path in $B$ of length at least $m_0$ forms a
long cycle with $J$, so it meets every cycle in $\mathcal L-P$. In Lemma~\ref{lem:forcing-open}
the parameter $a=m_0+\psi-r+1$ satisfies $1\le a\le\ell+\psi-r+1=o(\ell)$. As $m_0=\ell-o(\ell)$,
we have $m_0\ge 2a$ for all large $\ell$. The second conclusion of the lemma then gives a path
whose length is at least $m_0$ and less than $m_0+4a=m_0+o(\ell)$. It closes with $J$ to a cycle
$D$ of length $\ell+o(\ell)$ containing $P$.

Next, on $D$ choose a subpath $U$ on $u=\lfloor\ell/10\rfloor$ vertices with $P$ in its middle third. We
will use most of $U$ to build a chain of disjoint cycles. By switching arcs on these cycles we can
remove a prescribed even number of edges after choosing the closing path. A portion of $U$
containing $P$ will belong to every resulting cycle.

Since $V(D)$ is a transversal, $d_0=|V(D)|-\tau_\ell(G)$ is a nonnegative integer, and
$d_0=o(\ell)$. A transversal of $\mathcal L(U)$ together with $V(D)\setminus V(U)$ meets every member of $\mathcal L$. It follows that $\mathfrak{o}(\mathcal L(U))\ge u-d_0$ and $\mathfrak{o}(\mathcal L-U)\ge\tau_\ell(G)-u\ge\ell-d_0-u$.
Put $\theta=u-d_0$, $H_0=G-V(U)$ and $\mathcal D_0=\mathcal L-U$. For large $\ell$ we have
$\theta\ge1$ and $\mathfrak{o}(\mathcal D_0)\ge2\theta-1$. Corollary~\ref{cor:free-selection}\textup{(\ref{lem:f-expose})} gives a set
$U_0\subseteq V(U)$ of size $\theta$ and distinct neighbours $z_v$ in $H_0$, one for each $v\in
U_0$, such that $Z_0=\{z_v:v\in U_0\}$ is free for $\mathcal D_0$ in $H_0$. Call $z_v$ the
representative of $v$. Exactly $d_0$ vertices of $U$ lack representatives.

Partition most of $U$ into subpaths, each of which will give an adjustable cycle. Set $\lambda=\lceil\log_2\ell\rceil$, $h=\lceil\ell/\lambda^2\rceil$ and $t=\lambda^3$.
Here $h$ is the order of the subpaths and $t$ the number of candidate pairings in each application
of Lemma~\ref{lem:forcing-links}. Orient $U$ and reserve a subpath $P^-$ consisting of $P$ and the
next $d_0+2h$ vertices of $U$ on each side. Call the two added portions the left and right wings
of $P^-$. There is room on either side because $P$ lies in the middle third of $U$ and
$d_0+2h=o(\ell)$. Each wing contains at least $2h$ represented vertices. We shall enter $P^-$ on
its left wing and leave it on its right, ensuring that the path between them contains all of $P$.

Partition each component of $U-P^-$ into consecutive subpaths on $h$ vertices, leaving fewer than
$2h$ vertices unused in total. Call such a subpath $I$ good if $|V(I)\setminus U_0|\le h/100$. The other subpaths cover at most $100d_0$ vertices. Reserve one good subpath $P^+$
for the other end of the chain, and index the remaining good subpaths $P_1,\ldots,P_{p_0}$. Since
$|V(P^-)|+100d_0+3h=o(\ell)$, these subpaths satisfy $p_0h=u-o(\ell)$ and $p_0=\Theta(\lambda^2)$.

For each $P_i$, read in the orientation of $U$, take the first $t$ vertices of $P_i\cap U_0$ as
$a_{i,1},\ldots,a_{i,t}$ and the last $t$ as $b_{i,1},\ldots,b_{i,t}$. These sets are disjoint
because $t=o(h)$ and $P_i$ is good. For each $j$, prescribe the $p_0$ pairs $\{a_{i,j},b_{i,j}\}$,
one per subpath. The $t$ resulting endpoint sets are disjoint, each has size $2p_0$, and all their
representatives belong to the free set $Z_0$ in $H_0$. Here $(2p_0+2)t=O(\lambda^5)$, so $\Phi_\ell((2p_0+2)t)=o(\ell)$ and $4\ell/(t-3)=o(h)$.
The first bound follows from \eqref{eq:rooted-minor-threshold}, since $\sqrt\ell$ times any fixed
power of $\log\ell$ is $o(\ell)$. As $\mathfrak{o}(\mathcal D_0)\ge\ell-d_0-u=\Omega(\ell)$,
Lemma~\ref{lem:forcing-links} with $A=U$ and $H=H_0$ gives an index $j_1$ and disjoint paths $Q_i$
joining $a_{i,j_1}$ to $b_{i,j_1}$ with $o(h)$ internal vertices in total, all in $H_0$.

For each $i$, the path $Q_i$ and the segment of $P_i$ between its ends form a cycle $R_i$. These
cycles are disjoint, since their segments are disjoint in $U$ and their remaining vertices belong
to disjoint paths outside $U$. Write $n_i=|V(R_i)|$. The omitted ends of $P_i$ contain together
fewer than $2t$ represented vertices and at most $h/100$ others. Across all $P_i$ the latter
vertices number at most $d_0$. Hence, for large $\ell$, we have $9h/10\le n_i\le2h$ for every $i\in\{1,\ldots,p_0\}$, and
\[
\sum_{i=1}^{p_0}n_i\ge p_0h-d_0-2p_0t=u-o(\ell).
\]

We now show how to obtain all even changes of length through an interval of size $u-o(\ell)$. On a cycle of
order $n_i$, two vertices at cyclic distance $(n_i-\Delta_i)/2$ divide the cycle into arcs
differing in length by $\Delta_i$. Thus we may prescribe any positive loss $\Delta_i\le n_i-2$ of
the same parity as $n_i$. We will choose the two vertices themselves after fixing the losses.

Form groups consisting of one even cycle or two odd cycles, omitting one odd cycle if necessary.
Relabel the cycles, their subpaths and their joining paths together so that the cycles used in the
groups are $R_1,\ldots,R_p$. At most $2h$ vertices lie on the omitted cycle, if there is one. On a
pair of odd cycles we switch the two arcs together. For each group, let $I\subseteq\{1,\ldots,p\}$ be the set of indices of its cycles. Every positive even loss up to the capacity $c_*=\sum_{i\in I}(n_i-2)$ can be prescribed on this group. For an odd pair this follows because the sums of the two intervals of positive
odd losses give every even integer from $2$ to $c_*$. Every group has $4h/5\le c_*\le4h$ for large
$\ell$.

Initially let $w=0$. If the previous groups realize every even loss from $0$ to $w$, prescribe
loss $\min\{c_*,w+2\}$ on the next group. This is an even integer $d_*$ with $2\le d_*\le w+2$.
The two sets of possible losses are $\{0,2,\ldots,w\}$ and $\{d_*,d_*+2,\ldots,d_*+w\}$. There is
no gap in their union, so it realizes all even losses up to $w+d_*$. The initial interval $\{0\}$
is sufficient to start this procedure. While $w<h/2$ we have $w\mapsto2w+2$, and once $w\ge h/2$
each step adds at least $h/2$ until $w\ge4h$. Thus after $O(\log\ell)$ groups every remaining
group can use its full capacity. There are $\Theta(\lambda^2)$ groups, and the initial groups cost
at most $O(h\log\ell)=o(\ell)$ in unused capacity. Hence we have fixed individual losses
$\Delta_i$ whose group switches realize every even loss from zero to a value $\Delta$ satisfying
\[
\Delta\ge p_0h-d_0-2p_0t-2h-2p_0-O(h\log\ell)
\ge u-o(\ell).
\]
We also have $\Delta\le\sum_{i=1}^{p_0}n_i\le p_0h+\sum_i |V(Q_i)\setminus V(U)|$,
where the final sum is $o(h)$ by the first application of Lemma~\ref{lem:forcing-links}. Each
segment of $R_i$ on $U$ has at most $h$ vertices.
Thus $\Delta=u+o(\ell)$.

We now choose the entry and exit on each cycle at the distance specified by its loss $\Delta_i$,
together with the paths joining these cycles. Let $X_1$ be the set of all internal vertices of the
original $p_0$ paths $Q_i$, including those of any omitted cycle. Set $e_1=|X_1|=o(h)$,
$H_1=H_0-X_1$ and $\mathcal D_1=\mathcal D_0-X_1$. Since $e_1<\theta$ and $\mathfrak{o}(\mathcal
D_0)\ge2\theta-1$, Corollary~\ref{cor:free-selection}\textup{(\ref{lem:f-puncture})} gives a set $Z_1\subseteq Z_0\setminus X_1$ of size
$\theta-e_1$ free for $\mathcal D_1$ in $H_1$. Let $U_1=\{v\in U_0:z_v\in Z_1\}$. For each $R_i$ we have $|V(R_i)\setminus U_1|\le h/100+2e_1<n_i/10$. Its segment loses at most
$h/100$ unrepresented vertices and at most $e_1$ further representatives, and its remaining
vertices lie in $X_1$.

On each retained $R_i$ choose $t$ disjoint pairs $\{c_{i,j},d_{i,j}\}$ of vertices of $U_1$ at the
prescribed cyclic distance $\delta_i=(n_i-\Delta_i)/2$. To see that this is possible, orient $R_i$
and pair a proposed entry vertex with the vertex $\delta_i$ steps ahead. Let $F_i$ be the union of
$V(R_i)\setminus U_1$ and the ends of the pairs already chosen on $R_i$. A proposed start fails if
it lies in $F_i$ or if the vertex $\delta_i$ steps ahead lies in $F_i$. Rotation by $\delta_i$ is
a bijection on $V(R_i)$, so these conditions exclude at most $2|F_i|$ starts altogether. Since
$|F_i|<n_i/10+2t<n_i/2$, at least one start is available at every step. Its two vertices are
distinct because $1\le\delta_i<n_i$. Also choose distinct $u^-_1,\ldots,u^-_t$ in the right wing
of $P^-$ and distinct $u^+_1,\ldots,u^+_t$ in $P^+$, all in $U_1$. Before the choices, the two
portions have at least $2h-e_1$ and $99h/100-e_1$ available vertices, respectively.

For each $1\le j\le t$, define
\[
S'_j=\{u^-_j,u^+_j\}\cup\{c_{i,j},d_{i,j}:1\le i\le p\}
\]
and the pairing
\[
\begin{aligned}
M'_j={}&\bigl\{\{u^-_j,c_{1,j}\},\{d_{p,j},u^+_j\}\bigr\}\cup\bigl\{\{d_{i,j},c_{i+1,j}\}:1\le i<p\bigr\}.
\end{aligned}
\]
These pairs prescribe a chain through $R_1,\ldots,R_p$, in that order, with ends on $P^-$ and
$P^+$. Each $S'_j$ has $q_2=2p+2$ vertices, and $M'_j$ partitions it into $p+1$ pairs. The sets
$S'_1,\ldots,S'_t$ are pairwise disjoint subsets of $U_1\subseteq V(U)$. The representatives of
the vertices in $S'_1\cup\cdots\cup S'_t$ are distinct and form a subset of $Z_1$, so they are
free for $\mathcal D_1$ in $H_1$.

Since $q_2\le2p_0+2$, we again have $\Phi_\ell(q_2t)=o(\ell)$, while $\mathfrak{o}(\mathcal
D_1)\ge \mathfrak{o}(\mathcal D_0)-e_1\ge\ell-d_0-u-e_1=\Omega(\ell)$. Apply
Lemma~\ref{lem:forcing-links} with $A=U$, $H=H_1$, $q=q_2$, the sets $S'_1,\ldots,S'_t$ and the
pairings $M'_1,\ldots,M'_t$. It selects one index $j_2$ and joins the pairs of $M'_{j_2}$ by
disjoint paths whose interiors lie in $H_1$ and contain at most $4\ell/(t-3)=o(h)$ vertices in
total.

Fix these joining paths. Their interiors avoid every $R_i$, since $V(R_i)\subseteq V(U)\cup X_1$
and $H_1$ avoids this set. On each $R_i$, choose either arc between $c_{i,j_2}$ and $d_{i,j_2}$.
Together with the joining paths, these arcs form a $u^-_{j_2}$--$u^+_{j_2}$ path. Its length
decreases by $\Delta_i$ when the longer arc of $R_i$ is replaced by the shorter one. On a group of
two odd cycles we make both replacements together. Since different groups use disjoint cycles,
these choices realize every even loss from $0$ through $\Delta$ with the same ends and joining
paths.

It remains to close the chain through a block containing the long cycles that avoid the construction. Let $X_2$ be the union of the interiors of the joining paths, so that $|X_2|=o(h)$. Put $Y=X_1\cup
X_2$, $H_2=H_0-Y$ and $\mathcal D_2=\mathcal D_0-Y$. The long cycles of $H_2$ are exactly $\mathcal D_2$, and
\[
r_2:=\mathfrak{o}(\mathcal D_2)\ge\ell-d_0-u-|Y|\ge\ell-u-o(\ell).
\]
Thus $r_2>1$ for large $\ell$, and Lemma~\ref{lem:cycle-block} puts all of $\mathcal D_2$ in a single $2$-connected block $B'$ of $H_2$.

The two reserved subpaths still give disjoint attachments to $B'$. Let $W^-$ be the
representatives of the vertices of $U_0$ in the left wing of $P^-$ and $W^+$ those of $U_0$ in
$P^+$. Each has size at least $99h/100$ and is free for $\mathcal D_0$ in $H_0$ by
Lemma~\ref{lem:f-selection}, since it is a subset of $Z_0$.

The two attachments can be chosen successively because $B'$ is a block. Every component of
$H_2-V(B')$ has at most one neighbour in $B'$. Indeed, two distinct neighbours would give a path
between them through that component, enlarging the $2$-connected subgraph $B'$.

Since $|Y|+1=o(h)$, freeness in $H_0$ gives a representative in $W^-\cap K_{\mathcal D_0}(Y)$.
This component contains a cycle in $B'$, so join the representative to $B'$ by a path in $H_2$,
stopping at its first vertex $b$ in $B'$. Next use freeness to choose a representative in $W^+\cap
K_{\mathcal D_0}(Y\cup\{b\})$ and join it to $B'$ in $H_2-b$, first meeting $B'$ at $b'$. Indeed,
since
$|Y|+1<\mathfrak{o}(\mathcal D_0)$, some cycle of $\mathcal D_0$ avoids $Y\cup\{b\}$. This cycle
belongs to $\mathcal D_2$ and hence lies in $B'-b$. In particular $b'\ne b$. If both paths have
positive length, their portions outside $B'$ lie in components attached at $b$ and $b'$,
respectively, so those portions are disjoint. Either attachment can also have length zero.

Write the chosen representatives as $z_{v^-},z_{v^+}$. Append their edges to $v^-,v^+$ and the
subpaths $P^-[v^-,u^-_{j_2}]$ and $P^+[u^+_{j_2},v^+]$. The subpaths meet the chain only at its
ends and the rest of the attachments lies in $H_2$, disjoint from the chain.

We have obtained $b$--$b'$ paths with interior outside $B'$. Each contains $P$, since its portion
in $P^-$ runs between the two wings. If $m^+$ denotes the length obtained by taking the longer arc
of every $R_i$, the available lengths include $m^+-z$ for every even $0\le z\le\Delta$. In
particular $m^+\ge\Delta$. By Lemma~\ref{lem:outside-path},
\[
m:=\ell-m^+\ge r_2-\psi\ge4\ell/5
\]
for large $\ell$. Lemma~\ref{lem:forcing-rooted} supplies a $b$--$b'$ path in $B'$ of length at
least $\ell$. Every $b$--$b'$ path in $B'$ of length at least $m$ closes with the outside path of
length $m^+$ to a long cycle and hence meets every member of $\mathcal D_2$. The parameter in
Lemma~\ref{lem:forcing-open} satisfies
\[
1\le m+\psi-r_2+1\le u-\Delta+o(\ell)=o(\ell).
\]
Since $m\ge4\ell/5$, it is at least twice the parameter $a=m+\psi-r_2+1$ for large $\ell$. The
second conclusion of the lemma gives a $b$--$b'$ path in $B'$ of length $m+s$ with $0\le
s=o(\ell)$. Choose the even loss $z=2\lfloor s/2\rfloor$. Since $\Delta=u+o(\ell)$ and
$u=\lfloor\ell/10\rfloor$, this loss is available for large $\ell$. The inside and outside paths
form a cycle through $P$ of length
\[
(m+s)+(m^+-z)=\ell+s-2\lfloor s/2\rfloor\in\{\ell,\ell+1\}.
\]
This contradicts the choice of the sequence.
\end{proof}

\subsection{Protected paths and the bipartite reduction}\label{subsec:parity}

Throughout this section, $G$ has no two disjoint long cycles and $\psi=\psi(\ell)=o(\ell)$ is the bound in Corollary~\ref{cor:f-geodesic}.

In a counterexample the two possible lengths have different consequences. If $\tau_\ell(G)>\ell$,
there is no $\ell$-cycle, since its vertices would hit every long cycle. Applying
Theorem~\ref{thm:forcing-length} with $P$ a single vertex of a long cycle therefore gives an
$(\ell+1)$-cycle for all sufficiently large $\ell$. Its vertices form a transversal, so
$\tau_\ell(G)=\ell+1$. We will use the following consequence whenever a long cycle is also a
minimum transversal.

\begin{lemma}\label{lem:separator-cycle}
Suppose $C$ is a long cycle in $G$ with $|V(C)|=\tau_\ell(G)$. Let $S\subseteq V(G)$ be such that
$G-S$ contains a long cycle, and let $M$ be the component of $G-S$ containing all its long cycles.
Then
\begin{equation}\label{eq:separator-cycle}
|V(C)\setminus V(M)|\le |S|.
\end{equation}
\end{lemma}
\begin{proof}
Since the cycles in $\mathcal L-S$ pairwise intersect, they lie in one component $M$ of $G-S$. Each meets $C$ in $M$. Thus $S\cup(V(C)\cap V(M))$ is a transversal of $\mathcal L$, and
\[
|V(C)|=\tau_\ell(G)\le |S|+|V(C)\cap V(M)|.
\]
Subtracting $|V(C)\cap V(M)|$ gives \eqref{eq:separator-cycle}.
\end{proof}

We next prescribe a path after deleting a small set of vertices. This will allow us to keep the
interior of a complementary arc available when changing the length by one.

\begin{lemma}\label{lem:forcing-protect}
There is an absolute constant $c_1\in(0,1/4)$ such that the following holds for all sufficiently
large $\ell$. Suppose $\tau_\ell(G)>\ell$, and let $P$ be a subpath of a long cycle $D$ of $G-Z$,
where $|V(P)|+|Z|\le c_1\ell$. Then $G-Z$ contains an $(\ell+1)$-cycle having $P$ as a subpath. If
$|Z|\le1$, then $G-Z$ also contains an $(\ell-1)$-cycle having $P$ as a subpath and disjoint from
a long cycle of $G-Z$.
\end{lemma}
\begin{proof}
Let $\varepsilon$ be the constant in Theorem~\ref{thm:forcing-length} and choose
$0<c_1<\min(\varepsilon/2,1/4)$. Since $|Z|\le c_1\ell$, we have $\tau_\ell(G-Z)\ge\tau_\ell(G)-|Z|\ge\ell+1-|Z|\ge(1-\varepsilon)\ell$.
Applying the theorem in $G-Z$ gives a cycle through $P$ of length $\ell$ or $\ell+1$. Its length
must be $\ell+1$ because $G$ has no $\ell$-cycle.

Now assume $|Z|\le1$. If $P$ is a single vertex, extend it by one edge of $D$. Denote the
resulting path by $\widehat P$, allowing $\widehat P=P$ when $P$ already contains an edge. In
$G-Z$ delete the edges incident with internal vertices of $\widehat P$ other than the edges of
$\widehat P$. Subdivide any edge of $\widehat P$ with a new vertex $w$, and call the resulting
graph $H$ and the modified path $P'$. The image of $D$ in $H$ is a long cycle containing $P'$. All
internal vertices of $P'$ have degree two. Thus any cycle using $w$ traverses the entire path
$P'$.

Every cycle in $\mathcal L-(Z\cup V(\widehat P))$ survives in $H$, so $\tau_\ell(H)\ge\tau_\ell(G)-|Z|-|V(\widehat P)|\ge(1-c_1)\ell$. Also $|V(P')|\le
c_1\ell+2\le\varepsilon\ell$ for large $\ell$. If $H$ had no two disjoint long cycles,
Theorem~\ref{thm:forcing-length} would give a cycle $Q$ through $P'$ of length $\ell$ or $\ell+1$.
If its length were $\ell+1$, suppressing $w$ would give an $\ell$-cycle in $G$. If its length were
$\ell$, put $T=(V(Q)\setminus\{w\})\cup Z$. Then $|T|\le (\ell-1)+|Z|\le\ell$. A long cycle of $G$
missing $T$ would avoid $Z$ and every vertex of $\widehat P$ because $P'\subseteq Q$. All of its
edges would therefore survive in $H$, giving a long cycle in $H$ disjoint from $Q$. Under the
present assumption on $H$ this is impossible, so $T$ would be a transversal of $G$. Both
conclusions contradict $\tau_\ell(G)>\ell$.

Hence $H$ has two disjoint long cycles. One uses $w$, since otherwise both would be long cycles of
$G-Z$. Suppressing $w$ on that cycle gives a cycle containing $P$ of length at least $\ell-1$ in
$G-Z$. It is disjoint from the other long cycle, so its length is exactly $\ell-1$.
\end{proof}

\begin{lemma}\label{lem:forcing-small}
Suppose $\ell$ is sufficiently large, $G$ is $2$-connected and $\tau_\ell(G)>\ell$. Let $R$ be a
cycle of order $s\le c_1\ell$, where $c_1$ is as in Lemma~\ref{lem:forcing-protect}. The long
cycles of $G-V(R)$ lie in a single block $B$. There are $s$ disjoint paths from $R$ to $B$, one
starting at each vertex of $R$, with interiors outside $R\cup B$.

For any two distinct vertices of $R$, either arc between them extends to an $(\ell+1)$-cycle
avoiding the internal vertices of the complementary arc. In particular, for every edge $e$ of $R$,
the path $R-e$ is a subpath of an $(\ell+1)$-cycle. It is also a subpath of an $(\ell-1)$-cycle
disjoint from a long cycle.
\end{lemma}
\begin{proof}
Put $r=\mathfrak{o}(\mathcal L-R)\ge\tau_\ell(G)-s\ge\ell+1-s>s$. Lemma~\ref{lem:cycle-block} puts $\mathcal L-R$ in a single $2$-connected block $B$ of $G-R$. Choose a
maximum family of $q$ disjoint paths from $R$ to $B$, trimming them so that their interiors avoid
both subgraphs. By $2$-connectivity, $2\le q\le s$.

For two of the attachment vertices $a,b$ on $R$, write $a',b'$ for the corresponding ends in $B$.
Lemma~\ref{lem:forcing-rooted} gives an $a'$--$b'$ path in $B$ of length at least
$\lceil\ell/2\rceil+r-1\ge\ell$, since $s\le c_1\ell<\ell/4$. Together with the two attachments it
closes either $a$--$b$ arc $A$ of $R$ into a long cycle avoiding the set $Z$ of internal vertices
of the other arc. As $|V(A)|+|Z|=s$, Lemma~\ref{lem:forcing-protect} gives an $(\ell+1)$-cycle
containing $A$ and avoiding $Z$.

Suppose $q<s$. Theorem~\ref{tool:menger} gives an $R$--$B$ separator $S$ with $|S|=q$, allowing terminals in $S$. A long cycle in $B$ avoids $S$, since
$r>q$. Its component $M$ in $G-S$ contains no vertex of $R$. Choose a vertex $y$ of $R$ outside
the $q$ attachment vertices. The attachment vertices divide $R$ into $q\ge2$ arcs. Choose one
whose interior misses $y$. Its complementary arc contains all $q$ attachment vertices and $y$,
hence at least $q+1$ vertices outside $M$. By the preceding paragraph an $(\ell+1)$-cycle $C$
contains this arc. Since $|V(C)|=\tau_\ell(G)$, Lemma~\ref{lem:separator-cycle} gives
$|V(C)\setminus V(M)|\le q$, a contradiction.

Thus $q=s$. Every vertex of $R$ is an attachment vertex, so the conclusion about either arc
applies to any prescribed ends. For an edge $e=ab$, the complementary arc $R-e$ lies on the long
cycle constructed through $a',b'$ with $Z=\varnothing$. The second part of
Lemma~\ref{lem:forcing-protect} gives the required $(\ell-1)$-cycle.
\end{proof}

To apply this result to an odd cycle we need to know that a shortest odd cycle is short compared
with $\ell$. The following estimate also controls the lengths of cycles constructed in
Section~\ref{sec:separations}.

\begin{lemma}\label{lem:c-cap}
Suppose $\ell$ is sufficiently large, $G$ is $2$-connected and $\tau_\ell(G)>\ell$. If $C$ is a cycle with $e=\mathfrak{o}(\mathcal L(C))\le\ell/3$,
then $|V(C)|\le2(e+\psi)$.
\end{lemma}
\begin{proof}
Combining transversals of $\mathcal L-C$ and $\mathcal L(C)$ gives $r:=\mathfrak{o}(\mathcal L-C)\ge\tau_\ell(G)-e\ge\ell+1-e$. For large $\ell$ we have $r>\max\{\lceil\ell/2\rceil,\psi+1\}$. Hence $\mathcal L-C$ lies in a single $2$-connected block $B$ of $G-C$. By $2$-connectivity of $G$, there are disjoint paths from
distinct vertices of $C$ to distinct vertices of $B$ with interiors outside $C\cup B$. These paths
and the longer arc between their ends on $C$ form a path between two vertices of $B$ with interior
outside $B$. Its length is at least $|V(C)|/2$ and at least two. Lemma~\ref{lem:outside-path}
therefore gives $|V(C)|/2\le\ell-r+\psi\le e+\psi-1$.
\end{proof}

\begin{corollary}\label{cor:forcing-parity}
For all sufficiently large $\ell$, if $G$ has no two disjoint long cycles and $\tau_\ell(G)>\ell$,
then all long cycles of $G$ lie in a single bipartite block containing an $(\ell+1)$-cycle, $\ell$
is odd, and $\tau_\ell(G)=\ell+1$.
\end{corollary}
\begin{proof}
Lemma~\ref{lem:cycle-block} puts all long cycles of $G$ in a single $2$-connected block $H$, with
$\tau_\ell(H)=\tau_\ell(G)>\ell$. The argument preceding Lemma~\ref{lem:separator-cycle} gives an
$(\ell+1)$-cycle in $H$ and $\tau_\ell(G)=\ell+1$.

Suppose $H$ contains an odd cycle, and take a shortest one $O$. The shorter arc between any two
vertices of $O$ is a shortest path in $H$. Indeed, a shorter path together with the two arcs would
give two closed walks of opposite parities, both shorter than $O$. The odd walk would contain a
shorter odd cycle. Write $O=v_0v_1\cdots v_{2j}v_0$. The subpaths $v_0\cdots v_j$ and
$v_{j+1}\cdots v_{2j}$ cover its vertices and have lengths $j$ and $j-1$, respectively. The second
is a single vertex when $j=1$. Both are shortest paths in $H$. Since every cycle in $\mathcal L(O)$ meets at least one of them, Corollary~\ref{cor:f-geodesic} gives $\mathfrak{o}(\mathcal L(O))\le 2\psi$. Lemma~\ref{lem:c-cap}
in $H$ gives $|V(O)|\le6\psi=o(\ell)$.

Choose $u,v$ dividing $O$ into arcs $L,T$ of lengths $j+1,j$, respectively. For large $\ell$ we
have $|V(O)|\le c_1\ell$. Lemma~\ref{lem:forcing-small} therefore gives an $(\ell+1)$-cycle
containing $L$ and avoiding the internal vertices of $T$. Replace $L$ on this cycle by $T$. The
complementary $u$--$v$ path on the cycle is longer than $T$, since $\ell+1>|V(O)|$. In particular,
if $T$ is the single edge $uv$, that edge is available. The replacement gives a simple cycle of
length $(\ell+1)-(j+1)+j=\ell$, contrary to $\tau_\ell(H)>\ell$.

It follows that $H$ is bipartite. Its $(\ell+1)$-cycle has even length, so $\ell$ is odd.
\end{proof}

\section{Connectivity, order and short linkages}\label{sec:structure}

Suppose that Theorem~\ref{thm:main} has counterexamples for arbitrarily large $\ell$. By
Corollary~\ref{cor:forcing-parity}, we may pass to a sequence with $\ell\to\infty$ in which each
graph $G$ is the $2$-connected bipartite block containing all the long cycles of a counterexample.
Then $\ell$ is odd, $\tau_\ell(G)=\ell+1$, and $G$ contains an $(\ell+1)$-cycle. Write $n=|V(G)|$,
$k=\kappa(G)$ and $\mathcal L$ for the family of long cycles in $G$. All subsequent asymptotic
assertions refer to this sequence or a subsequence. For $S\subseteq V(G)$ with $\mathcal L-S\ne\varnothing$, we call the component of $G-S$ containing all members of $\mathcal L-S$ the \emph{heavy component}.

We will show that $k$ grows faster than every fixed power of $\log n$. This permits us to reserve
highly connected random induced subgraphs for joining paths. Lemma~\ref{lem:sparse-linkage} bounds
the total order needed for prescribed joins in terms of the connectivity and $\ell$. Applying
these bounds to a family of disjoint paths of maximum covered order gives $n=O(\ell+\ell^3/k^2)$
when $k/\sqrt\ell\to\infty$ (Lemma~\ref{lem:sparse-order}). In particular, the case
$k=\Omega(\ell)$ forces $k=\Omega(n)$.

\subsection{Connectivity and order of a counterexample}\label{sec:separations}

Throughout this section, $\psi=\psi(\ell)=o(\ell)$ is as in Corollary~\ref{cor:f-geodesic}.

We need to compare the connectivity $k$ with $\log n$, although our cycle estimates are in terms
of $\ell$. We obtain a lower bound on $k$ from the behaviour of a short cycle at a minimum
separator. For the upper bound on $\log n$, we will apply the Jackson--Wormald theorem to a
spanning subgraph of controlled maximum degree.

\begin{lemma}\label{lem:c-minconnect}
There is an absolute $a>0$ such that $k\ge \ell^a$ for all sufficiently large $\ell$ in the sequence.
\end{lemma}
\begin{proof}
Let $\eta$ be the exponent in Corollary~\ref{cor:f-geodesic}. Suppose on a subsequence that
$k<\ell^{\eta/2}$. Let $S$ be a minimum cut. Since $|S|=k<\tau_\ell(G)$, we have $\mathcal L-S\ne\varnothing$. Let $M$ be the heavy component of $G-S$. Choose an edge $xs$ with $x$ in
another component and $s\in S$. We construct a short cycle containing $xs$ and at least $k-1$
vertices of $S$.

Let $C$ consist of $xs$ and a shortest $x$--$s$ path in $G-xs$, which exists by $2$-connectivity. Every member of $\mathcal L(C)$ either uses $xs$ and contains $x$, or survives in $G-xs$ and meets the shortest path there. Corollary~\ref{cor:f-geodesic} therefore gives $\mathfrak{o}(\mathcal L(C))\le\psi+1$.

While $|S\cap V(C)|<k-1$, choose $z\in S\setminus V(C)$. Mark $x$ and
the vertices of $S$ on $C$, and let $j=1+|S\cap V(C)|<k$ be their number. The fan form of
Theorem~\ref{tool:menger} gives $j$ paths from $z$ to distinct vertices of $C$, disjoint outside
$z$, with interiors outside $C$. On the path $C-xs$ both ends are marked. Its $j$ marks divide it
into $j-1$ closed subpaths between consecutive marks. Assign each fan end to one of these subpaths
containing it. Two ends $c,d$ are assigned to the same one, so the portion between them has no
mark in its interior.

Let $u_1,u_2$ be the first neighbours of $z$ on the two corresponding fan paths. In
\[
H=G-\bigl(\{z\}\cup (V(C)\setminus\{c,d\})\bigr),
\]
their remaining portions give a linkage from $\{u_1,u_2\}$ to $\{c,d\}$. A fan path of length one
supplies a one-vertex path in the linkage. Put $\mathcal D=\mathcal L-(V(C)\cup\{z\})$. If $\mathcal D\ne\varnothing$, it is a bramble in $H$, and Corollary~\ref{cor:f-geodesic} gives a linkage with union $Q$ such that $\mathfrak{o}(\mathcal D(Q))\le2\psi$. If $\mathcal D=\varnothing$, take $Q$ to be the union of the original linkage. The two paths exhaust both two-element end sets. A vertex common to these
sets is the start and end of the same path by disjointness. Adding the two edges at $z$ therefore
gives a simple $c$--$d$ path through $z$ with interior outside $C$, for either pairing. Replace
the portion of $C-xs$ between $c$ and $d$ by this path. The resulting cycle $C'$ contains $xs$, all the old marks, and $z$. Since $\mathcal L(C')\subseteq\mathcal L(C)\cup\mathcal L(\{z\})\cup\mathcal D(Q)$, we have $\mathfrak{o}(\mathcal L(C'))\le\mathfrak{o}(\mathcal L(C))+1+2\psi$.

After at most $k-2$ steps the cycle $C$ contains $xs$ and at least $k-1$ vertices of $S$. The
bound on each step gives $\mathfrak{o}(\mathcal L(C))\le\psi+1+(k-2)(2\psi+1)=O(\ell^{1-\eta/2})=o(\ell)$.
Lemma~\ref{lem:c-cap} gives $|V(C)|=o(\ell)$. Lemma~\ref{lem:forcing-small} now gives an
$(\ell+1)$-cycle $C^*$ containing $C-xs$. Because $|V(C)|<\ell+1$, the complementary $x$--$s$ path
on $C^*$ has an internal vertex $v$ adjacent to $x$ and outside $C$. No neighbour of $x$ lies in
$M$. Hence $x$, the at least $k-1$ vertices of $S$ on $C$, and $v$ are distinct vertices of $C^*$
outside $M$. This contradicts \eqref{eq:separator-cycle} for the cut $S$ and proves
$k\ge\ell^{\eta/2}$ for all sufficiently large $\ell$.
\end{proof}

\begin{lemma}\label{lem:c-local}
For distinct $a,b\in V(G)$, every family of internally disjoint $a$--$b$ paths has at most
$3\ell-4$ members. In particular, $|N(a)\cap N(b)|\le3\ell$.
\end{lemma}
\begin{proof}
Add a vertex $w$ with neighbours $a,b$, and call the resulting graph $H$.
Since $\mathfrak{o}(\mathcal L)=\tau_\ell(G)=\ell+1$, Lemma~\ref{lem:forcing-rooted} applied to $\mathcal L$ gives an $a$--$b$ path of length at least $\ell$. The path $awb$ therefore lies on a long cycle of
$H$. Also $\tau_\ell(H)\ge\tau_\ell(G)=\ell+1$, since the long cycles of $G$ survive in $H$.

Suppose $H$ has no two disjoint long cycles. With $awb$ as the prescribed path,
Theorem~\ref{thm:forcing-length} gives a cycle $Q$ of length $\ell$ or $\ell+1$ containing $awb$.
Every member of $\mathcal L$ meets $Q$ and avoids $w$. Thus $V(Q)\setminus\{w\}$ is a transversal of $\mathcal L$, so $\tau_\ell(G)\le |V(Q)|-1\le\ell$, a contradiction. Thus $H$ has two disjoint long cycles.
Exactly one contains $w$, since otherwise both would lie in $G$. The cycle through $w$ uses both
edges of $awb$. Its complementary $a$--$b$ path $P$ in $G$ has length at least $\ell-2$ and is
disjoint from the other long cycle $D$.

Let $\mathcal P$ be any family of internally disjoint $a$--$b$ paths in $G$. Consider its members
of length at least two that avoid $D$. Each must intersect the interior of $P$, since otherwise
its union with $P$ would be a long cycle disjoint from $D$. For each such member, mark its first
vertex in the interior of $P$ when followed from $a$. The marks are distinct. If there were at
least $\ell-1$ marks, let $u,v$ be the first and last of these along $P$. Then $P[u,v]$ has length
at least $\ell-2$. The initial sections of the two corresponding paths in $\mathcal P$ join $a$ to
$u,v$, have positive length, are disjoint outside $a$, and avoid the interior of $P[u,v]$ by the
definition of the marks. They and $P[u,v]$ form a cycle of length at least $\ell$ disjoint from
$D$. Consequently, at most $\ell-2$ members of $\mathcal P$ of length at least two avoid $D$.

Suppose now that $2\ell-2$ members of $\mathcal P$ intersect $D$, and select exactly this many. On
each selected path, let its first and last vertices in $D$ be the first and last contacts, in the
direction from $a$ to $b$. First contacts on different paths are distinct, as are last contacts.
List the $2\ell-2$ first contacts as $f_1,\ldots,f_{2\ell-2}$ in cyclic order on $D$. Cut
immediately before $f_1$ and immediately before $f_\ell$. The resulting two vertex intervals
partition $V(D)$, with exactly $\ell-1$ first contacts in each. One interval, say $I$, contains at
least $\ell-1$ last contacts. Let $J$ be the other interval.

The subpath along $I$ between its two extreme last contacts has length at least $\ell-2$. Together
with the final sections from those contacts to $b$ on their respective selected paths, it gives a
long cycle through $b$. In the same way, the two extreme first contacts in $J$ and their initial
sections from $a$ give a long cycle through $a$. Each initial or final section has positive length
and has no internal vertex on $D$. Sections from different selected paths have no common internal
vertex. If one selected path supplies a section to each cycle, its first contact lies in $J$ and
its last contact lies in $I$, so the two sections on that path are disjoint. The two cycles are
therefore disjoint, a contradiction.

At most $2\ell-3$ members of $\mathcal P$ intersect $D$. Adding the at most $\ell-2$ members of
length at least two avoiding $D$ and the possible path $ab$ of length one gives $|\mathcal
P|\le3\ell-4$. Every common neighbour of $a,b$ gives a distinct path of length two, which proves
the final assertion.
\end{proof}

\begin{lemma}\label{lem:c-order}
Along the sequence we have $\log n=O((\log \ell)^2)$.
\end{lemma}
\begin{proof}
Let $p$ be the maximum order of a path in $G$, fix an $(\ell+1)$-cycle $C$, and set $H=G-C$. We
first bound paths within a block of $H$. Let $P$ be a nontrivial path in a $2$-connected block.
There is a cycle $K$ through its two ends, by $2$-connectivity. Since $H$ contains no long cycle,
$K$ has fewer than $\ell$ vertices. Consecutive contacts with $K$ divide $P$ into at most
$|V(K)|-1$ subpaths, each with interior outside $K$. Each subpath forms a cycle with the longer of
the two arcs of $K$ between its ends (if the subpath itself is an edge of $K$, the longer arc
avoids that edge). That cycle has length less than $\ell$, so the subpath has length less than
$\ell$. Thus $P$ has order $O(\ell^2)$. The same bound holds for paths consisting of a single
vertex or lying in a bridge block.

A path in $H$ traverses a chain of blocks in the block-cut tree of its component because an
excursion off the chain would repeat a cutvertex. Group the cutvertices between successive blocks
along the path into consecutive triples. For each triple $u,v,w$, the component of $H-\{u,w\}$
containing $v$ is a connected region whose only possible neighbours in the rest of $H$ are $u,w$.
These regions for different triples are disjoint, since in the block-cut tree they lie strictly
between the respective outer cutvertices, including branches attached there. Each region has at
least two neighbours on $C$. Otherwise deleting $u,w$ and its at most one neighbour on $C$ would
separate the vertex $v$ of the region from the remaining vertices of the cycle, contrary to
$k\ge4$ from Lemma~\ref{lem:c-minconnect}. Assign to each region a pair of such neighbours and a
path between them with interior in the region. By Lemma~\ref{lem:c-local}, at most $3\ell$ regions
are assigned to each pair. There are $\binom{\ell+1}{2}$ possible pairs of neighbours on $C$, so
the number of triples is at most $3\ell\binom{\ell+1}{2}$. Each triple accounts for three
cutvertices in the block chain, with at most two cutvertices left over. Thus a path in $H$
traverses $O(\ell^3)$ blocks. Its intersection with each block is a path (leaving and returning
would repeat a cutvertex), so the bound $O(\ell^2)$ per block gives total order $O(\ell^5)$.
Removing the vertices of $C$ from a path of $G$ splits it into at most $\ell+2$ paths in $H$.
Adding back at most $\ell+1$ vertices gives $p=O(\ell^6)$.

We construct a $3$-connected spanning subgraph $F$ of maximum degree $O(\ell p^2)$. Root a
depth-first search tree $T$ of $G$, so every edge has comparable ends in the ancestor order. The
first four levels of $T$ each contain a single vertex. Indeed, if the tree first branches at a
vertex of depth less than three (with the root at depth zero), deleting that vertex and its strict
ancestors separates its child subtrees, since graph edges cannot join incomparable vertices. This
would give a separator of size at most three. A deepest vertex has neighbours only among its
ancestors, so $\delta(G)\ge4$ ensures that these levels exist. Call the four vertices in the first
four levels the core. For each pair $a,b$ of core vertices, choose three distinct neighbours of
$a$ other than $b$, which is possible since $\delta(G)\ge4$. In the $3$-connected graph $G-a$, the
fan form of Theorem~\ref{tool:menger} gives three paths from $b$ to those neighbours, disjoint
outside $b$. Extending them by their distinct last edges to $a$ gives three internally disjoint
paths between $b$ and $a$, also when $a$ and $b$ are adjacent. Include these three paths in $F$
for every pair of core vertices.

Every noncore vertex $u$ has at least four strict ancestors. The same fan theorem in $G$ gives
four paths from $u$ to distinct strict ancestors, disjoint outside $u$. Stop each path at its
first strict ancestor. The four resulting ends remain distinct by disjointness. These interiors
lie in the subtree rooted at $u$, by the comparability of edge ends. Of these four paths, put in
$F$ the three whose ancestor ends are deepest in $T$.

After deletion of at most two vertices, the surviving core vertices remain connected by their
chosen paths, and every surviving noncore vertex has a surviving chosen path to a strict ancestor.
Repetition, with strictly decreasing depth, connects every surviving vertex to the core. Hence $F$
is $3$-connected.

We bound $d_F(v)$ by counting the chosen paths containing $v$.
At most $3p$ chosen paths from noncore vertices contain $v$ internally, since their starting
vertices must be strict ancestors of $v$, and a root-to-vertex tree path has at most $p$ vertices.
If a chosen path from $u$ ends at $v$, let $w$ be the end of the unchosen fourth path at $u$. The
three chosen ends were the deepest ones, so $w$ is a strict ancestor of $v$. The two fan paths
from $u$ to $v,w$ meet only at $u$ and together give a $v$--$w$ path with interior in the subtree
at $u$.

For a fixed depth of $u$ and a fixed $w$, these paths for distinct $u$ are internally disjoint,
since the subtrees rooted at different vertices of the same depth are disjoint. By
Lemma~\ref{lem:c-local}, there are at most $3\ell$ of them. There are at most $p$ possible depths
and at most $p$ possible strict ancestors $w$ of $v$, so at most $3\ell p^2$ chosen paths can end
at $v$. A path contributes at most two edges at $v$. Including the at most three paths starting at
$v$ and the bounded number of paths between core vertices, we obtain maximum degree $d=O(\ell
p^2)$.

Since $F$ is spanning, $|V(F)|=n$. As $F$ is $3$-connected with maximum degree $d=O(\ell p^2)$, Theorem~\ref{tool:jackson-wormald} gives, through any chosen edge of $F$, a cycle of length at least $1+\tfrac12 n^{\log
2/\log(6d^2)}$. Removing any edge of that cycle gives a path in $G$ with exactly as many vertices
as the cycle. Its order is at most $p$, so $n^{\log 2/\log(6d^2)}\le 2(p-1)$. Taking logarithms gives
\[
\log n\le \frac{\log(6d^2)}{\log 2}\log\bigl(2(p-1)\bigr).
\]
The estimates $p=O(\ell^6)$ and $d=O(\ell p^2)$ bound both logarithmic factors on the right by
$O(\log\ell)$. This proves $\log n=O((\log\ell)^2)$. The absolute coefficient in
Theorem~\ref{tool:jackson-wormald} permits $d$ to vary along the sequence.
\end{proof}

\subsection{Short linkages and the order bound}\label{sec:short-links}

We use high connectivity in two ways. First, a highly connected set of sampled vertices lets us
close paths outside the sample into cycles, which bounds the total order of such path families.
Second, to join prescribed pairs at small total cost, we arrange many candidate joins on two
disjoint cycles. One of the cycles has length less than $\ell$, so averaging on that cycle gives
the required linkage. The bound on path families and the common-neighbour bound then give
$n=O(\ell+\ell^3/k^2)$ when $k/\sqrt{\ell}\to\infty$.

By Lemmas~\ref{lem:c-minconnect} and~\ref{lem:c-order}, $k/(\log n)^d\to\infty$ for every fixed $d>0$. We can therefore apply the estimates of Section~\ref{sec:random-sets} both to $G$ and to any $k'$-connected subgraph $J$ for which $k'/\log n\to\infty$. Indeed, $|V(J)|\le n$, so any fixed $p\in(0,1)$ eventually exceeds $c_0\sqrt{\log |V(J)|/k'}$. For a $p$-sample $R$ in $J$, the connectivity bound fails with probability at most $\exp(-\Omega(k'p^2))$, and the probability that $|N_J(v)\cap R|<p d_J(v)/2$ for some $v\in V(J)$ is at most $n\exp(-pk'/8)$. Hence with probability tending to one $\kappa(J[R])=\Omega_p(k')$ and $|N_J(v)\cap R|\ge p d_J(v)/2$ for every $v\in V(J)$. The corresponding bounds for the complementary sample hold simultaneously.

We first use the linkedness conclusion of Theorem~\ref{tool:linked} to close two groups of paths
at the same time. Disjointness of all the prescribed joins is what makes the resulting cycles
disjoint.

\begin{lemma}\label{lem:sparse-closing}
Let $R\subseteq V(G)$ and let $u\ge2$ be an integer. Suppose $\kappa(G[R])\ge22u$ and $|N(v)\cap R|\ge2u$ for every $v\in V(G)\setminus R$. Then any family of at most $u-1$
disjoint paths in $G-R$ has total order less than $2\ell$.
\end{lemma}
\begin{proof}
Suppose that a family of at most $u-1$ disjoint paths in $G-R$ has total order at least $2\ell$.
Orient the paths and list their vertices in path order, one path after another. Divide the list
after its first $\ell$ vertices. This cuts at most one original path into two nonempty subpaths,
and produces two groups, each containing at least $\ell$ vertices. There are at most $u$ subpaths
in total. Call them the pieces.

For every end of every piece, choose a neighbour in $R$, with all choices distinct. A one-vertex
piece has two end occurrences and receives two distinct neighbours. There are at most $2u$ choices
to make, and each end has at least $2u$ neighbours in $R$, so a greedy choice is possible. Order
the pieces in each group cyclically. For each piece, prescribe a pair consisting of the chosen
neighbour at its last vertex and the chosen neighbour at the first vertex of the next piece in the
same group. These are at most $u$ pairs, and all their ends are distinct.

By Theorem~\ref{tool:linked}, the graph $G[R]$ is $u$-linked, so the prescribed pairs can be
joined by disjoint paths in $G[R]$. If fewer than $u$ pairs were prescribed, add arbitrary pairs
of unused vertices before applying linkedness and then discard their paths. Join each piece to the
appropriate linking paths using its two chosen incident edges. The result is a cycle for each
group because the pieces are disjoint, the linking paths are disjoint, and the latter lie entirely
in $R$, which avoids all pieces. The two cycles are disjoint and each contains at least $\ell$
vertices from its pieces, a contradiction.
\end{proof}

\begin{lemma}\label{lem:sparse-linkage}
Let $J$ be a $k'$-connected subgraph of $G$. If $1\le h\le k'/100$, any $h$ prescribed pairs of
vertices of $J$ with all ends distinct can be joined in $J$ by disjoint paths of total order
$O(h+\ell h/k')$, with an absolute constant.
\end{lemma}
\begin{proof}
We use the following consequence of Theorem~\ref{tool:linked}. In a $22r$-connected graph, arrange
$r$ distinct marked vertices into cyclic lists, each of size at least two. There are disjoint
cycles visiting the vertices of each list in the prescribed order. Indeed, choose for every mark
$v$ a neighbour $v'$ outside all the marks, with all these neighbours distinct. This is possible
greedily by the minimum-degree bound. By $r$-linkedness there are disjoint paths joining each $v'$
to the successor of $v$ in its list. The edges $vv'$ complete the required cycles. For a list of
two marks the two added edges are distinct, and the prescribed connections meet only the endpoints
assigned to them. Thus a list of length two also gives a simple cycle.

Write the given pairs as $(a_i,b_i)$ for $1\le i\le h$, and let $Z$ be their $2h$ ends. Put
\[
m=\left\lfloor\frac{k'-2h}{88h}\right\rfloor.
\]
Since $k'\ge100h$, the quantity in the floor is at least one. Its floor is at least half its value,
so $m\ge(k'-2h)/(176h)\ge k'/(180h)$.

Prepare two arrays, each with $m$ columns. For each column and each $i$, mark one neighbour of
$a_i$ and one neighbour of $b_i$ in $J-Z$, choosing all $4mh$ marks distinct. This is possible
since $\delta(J)\ge k'$ and $4mh+2h\le k'$. In each array make one cyclic list of its marks, keeping
the two marks for each entry consecutive and in the order from the neighbour of $a_i$ to the
neighbour of $b_i$. Since $|Z|=2h$, we have $\kappa(J-Z)\ge k'-2h\ge22(4mh)$. The observation
gives two disjoint cycles in $J-Z$ realizing the lists. At least one of these cycles has fewer
than $\ell$ vertices.

On this cycle take the forward arc between the two marks of each entry. These arcs are
vertex-disjoint because each pair of marks is consecutive and the entries have distinct marks. One
of the $m$ columns therefore has arcs of total order less than $\ell/m$. Extending its $h$ arcs by
their incident edges to $a_i,b_i$ gives the prescribed disjoint paths, of total order less than
$2h+\ell/m\le 2h+180\ell h/k'$.
\end{proof}

We shall use a path-packing observation here and in Lemma~\ref{lem:sparse-light}. Given a graph
$J$ and a positive integer $q$, choose at most $q$ disjoint paths whose union $W$ has maximum
order. If a vertex remains outside $W$, there must be $q$ paths, since otherwise we could add a
one-vertex path. Every path of $J-W$ has order at most $|W|/q$, since a longer one could replace a
shortest chosen path and increase the union. In particular, $\delta(H)<|W|/q$ for every nonempty subgraph $H$ of $J-W$, as seen by taking an end of a longest path in $H$.

When $k$ is large relative to $\sqrt \ell$, Lemma~\ref{lem:sparse-closing} and the
common-neighbour bound in Lemma~\ref{lem:c-local} also control $n$.

\begin{lemma}\label{lem:sparse-order}
Along any subsequence with $k/\sqrt{\ell}\to\infty$ we have $n=O(\ell+\ell^3/k^2)$. In particular,
if $k=\Omega(\ell)$ then $n=O(\ell)$.
\end{lemma}
\begin{proof}
Take a $1/2$-sample $R$. By Theorem~\ref{tool:sampling}, $\kappa(G[R])\ge c_0k$ with probability tending to one, for some absolute $c_0>0$. Theorem~\ref{tool:chernoff} and a union bound over $v\in V(G)$ give $|N(v)\cap R|\ge k/3$ and $|N(v)\setminus R|\ge k/3$ for all $v$ with probability tending to one. We may simultaneously require $|V(G)\setminus R|\ge n/3$. Fix such a choice and set $J=G-R$. Then
$|V(J)|\ge n/3$ and $\delta(J)\ge k/3$.

Choose a fixed $\gamma>0$ so small that $22\gamma<c_0$ and $2\gamma<1/3$. For all sufficiently
large $k$, the integer $u=\lfloor\gamma k\rfloor+1$ satisfies $22u\le c_0k$ and $2u\le k/3$.
Lemma~\ref{lem:sparse-closing} therefore implies that every family of at most $\lfloor\gamma
k\rfloor$ disjoint paths in $J$ has total order less than $2\ell$.

Apply the path-packing observation in $J$ with $q=\lfloor\gamma k\rfloor$. Then $|W|<2\ell$. If $J-W$ is empty, then $n\le3|W|<6\ell$. Otherwise, writing $n'=|V(J-W)|$,
repeated deletion of a vertex of degree less than $|W|/q$ shows that $J-W$ has fewer than $n'|W|/q$
edges. Its average degree is at most $2|W|/q=O(\ell/k)=o(k)$, since $k/\sqrt \ell\to\infty$. As
$\delta(J)\ge k/3$, the average number of neighbours in $W$ of a vertex of $J-W$ is at least $k/4$
for large $k$.

Count triples consisting of a vertex in $J-W$ and two of its neighbours in $W$. Each pair in $W$
has at most $3\ell$ common neighbours by Lemma~\ref{lem:c-local}. Convexity of the function
$x\mapsto x(x-1)/2$ gives
\[
n'\binom{k/4}{2}\le\sum_{v\in V(J-W)}\binom{|N_J(v)\cap W|}{2}\le3\ell\binom{|W|}{2}.
\]
Using $|W|<2\ell$ and $k\to\infty$, we obtain $n'=O(\ell^3/k^2)$. Finally,
\[
n\le3|V(J)|=3(|W|+n')=O(\ell+\ell^3/k^2).
\]
If $k=\Omega(\ell)$, the second term is $O(\ell)$ as well.
\end{proof}

\section{Excluding connectivity proportional to the length threshold}\label{sec:dense}

If $k=\Omega(\ell)$, then $k=\Omega(n)$ by Lemma~\ref{lem:sparse-order}. We exploit this density to construct a short path that absorbs two additional
vertices of opposite bipartition classes while preserving both ends.
Proposition~\ref{prop:dense-exclusion} uses that path on an $(\ell-1)$-cycle to rule out this
range of connectivity.

\subsection{An absorbing path in a dense bipartite graph}

To absorb one unused vertex from each class, we replace the middle vertex of each of two short
segments. A switch along a cycle then puts the two displaced vertices back on the path. We
build enough choices of segments into one path to allow this operation for every unused pair.

\begin{lemma}\label{lem:dense-absorb}
Let $H$ be a bipartite graph with classes $A,B$, $n=|V(H)|$ and $\kappa(H)\ge\gamma n$, where $\gamma>0$ is fixed. For all sufficiently large $n$ there is a nontrivial path $P$ with $|V(P)|=O_\gamma(\log n)$ such that, for every $u\in A\setminus V(P)$ and $v\in B\setminus V(P)$, there is a path with the same ends as $P$ and vertex set $V(P)\cup\{u,v\}$. Moreover, $P$ can be chosen with two disjoint subpaths $P_1,P_2$ satisfying $N_H(V(P_i))=V(H)$ for $i=1,2$.
\end{lemma}
\begin{proof}
After deleting $o(n)$ vertices, the graph remains
connected with minimum degree at least $\gamma n/2$ and has diameter $O_\gamma(1)$. On a shortest
path the neighbourhoods of vertices in positions $0,3,6,\ldots$ are pairwise disjoint, since a
common neighbour would yield a shorter path. There are at most $2/\gamma$ such positions, as each
neighbourhood has order at least $\gamma n/2$. In particular, given two vertices $s\in A$ and
$z\in B$, we can find a bounded-length cycle through them avoiding any $o(n)$ forbidden vertices
other than $s,z$. To see this, choose an available neighbour $w\ne z$ of $s$ and take a shortest
$w$--$z$ path avoiding $s$ and the forbidden vertices. Prefix this path by $sw$, so that the first
$s$--$z$ path has an internal vertex. Keep the original forbidden vertices deleted and delete the
internal vertices of this first path as well. The additional deletions have bounded order, so the
diameter estimate still gives a shortest $s$--$z$ path of bounded length. The two paths form the
required cycle, including when $sz$ is an edge.

We next describe a switching operation on such a cycle $C$. Along each $s$--$z$ arc colour the edges alternately blue and red,
starting at $s$ with blue. Both arcs are odd, so both end at $z$ with blue. The red edges form a
perfect matching on $V(C)\setminus\{s,z\}$. The blue components are paths whose internal vertices,
taken together, are exactly $s,z$. If $sz\in E(C)$, one blue path has both as internal vertices.
Otherwise the blue path through $s$ and the blue path through $z$ are distinct. Suppressing these
two vertices gives a second perfect matching. The union of the two matchings is the alternating
cycle obtained by suppressing $s,z$ in $C$, with two parallel edges when $|V(C)|=4$.

Label its $2a$ vertices cyclically as $1,\ldots,2a$, with the edge joining $1$ and $2$ red. Add a
join between $i$ and $2a+2-i$ for each $2\le i\le a$. These joins together with either matching
form a spanning path from $1$ to $a+1$. Intervening subpaths of $H$ will realize the joins. To see
the spanning-path assertion, consider the levels $\{1\},\{2,2a\},\ldots,\{a,a+2\},\{a+1\}$. Each
colour has one edge between each pair of successive levels, and each two-vertex level has a join.
At each intermediate level the edge arriving from the preceding level and the edge leaving for the
next level use different vertices, since they belong to the same matching. The level join connects
them. The resulting traversal visits every vertex exactly once. The assertion also holds for
$a=1$, when no joins are needed.

Prescribe the red edges in their order and orientation on this spanning path. When they occur
successively on a path whose intervening subpaths have interiors outside $C$, these subpaths
realize the joins. If $s,z$ are unused, replace the red edges by the original blue components and
traverse the same joins in the order and orientation of the blue spanning path. This preserves the
ends and inserts exactly $s,z$.

We now show that randomly chosen segments admit the required replacements with probability bounded away from zero. Fix a vertex $u$ and let $X$ be its class. Counting ordered walks of length two starting at $u$
gives $\sum_{y\in X}|N(u)\cap N(y)|=\sum_{b\in N(u)}d(b)\ge\gamma^2 n^2$, with the term $y=u$
included. Put $d_0=\gamma^2/4$. If $|N(u)\cap N(y)|\ge d_0n$ for fewer than $2d_0n$ vertices $y\in X$, then, since each term is at most $n$, the sum is less than $3d_0n^2<\gamma^2n^2$. Thus for large $n$ at least $d_0n$ such vertices $y\ne u$ remain after any $o(n)$ exclusions. Choose a uniform available middle vertex $y$ in that class, then two
distinct uniform available neighbours $b,b'$ of $y$. For any fixed available $u$, even after
$o(n)$ exclusions, there is a probability at least $q=q(\gamma)>0$ that $y\ne u$ and both $b,b'$
are neighbours of $u$. Indeed, first choosing a middle of large codegree has probability bounded
below by a positive constant. Conditional on this choice, at least $d_0n-o(n)$ available
neighbours are common neighbours of $u,y$, so both neighbours can be chosen there with probability
bounded below by another positive constant. Then replacing $byb'$ by $bub'$ releases $y$.

Construct $t=\lceil c_0\log n\rceil$ mutually disjoint lists of segments, excluding all previously
prescribed vertices at each choice. Start each list with two such random segments, with middles
$y_A\in A$ and $y_B\in B$. Choose a bounded-length cycle through $y_A,y_B$ avoiding all vertices
prescribed so far except these two middles. Fix its choice and its ordering by a deterministic
rule. In particular, it avoids the four ends of the sampled segments. Append its red edges in the
prescribed order and orientation. These edges cover all its vertices apart from the two middles,
so all segments are disjoint. Each list prescribes only $O_\gamma(1)$ vertices.

Fix $u\in A$, $v\in B$. As long as neither vertex has been prescribed, each new list, conditional
on the previous choices, has probability at least $q^2$ of either prescribing one of them or
admitting both initial replacements. Expose the first segment. If it prescribes $u$ or $v$, the
list already meets the first alternative. Otherwise the event that replacement by $u$ is possible
has, together with that first alternative, probability at least $q$. On each history that permits
replacement and has prescribed neither vertex, the remaining exclusions still have size $o(n)$, so
the second segment prescribes one of the pair or permits replacement by $v$ with conditional
probability at least $q$. Further choices preserve the two prescribed segments. Let $E_j$ be the
event that neither vertex is prescribed in the first $j$ lists and none of those lists admits both
replacements. On every history in $E_{j-1}$, the preceding argument gives conditional probability
at most $1-q^2$ for $E_j$. Iteration gives $\Pr(E_t)\le(1-q^2)^t$. A union bound over at most
$n^2$ pairs shows that, with probability tending to one, every pair outside the lists admits both
replacements in some list.

The same lists provide the two subpaths required in the last assertion. Split the lists into two
consecutive groups of as nearly equal sizes as possible. For any vertex $v$ and each new list, the
sampled middle vertex in the opposite class is a neighbour of $v$ with conditional probability at
least $\gamma/2$, since only $O_\gamma(\log n)$ vertices have been excluded and $d_H(v)\ge\gamma
n$. This bound still holds given the first segment when the opposite-class middle is sampled
second. The chance that some group misses all neighbours of some vertex is at most
$2n(1-\gamma/2)^{\lfloor t/2\rfloor}$. Choose $c_0$ large enough that both union bounds tend to
zero, and fix lists having both properties.

To form the absorbing path, concatenate all segments in their order and orientation by shortest paths, deleting (i) all
prescribed vertices except the two ends of the current join, and (ii) all internal vertices of
earlier joins. Each new join has bounded length by the diameter estimate, since only
$O_\gamma(\log n)$ vertices are forbidden at any step. Hence the joins have disjoint interiors and
avoid the prescribed segments except at the intended ends. The diameter bound makes the resulting
simple path $P$ of order $O_\gamma(\log n)$. The two consecutive groups span disjoint subpaths of
$P$, each containing a neighbour of every vertex. For $u,v$ outside $P$, use a list admitting both
initial replacements. They insert $u,v$ and release $y_A,y_B$. The two initial replacements
preserve the ends of their segments. Within the remaining interval of this list, all the cycle
vertices other than $y_A,y_B$ occur on the red segments, and the intervening subpaths avoid the
cycle internally. The two released vertices are now unused. Neither $u$ nor $v$ is a vertex of
that cycle, because both were outside $P$ and the two middles originally belonged to $P$. Applying
the cycle construction to the red edges therefore reinserts $y_A,y_B$, preserving the ends and
every other vertex of the interval. The resulting path has the same ends as $P$ and vertex set
$V(P)\cup\{u,v\}$.
\end{proof}

\subsection{The dense case}

We place the absorbing path on an $(\ell-1)$-cycle disjoint from a long cycle $D$. If the two
cycles leave an unused vertex in each class, absorption increases the length of the first cycle
by two. If they leave too few vertices, $D$ is long enough to split into two paths, each of which
can be closed through a different part of the absorbing path.

\begin{proposition}\label{prop:dense-exclusion}
In any sequence of $2$-connected counterexamples as in Section~\ref{sec:structure} with
$\ell\to\infty$, we have $k=o(\ell)$.
\end{proposition}
\begin{proof}
Suppose $k\ge c\ell$ on a subsequence for some fixed $c>0$. Every long cycle uses at least
$(\ell+1)/2$ vertices of each bipartition class. Thus deleting all but $(\ell-1)/2$ vertices of
either class hits every long cycle. Since $\tau_\ell(G)=\ell+1$, each class has at least
$(\ell+1)+(\ell-1)/2=(3\ell+1)/2$ vertices. Lemma~\ref{lem:sparse-order} gives $n=O_c(\ell)$, so
$k\ge\gamma n$ for some fixed $\gamma>0$.

Apply Lemma~\ref{lem:dense-absorb} in $G$ to obtain $P$ with disjoint subpaths $P_1,P_2$ satisfying $N_G(V(P_1))=N_G(V(P_2))=V(G)$. Close $P$ by a shortest path between its
ends after deleting its internal vertices. This path has bounded length by the diameter estimate
in the preceding proof, since $|V(P)|=O_\gamma(\log n)$. Each of the two designated subpaths of
$P$ contains a vertex of each class in order to meet a neighbourhood from each class. Thus $P$ has
at least four vertices, and this closes it into a simple cycle $R$ even when its ends are
adjacent. We have $|V(R)|=o(\ell)$. Choose an edge $e$ of the closing path. By
Lemma~\ref{lem:forcing-small} there are disjoint cycles $C_-,D$ with $R-e\subseteq C_-$,
$|V(C_-)|=\ell-1$ and $|V(D)|\ge\ell+1$. In particular, $P$ is a subpath of $C_-$.

If $|V(D)|\ge2\ell+2$, take $\ell+1$ consecutive vertices of $D$ as the first path and take the
remaining vertices, in their order on $D$, as the second. These two disjoint paths each have order
at least $\ell+1$. Close one through $P_1$ and the other through $P_2$. The two ends of each path
have neighbours in the designated subpath, and the portion between these neighbours, possibly a
single vertex, closes it into a cycle. These two long cycles are disjoint, a contradiction.
Otherwise $|V(D)|\le2\ell$ by parity. The two cycles together use at most $(3\ell-1)/2$ vertices
of each class, leaving an unused vertex of each class. Apply the absorber to this pair and replace
$P$ on $C_-$ by the resulting longer path. This gives an $(\ell+1)$-cycle disjoint from $D$, again
a contradiction.
\end{proof}

\section{A path cover of a minimum-degree neighbourhood}\label{sec:neighbourhood}
We work along the sequence of bipartite counterexamples fixed above. Thus
$k=\kappa(G)\to\infty$, $k=o(\ell)$, and $k/(\log n)^d\to\infty$ for every
fixed $d>0$. We first find a vertex $x$ with $d(x)=k$ by bounding the
components cut off by small separators. We then construct a family of disjoint
paths covering most or all of $N(x)$, together with a reserve for joining the
paths and covering the remaining neighbours. The construction also gives
$n=\Omega(k^2)$ and $k=O(\ell^{3/4})$.

\subsection{Small separators and minimum degree}\label{sec:light}

Fix $0<c<1$ small enough that Lemma~\ref{lem:forcing-small} applies to every cycle of order at most
$c\ell$. The following observation explains why a short cycle through a neighbourhood would contradict
the counterexample assumption.

Suppose $x\in V(R)$ for a cycle $R$ with $|R|\le c\ell$ and $|N(x)\setminus V(R)|\le2$.
Choose an edge $xy$ of $R$. By Lemma~\ref{lem:forcing-small}, an $(\ell+1)$-cycle $C$ contains the path
$R-xy$. Since $|V(C)|>|V(R)|$, the complementary $x$--$y$ path on $C$ has an internal vertex adjacent to
$x$ outside $R$. Since $V(R)\subseteq V(C)$, this gives $|N(x)\setminus V(C)|\le1$. Any long cycle avoiding $V(C)\setminus\{x\}$ would have to meet
$C$ precisely at $x$ and use two distinct neighbours of $x$ outside $C$. It follows that
$V(C)\setminus\{x\}$ is a transversal of size $\ell$, a contradiction. We will use this obstruction to
short cycles throughout the sparse case.

For distinct vertices $u,v$, their \emph{codegree} is $|N(u)\cap N(v)|$. If $u,v\in N(x)$, we say
that $\{u,v\}$ is \emph{poor at $x$} when its codegree is less than $2d(x)$.

\begin{lemma}\label{lem:sparse-poor}
There is a constant $\vartheta>0$ such that, for every vertex $x$ of degree $d\le c\ell/3$, at
least $\vartheta kd$ pairs in $N(x)$ are poor at $x$.
\end{lemma}
\begin{proof}
Suppose otherwise. Passing to a subsequence, choose a vertex $x$ of degree $d\le c\ell/3$ for which the
number of poor pairs in $U=N(x)$ is $o(kd)$. Call a vertex of $U$ exceptional if it belongs to more than
$d/10$ poor pairs, and good otherwise. Let $U_*$ be the set of exceptional vertices. The sum of the
numbers of poor pairs incident with the exceptional vertices is at most twice the total number of poor
pairs. Dividing by $d/10$ gives $|U_*|=o(k)$. Since $d\ge k\to\infty$, choose two distinct good vertices
$e,e'$. We shall construct a path containing every vertex of $U$, with distinct ends in $U$, and close it
through $x$.

Choose a $1/40$-sample $R_0$. Since $k/\log n\to\infty$, the connectivity threshold in
Theorem~\ref{tool:sampling} is satisfied for all large $k$. Theorems~\ref{tool:sampling}
and~\ref{tool:chernoff} give a choice with $\kappa(G[R_0])=\Omega(k)$, $|N(v)\cap R_0|=\Omega(k)$ for every $v\in V(G)$, and $|R_0\cap U|\le d/10$. We may also require that every pair
in $U$ which is not poor has at least $3d/2$ common neighbours outside $R_0$. For this estimate fix $2d$
of the common neighbours of each such pair. The expected number of these outside $R_0$ is $39d/20$, so
the probability that fewer than $3d/2$ survive is $\exp(-\Omega(d))$. A union bound over at most $n^2$
pairs is valid because $d\ge k$ and $k/\log n\to\infty$. Set $R=R_0\setminus(U_*\cup\{e,e',x\})$. These
$o(k)$ deletions preserve connectivity $\Omega(k)$ and leave every vertex with $\Omega(k)$ neighbours in
$R$.

Arrange a placeholder with ends $e,e'$ and the one-vertex paths consisting of the vertices of $U_*$ in a
linear order, with the placeholder first. For every gap between consecutive objects, choose a different
neighbour in $R$ of each of its two ends. An internal one-vertex object uses two different neighbours.
There are $2|U_*|=o(k)$ choices, so they can be made successively. If $U_*\ne\varnothing$,
Lemma~\ref{lem:sparse-linkage}, applied in $G[R]$, joins the $|U_*|$ prescribed pairs by disjoint paths.
Indeed, $|U_*|=o(k)$ is at most one hundredth of $\kappa(G[R])$ for large $k$, and the total order is
$O(|U_*|+\ell |U_*|/k)=o(\ell)$. If $U_*=\varnothing$, no joins are needed. Together with the chosen end
edges, these paths will join the objects into one path once the placeholder is filled.

Let $U_1$ consist of the good vertices not on these joining paths. The vertices $e,e'$ belong to $U_1$,
since they were removed from $R$. Also, $|U_1|\ge d-|U_*|-|R_0\cap U|\ge4d/5$ for all sufficiently large
$d$. Form an auxiliary graph $A$ on $U_1$ in which two vertices are adjacent exactly when their pair is
not poor at $x$. Write $n'=|U_1|$. Each vertex of $A$ has at most $d/10$ nonneighbours among the other
vertices.
Write $t=d/10$. We have $n'>4t+1$ for all sufficiently large $d$. Any two nonadjacent vertices of $A$ have
a common neighbour, since together they miss at most $2t$ of the other vertices. In particular an
$e$--$e'$ path exists. Take a longest path $P$ in $A$ with these prescribed ends. Suppose some vertex $v$
lies outside $P$. If $v$ had two consecutive neighbours on $P$, we could insert $v$ between them and
retain both prescribed ends. Divide the vertices of $P$ into consecutive pairs, leaving its last vertex
unpaired when its order is odd. In each pair at least one vertex is a nonneighbour of $v$, so $\lfloor
|V(P)|/2\rfloor\le t$ and $|V(P)|\le2t+1$. This leaves more than $2t$ vertices of $A$ outside $P$. If
$ab$ is any edge of $P$, at most $2t$ of these vertices are nonneighbours of $a$ or nonneighbours of $b$.
Inserting one of the others between $a$ and $b$ again gives a longer $e$--$e'$ path. This contradiction
proves that $P$ covers $U_1$.

For each edge of this path choose a different common neighbour of its ends in $G-R_0$, also avoiding $x$.
Even after excluding $x$, there are at least $3d/2-1$ choices for each edge and fewer than $d$ edges, so
these choices can be made successively. All chosen vertices lie in the bipartition class opposite $U$.

Inserting these common neighbours gives an $e$--$e'$ path in $G$. Its internal vertices avoid the
previously chosen objects and joining paths because its vertices in $U$ were chosen to avoid them, and
its other vertices lie outside $R_0$ and avoid $x$. It therefore fills the placeholder and gives a path
containing every vertex of $U$, including those used on the joins. Its ends are distinct vertices of $U$.
When $U_*=\varnothing$ they are $e,e'$, and otherwise they belong to the first and last objects. Adding
$x$ and the two edges from $x$ to these ends gives a cycle containing $x$ and all its neighbours. The
cycle has at most $2d+o(\ell)<c\ell$ vertices, contradicting the short-cycle obstruction above.
\end{proof}

Fix $u,v$ with $b=|N(u)\cap N(v)|>0$, and let $X_{uv}$ be the set of vertices at which $\{u,v\}$ is poor. Then $X_{uv}\subseteq N(u)\cap N(v)$ and $d(x)>b/2$ for each $x\in X_{uv}$, so
\begin{equation}\label{eq:sparse-charge}
\sum_{x\in X_{uv}}\frac1{d(x)}\le\frac{2|X_{uv}|}{b}\le2.
\end{equation}

Fix $p\in(0,1)$ and let $H$ be a $p$-sample. With probability tending to one it has the following
two properties simultaneously for every vertex $v$. First,
\begin{equation}\label{eq:sample-degree}
|N_G(v)\cap V(H)|\ge pd(v)/2,
\end{equation}
and second, whenever $d(v)\le c\ell/3$, at least $a_pkd(v)$ pairs poor at $v$ have both ends in $H$,
where $a_p=p^2\vartheta/4$. The first property follows from Theorem~\ref{tool:chernoff}, a union bound
over the vertices, and $k/\log n\to\infty$. For the second, view the poor pairs as edges of a graph on
$N(v)$. By Lemma~\ref{lem:sparse-poor} this graph has at least $\vartheta k d(v)$ edges.
Greedy edge-colouring partitions its edges into at most $2d(v)$ matchings. The matchings with
fewer than $\vartheta k/4$ edges together have at most $\vartheta kd(v)/2$ edges, so the other matchings
contain at least half of all the poor pairs. In any of these other matchings, the number of edges with
both ends sampled is binomial with success probability $p^2$, since the edges are disjoint. With failure
probability $\exp(-\Omega_p(k))$, at least half the expected number survive. A union bound over at most
$2n^2$ matchings proves the second property.

Fix a sample with these properties. For any $D\subseteq V(G)$ with $|D|=o(\ell)$, every $v$ with $|N(v)\cap V(H-D)|\le a_pk/2$ satisfies $d(v)=O_p(|D|+k)=o(\ell)$, by~\eqref{eq:sample-degree} and
$k=o(\ell)$. At most $(a_pk/2)d(v)$ of its sampled poor pairs have an end outside $D$. Consequently at
least $(a_pk/2)d(v)$ sampled poor pairs at $v$ lie entirely in $D$. Give each of these pairs weight
$1/d(v)$ from $v$. Their total weight from $v$ is at least $a_pk/2$, whereas each pair in $D$ receives
weight at most two over all $v$. By~\eqref{eq:sparse-charge}, this gives the uniform bound
\begin{equation}\label{eq:sample-charge}
\left|\left\{v\in V(G): |N_G(v)\cap(V(H)\setminus D)|\le a_pk/2\right\}\right|
\le \frac{4}{a_pk}\binom{|D|}{2}.
\end{equation}
The set $D$ may depend on the sample, since the two simultaneous vertex properties yield the inequality
deterministically for every eligible $D$. For example, for $|D|\le pc\ell/12$ and all sufficiently large
$\ell$, the degree of every counted vertex is at most $2|D|/p+a_pk/p\le c\ell/3$. Thus the estimate holds
simultaneously for every set of size bounded by any specified function $o(\ell)$.

We next bound the number of vertices that a small family of disjoint paths can cover outside the
component containing the long cycles. Let $S\subseteq V(G)$ with $s=|S|=o(\ell)$. A long cycle survives in $G-S$ since $s<\tau_\ell(G)=\ell+1$. Let $M$ be the heavy component of $G-S$, set $A=V(G)\setminus(S\cup V(M))$, and write
$J=G[A\cup S]$. If $\kappa(G[R])=\Omega(k)$ and $|N(v)\cap R|=\Omega(k)$ for every $v\in V(G)$, any family of $o(k)$ disjoint paths in $J-R$ has total order at most $s$.
Otherwise keep an initial subfamily and, if necessary, shorten its last path to obtain total order $s+1$.
Join these paths cyclically through $R$, using distinct neighbours for the end occurrences (two for a
singleton) and Lemma~\ref{lem:sparse-linkage}. If $h=o(k)$ paths were retained, there are $2h$ distinct
neighbours to choose and $h$ pairs to link. Both are permissible since the reserve has connectivity and
neighbourhood sizes bounded below by fixed positive multiples of $k$. The joins in the reserve have total
order $O(h+\ell h/k)=o(\ell)$, avoid the retained paths, and are pairwise disjoint. Call the resulting
cycle $C$. Its order is $s+1+o(\ell)=o(\ell)$. Choose an edge $e$ of a join through $R$. By
Lemma~\ref{lem:forcing-small}, an $(\ell+1)$-cycle contains $C-e$ and hence all $s+1$ selected vertices
outside $M$, contrary to~\eqref{eq:separator-cycle}.

\begin{lemma}\label{lem:sparse-light}
Let $S\subseteq V(G)$ with $k\le s=|S|=o(\min\{\ell,k^2\})$. The heavy component $M$ of $G-S$ satisfies $|V(G-S)\setminus V(M)|=O(s^2/k)$, uniformly over $S$.
\end{lemma}
\begin{proof}
Since $s<\tau_\ell(G)=\ell+1$, $G-S$ has a long cycle and hence a heavy component. Put $A=V(G-S)\setminus V(M)$. We may assume $|A|\ge k$, since $s\ge k$.

Choose a $1/2$-sample $H$ satisfying~\eqref{eq:sample-charge} and $|A\cap V(H)|\ge|A|/3$. For its complement $R=V(G)\setminus V(H)$, also require $\kappa(G[R])=\Omega(k)$ and $|N(v)\cap R|=\Omega(k)$ for every $v\in V(G)$. Here $A$ and $S$ are fixed before taking the sample. The complement is
itself a $1/2$-sample, so Theorems~\ref{tool:sampling} and~\ref{tool:chernoff} give the last two
properties there. Since $|A|\ge k\to\infty$, the required bound on $|A\cap V(H)|$ holds with probability
tending to one as well. A union bound gives all the properties simultaneously. Set $J=H[(A\cup S)\cap
V(H)]$. The preceding separator observation bounds the total order of any $o(k)$ disjoint paths in $J$ by
$s$.

Apply the path-packing observation from Section~\ref{sec:short-links} in $J$ with
$q=\lceil\sqrt{s}\rceil$. Since $s=o(k^2)$, we have $q=o(k)$. By the preceding bound the maximum covered
set $W$ has size at most $s$. If $J-W$ is nonempty, the maximizing family has exactly $q$ paths, as
otherwise we could add an uncovered singleton. A path in $J-W$ longer than a shortest path of the family
could replace it. Thus every path in $J-W$ has order at most $s/q\le\sqrt{s}=o(k)$.

Put $D=(S\cap V(H))\cup W$ and $A'=(A\cap V(H))\setminus W$. Every vertex of $A'$ has all its neighbours
in $H-D$ inside $A'$, since $S$ separates $A$ from $M$. Every nonempty subgraph of $H[A']\subseteq J-W$
has a vertex of degree less than $s/q$, since an end of a longest path in that subgraph has all its
neighbours on the path. If $A'$ is nonempty, counting edges in a deletion order shows that its average
degree is at most $2s/q=o(k)$. Hence at least half its vertices have at most $a_{1/2}k/2$ neighbours in
$H-D$. Since $|D|\le2s=o(\ell)$,~\eqref{eq:sample-charge} gives $|A'|=O(s^2/k)$. This also holds if $A'$
is empty. Thus
\[
|A|/3\le |A\cap V(H)|\le |W|+O(s^2/k)=O(s^2/k),
\]
as required.
\end{proof}

For a separator of order close to $k$, we also need to know which bipartition classes occur
in the other components. If their vertices all lie in one class, each has its entire
neighbourhood in the separator. For a minimum separator this gives a vertex of degree exactly
$k$.

\begin{lemma}\label{lem:c-balanced}
Let $S$ be a separating set with $s=|S|\le5k/4$, let $M$ be the heavy component of $G-S$, and put $A=V(G-S)\setminus V(M)$. Then $|A|<7k/10$ and $A$ lies in one bipartition class. In particular, $\delta(G)=k$.
\end{lemma}
\begin{proof}
Put $a=|A|$ and $J=G[A\cup S]$. Since $k\le s\le5k/4=o(\ell)$,
Lemma~\ref{lem:sparse-light} gives $|V(J)|\le c_0k$ for a fixed $c_0$. Choose a fixed $\rho>0$ with
$2c_0\rho\le1/100$. Theorems~\ref{tool:sampling} and~\ref{tool:chernoff} give a set $R$ with $\kappa(G[R])=\Omega_\rho(k)$, $|N(v)\cap R|=\Omega_\rho(k)$ for every $v\in V(G)$, and $|V(J)\cap R|\le k/100$. Put $H=J-R$ and $d=\lfloor99k/100\rfloor$. All neighbours of a vertex of $A$ lie
in $J$ and at most $k/100$ of them have been removed in $R$, so every vertex of $A\setminus R$ has at
least $d$ neighbours in $H$.

The separator observation preceding Lemma~\ref{lem:sparse-light} applies with this $R$, so $o(k)$
disjoint paths in $H$ have total order at most $s$. We will construct $O(\sqrt{k})$ disjoint paths whose
total order is at least twice the number of selected vertices of $A$ minus $O(\sqrt{k})$.

Choose $B\subseteq A\setminus R$ of size $m=\min\{|A\setminus R|,d\}$. For the two bipartition classes
$X_1,X_2$ of $H$, put $B_i=B\cap X_i$ and $b_i=|B_i|$. Put $H_i=H[B_i\cup(X_{3-i}\setminus B_{3-i})]$. These graphs are disjoint, and $d_{H_i}(v)\ge d-|B_{3-i}|\ge b_i$ for every $v\in B_i$.

In $H_i$, cover $B_i$ by a minimum number $r_i$ of disjoint paths with both ends in $B_i$, allowing
one-vertex paths and the empty cover if $B_i$ is empty. Every such path has one fewer vertex on the
opposite side than on $B_i$, by alternation, so the paths together use exactly $b_i-r_i$ vertices on the
opposite side. Choose one end of each path. Each chosen end has at least $r_i$ unused neighbours, and
ends chosen from different paths have disjoint sets of unused neighbours, since a common neighbour would
join the two paths. Thus $r_i^2\le |V(H_i)|\le c_0k$. The two covers together have $O(\sqrt{k})=o(k)$ paths
and total order $2m-r_1-r_2$. The preceding bound gives
\[
s\ge 2m-2\sqrt{c_0k}.
\]
If $a\ge7k/10$, then $|A\setminus R|\ge69k/100$ and $d\ge69k/100$ for large $k$. Hence
$s\ge(138/100)k-2\sqrt{c_0k}>5k/4$, a contradiction.

We now have $|A\cup S|<7k/10+5k/4<2k$. Two vertices of $A$ in opposite classes would have disjoint
neighbourhoods in this set, each of size at least $k$. Thus $A$ lies in one class. When $S$ is a minimum cut, $A\ne\varnothing$. For $v\in A$ we have $N(v)\subseteq S$ and $k\le d(v)\le|S|=k$, giving $\delta(G)=k$.
\end{proof}

\subsection{Covering the neighbourhood and reserving vertices for the joins}\label{sec:tour}

Choose $x$ with $d(x)=k$ and set $U=N(x)$. Write $A,B$ for the bipartition classes of $G$, with
$U\subseteq A$ and $x\in B$. We will first rule out a $k$-vertex set on the opposite side that is almost
completely joined to $U$. This supplies the missing edges used to build a path cover whose ends have many
unused neighbours.

\begin{lemma}\label{lem:tour-density}
There is a constant $\beta>0$ such that every $k$-set in $B\setminus\{x\}$ misses at least $\beta
k^2$ edges to $U$.
\end{lemma}
\begin{proof}
Suppose instead that, on a subsequence, a set $T'\subseteq B\setminus\{x\}$ of size $k$ misses $o(k^2)$
edges to $U$. Let $\varepsilon\to0$ be such that the number of missing edges is at most
$\varepsilon^2k^2$. From each of $T'$ and $U$ delete the vertices having more than $\varepsilon k$
nonneighbours in the other original set. At most $\varepsilon k$ vertices are deleted from each set. Let
$T$ be the subset of $T'$ that remains, and let $U_*$ be the deleted subset of $U$. Each vertex of $T$
misses at most $\varepsilon k$ vertices of $U\setminus U_*$, and each vertex of $U\setminus U_*$ misses
at most $\varepsilon k$ vertices of $T$.

Call the vertices of $U\setminus U_*$ good. Put $e=|U_*|$, $\Delta=k-|T|$, and
$q=\Delta+\lceil2\varepsilon k\rceil$. All three quantities are $o(k)$. The extra paths leave sufficient
unused common neighbours for greedy joining. We shall construct a path containing every vertex of $U$,
with distinct ends in $U$, and close it through $x$. Let $J=G-(T\cup U_*\cup\{x\})$ and $D=U\setminus
U_*$. Let $r$ be the maximum number of disjoint $D$-paths in $J$.

We claim that $r=\Omega(k)$. Otherwise pass to a subsequence on which $r=o(k)$. By Gallai's theorem
(Theorem~\ref{tool:gallai}) there is a set $X\subseteq V(J)$ of at most $2r$ vertices that meets every
$D$-path in $J$. Every component of $J-X$ contains at most one vertex of $D$. Indeed, if it contained two, a path
in the component between them would yield a $D$-path by taking the segment between two consecutive
contacts with $D$.

Put $S=T\cup U_*\cup\{x\}\cup X$. At least $|D|-|X|=k-o(k)$ vertices of $D$ survive in $G-S=J-X$, all in
different components. In particular $S$ separates $G$. Its order is at most $(1+o(1))k\le5k/4$. Since
$k=o(\ell)$ and $\tau_\ell(G)=\ell+1$, a long cycle survives, and its component contains at most one of
the surviving vertices of $D$. At least $|D|-|X|-1=k-o(k)>7k/10$ vertices therefore lie outside that
component, contrary to Lemma~\ref{lem:c-balanced}. This proves the claim. Choose a family $\mathcal Q$ of
$\Omega(k)$ disjoint $D$-paths with $|\mathcal Q|\le k/8$, discarding excess paths if necessary.

The ends of every path in $\mathcal Q$ are good, so any two such ends have $k-o(k)$ common neighbours in
$T$. The paths avoid $T$. For any two nonempty disjoint groups of these paths, we can arrange each group
in a cyclic order and choose a different common neighbour in $T$ for every pair of consecutive ends.
There are at most $|\mathcal Q|\le k/8$ gaps over both groups, and every gap starts with $k-o(k)$
choices. Each $D$-path has two distinct ends in the same bipartition class, so this also closes a group
consisting of a single path to a cycle. The paths avoid $T$ and all the inserted vertices are distinct,
giving disjoint cycles for the two groups. Thus two groups each having total order at least $\ell$ would
contradict the hypothesis on $G$.

Lemma~\ref{lem:weights}, applied to path orders with $t=\ell$, shows that after discarding a longest path
we have $\Omega(k)$ paths of total order less than $2\ell$. Choose the shortest $q+2e$ of these paths, or
the empty family when $q+2e=0$, and denote their family by $\mathcal Q_0$. Averaging gives total order
$O(\ell(q+2e)/k)=o(\ell)$.

For each $u\in U_*$, choose two vertices of $N(u)\setminus\{x\}$, making all $2e$ choices distinct. This is possible since $\delta(G)\ge k$ and $2e=o(k)$. Assign to these
chosen neighbours $2e$ distinct destinations in $D$. The chosen neighbours lie in $B$ and the
destinations in $A$, so all $4e$ terminals are distinct. Since $|U_*|=e$, we have $\kappa(G-(U_*\cup\{x\}))\ge k-e-1=k-o(k)$. If $e>0$, Lemma~\ref{lem:sparse-linkage} joins the $2e$ prescribed pairs in this
graph with total order $O(e+\ell e/k)=o(\ell)$, since $2e=o(k)$ and $k=o(\ell)$. Adjoin the initial edge
from each vertex of $U_*$ to its chosen neighbour, and stop each resulting path at its first vertex in
$K=(U\setminus U_*)\cup T$. The resulting $2e$ paths have distinct ends in $K$, have no internal vertex
in $K$, and are disjoint except that two start at each vertex of $U_*$. Call these paths arms. If $e=0$,
the family of arms is empty.

Allow the arms to change within the union of their original edges and the edges of the paths of $\mathcal
Q_0$, keeping their initial edges and starts fixed. They must still be disjoint except at a common start,
have distinct ends in $K$, and have interiors outside $K$. Among all such choices, minimize the number of
arm edges outside the paths of $\mathcal Q_0$. Suppose that a path $Q\in\mathcal Q_0$ intersects an arm
but neither end of $Q$ is an arm end. Follow $Q$ from one of its ends to its first contact $z$ with any
arm. Replace the part of that arm after $z$ by this portion of $Q$, traversed towards the chosen end of
$Q$.

The only vertices of $Q$ in $K$ are its ends, and neither is an arm end. Since each arm meets $K$ only at
its end, the contact $z$ is internal to $Q$. It is also internal to the arm because $Q$ avoids its start
in $U_*$ and its end in $K$. The initial edge of the arm is therefore preserved. By the choice of first
contact the replacement segment meets the old arms only at $z$, and its only vertex in $K$ is its new end
in $D$. This end is distinct from every old arm end. The discarded tail went from $z\in V(Q)$ to the old
end outside $Q$. Its first edge leaving $Q$ belongs to no member of $\mathcal Q_0$, since those paths are
vertex-disjoint. The replacement segment uses only edges of $Q$. This contradicts the minimizing choice.
Thus every path of $\mathcal Q_0$ intersecting an arm contains an arm end. There are at most $2e$ such
paths, so we can choose $q$ paths of $\mathcal Q_0$ disjoint from all the arms. The arms and these $q$
paths still have total order $o(\ell)$, since their vertices lie in the union used before the changes.

Extend each arm ending in $T$ by one edge to a different unused vertex of $D$. Only $o(k)$ vertices of
$D$ have already been used. The chosen $D$-paths contain vertices of $D$ only at their ends, and the arms
stop at their first vertex of $K$. Every vertex of $T$ misses only $o(k)$ good vertices, so these
extensions can be chosen successively, also avoiding all the chosen paths and other arms. Each vertex of
$U_*$ now lies on a path with two distinct good ends, obtained from its two arms, and this path uses at
most two vertices of $T$.

Take these $e$ paths, the $q$ chosen $D$-paths, and each vertex of $U$ not yet covered as a one-vertex
path. All these paths are disjoint and cover $U$. Each of the first $e$ paths contains exactly three
vertices of $U$, and each chosen $D$-path contains exactly two. Thus their number is $h=k-q-2e=k-o(k)$.
Since $h=k-o(k)$, there are at least two paths for all large $k$. Order and orient them linearly.
At most $2e$ vertices of $T$ have been used, and each of the
two good ends at a gap misses at most $\varepsilon k$ vertices of $T$. Thus each gap has at least
\[
k-\Delta-2e-2\varepsilon k\ge k-q-2e=h
\]
unused common neighbours in $T$ before any gaps are filled. Choose a different one for each of the $h-1$
gaps. This gives a path containing $U$, with distinct ends in $U$. Closing it through $x$ produces a
cycle of order $o(\ell)+O(k)=o(\ell)$ containing $x$ and all its neighbours, contrary to the observation
at the start of Section~\ref{sec:light}.
\end{proof}

\begin{proposition}\label{prop:tour-order}
For the sequence of bipartite counterexamples under consideration, $n=\Omega(k^2)$.
\end{proposition}
\begin{proof}
We first choose vertices for the final joins. We then construct the cover, bound its number of
paths using disjoint sets of end neighbours, and close it through the reserved vertices.

Take $0<\beta\le1$ from Lemma~\ref{lem:tour-density}, and set
$\alpha=\beta/100$, $\xi=\alpha/10$, $\gamma=(\xi/10)^2$ and $\rho=\gamma/10$. Let $W=\{v\in B\setminus\{x\}:|N(v)\setminus U|\le\gamma k\}$, and call its vertices weak.

First suppose $|W|<k/6$. Set $J=G-(U\cup W\cup\{x\})$ and $U_0=T_0=\varnothing$. To bound the connectivity of $J$, take $Z\subseteq V(J)$
with $|Z|<\gamma k/2$. The set $U\cup W\cup Z$ has fewer than $5k/4$ vertices, and its deletion isolates
$x$. Since $|U\cup W\cup Z|=O(k)=o(\ell)$, the heavy component $M$ of $G-(U\cup W\cup Z)$ exists. Since $x\in B$ lies outside $M$, Lemma~\ref{lem:c-balanced} implies
that every surviving vertex of $A$ lies in $M$. Each surviving nonweak vertex of $B\setminus\{x\}$ has
more than $\gamma k$ neighbours outside $U$, and fewer than $\gamma k/2$ of them were deleted in $Z$.
Such a vertex therefore has a neighbour in $M$. The vertices of $J-Z$ are exactly those left after
deleting $U\cup W\cup Z$ and the isolated vertex $x$. Hence $J-Z=M$ is connected. Thus $J$ has
connectivity $\Omega(k)$.

Now suppose $|W|\ge k/6$. Choose $\lfloor(\alpha+\xi)k\rfloor$ of them as $T_0$.
Each vertex of $T_0$ misses at most $\gamma k$ vertices of $U$, because its degree is at least $k$.
Counting missing edges shows that fewer than $\sqrt\gamma k$ vertices of $U$ miss more than
$\sqrt\gamma|T_0|$ vertices of $T_0$. Choose $\lfloor\alpha k\rfloor$ of the other vertices as $U_0$. Set
$J=G-(U\setminus U_0)$, whose connectivity is at least $|U_0|=\Omega(k)$. Choose two distinct vertices of
$U_0$ as prescribed ends of a path to be constructed later.

In both cases, $|N(v)\cap V(J)|\ge k-k/6-1=\Omega(k)$ for every $v\in A$. Indeed, the
first case deletes fewer than $k/6+1$ vertices of $B$, and the second deletes none.

Fix the choices made so far, and take a $\rho$-sample $R_g$. Since $\kappa(J)=\Omega(k)$ and
$k/\log n\to\infty$, the fixed density $\rho$ satisfies the threshold in Theorem~\ref{tool:sampling} for
both $G$ and $J$. The intersection $R_g\cap V(J)$ is a $\rho$-sample of $J$ because $J$ was fixed first.
With probability tending to one, $G[R_g]$ and $G[R_g\cap V(J)]$ both have connectivity $\Omega(k)$. The
bounds in Theorem~\ref{tool:chernoff} simultaneously ensure that every vertex of $A$ has $\Omega(k)$
neighbours in $R_g\cap V(J)$, every vertex of $G$ has $\Omega(k)$ neighbours in $R_g$, and $R_g$ contains
at most a fraction $2\rho$ of each neighbourhood and of each nonempty set $U_0,T_0$. These simultaneous
choices are possible because all the relevant neighbourhoods and nonempty sets have order $\Omega(k)$ and
$k/\log n\to\infty$.

Let $R$ be obtained from $R_g\cap V(J)$ by removing $x$ and the two prescribed vertices of $U_0$, when
present. For some fixed $\zeta>0$ and all sufficiently large $k$, we have $\kappa(G[R]),\kappa(G[R_g])\ge\zeta k$, $|N(v)\cap R|\ge\zeta k$ for every $v\in A$, and $|N(v)\cap R_g|\ge\zeta k$ for every $v\in V(G)$.
The removal of at most three vertices does not
affect these bounds after decreasing $\zeta$.

We next construct the path cover and its buffers. Put $U'=U\setminus U_0$, $k'=|U'|$ and $B'=B\setminus(R_g\cup T_0\cup\{x\})$. The vertices still to be covered are in $U'$, and $B'$ consists of the available vertices of the opposite class.
For $u\in U'$, we have $|N(u)\setminus R_g|\ge(1-2\rho)k$. Since $|T_0|\le|U_0|+\xi k+1$, this gives $|N(u)\cap B'|\ge k'-\theta k$, where $\theta=\xi+2\rho+2/k$.
Cover $U'$ by as few disjoint paths as possible in the bipartite graph $G[U'\cup B']$, requiring both
ends of every path to lie in $U'$. One-vertex paths are allowed. For any such cover write $Y$ for its
used vertices of $B'$, and call $u\in U'$ rich for that cover if $|N(u)\cap(B'\setminus Y)|\ge\lambda k$, where $\lambda=\alpha$. Among the covers with the fewest paths, choose one maximizing
the number of rich end occurrences, counting a singleton twice. Let $p$ be its number of paths.
Alternation gives $|Y|=k'-p$.

Extend $Y$ to a $k$-set $Y^+\subseteq B\setminus\{x\}$. This is possible because a long cycle has at
least $(\ell+1)/2$ vertices in each bipartition class and $\ell/k\to\infty$. A vertex of $U'$ that is not
rich has at least $k'-(\theta+\lambda)k$ neighbours in $Y$, and hence in $Y^+$. Since $|U_0|\le\alpha k$, at most $\alpha k$ vertices of $U$ lie outside $U'$. For each nonrich $u\in U'$, $|Y^+\setminus N(u)|\le k-k'+(\theta+\lambda)k=|U_0|+(\theta+\lambda)k$. If fewer than $\beta k/4$ vertices of
$U'$ were rich, counting missing edges separately at these two exceptional groups and at the other
vertices of $U'$ would give at most
\[
\bigl(2\alpha+\beta/4+\theta+\lambda+O(1/k)\bigr)k^2<\beta k^2
\]
missing edges between $U$ and $Y^+$, contrary to Lemma~\ref{lem:tour-density}. Thus at least
$\beta k/4$ vertices of $U'$ are rich.

We claim that every end is rich. If an end $u$ were not rich, the lower bound $k'-\theta k$ on its
degree into $B'$ would give
\[
\lambda k>|N(u)\cap(B'\setminus Y)|\ge p-\theta k.
\]
Thus $p<(\theta+\lambda)k$. At most $2p$ rich vertices are ends, so more than $(\theta+\lambda)k$ rich
vertices are internal, since $3(\theta+\lambda)<\beta/4$ for large $k$. Orient the path containing $u$
away from $u$, and orient all other paths arbitrarily. Each internal rich vertex $v$ has a successor
$b\in Y$, and these successors are distinct. Since $|Y|=k'-p$ and $u$ has at least
$k'-(\theta+\lambda)k$ neighbours in $Y$, it misses at most $(\theta+\lambda)k$ vertices of $Y$.
It is therefore adjacent to the successor of some internal rich $v$.

Delete $vb$ and add $ub$. If $v$ lies on the path starting at $u$, cutting $vb$ separates the prefix from
$u$ to $v$ from the suffix starting at $b$. The edge $ub$ rejoins the pieces, with the prefix traversed
backwards and the new end at $v$. If $u$ and $v$ lie on different paths, the part ending at $v$ becomes
one path, while the part starting at $b$ joins the path containing $u$. In both cases $p$ and $Y$ stay
fixed, so richness also stays fixed. One end occurrence of $u$ has been replaced by an occurrence of $v$.
If $u$ was a singleton, its other end occurrence is retained. In either case the number of rich end
occurrences increases, contrary to the choice of the cover.

Ends of different paths have disjoint neighbourhoods in $B'\setminus Y$, since a common neighbour would
join the two paths and contradict the minimality of $p$. For the two end occurrences of any one path,
choose disjoint sets of at least $\lambda k/3$ neighbours each in $B'\setminus Y$. Indeed, choose
$\lceil\lambda k/3\rceil$ neighbours for the first end. Even if every chosen neighbour is also adjacent
to the second end, at least $\lambda k-\lceil\lambda k/3\rceil\ge\lceil\lambda k/3\rceil$ remain there
for large $k$. The same count gives two disjoint sets at a singleton. Call these sets buffers. The $2p$
buffers are pairwise disjoint and avoid $R_g$, $T_0$, and every vertex of the path cover. In particular,
\begin{equation}\label{eq:tour-buffer-order}
n\ge\frac{2\lambda kp}{3}.
\end{equation}
Thus $n=o(k^2)$ on a subsequence would imply $p=o(k)$ there.

We now show how to close any sufficiently small family of paths through the reserved vertices. Choose a fixed $c_2>0$ sufficiently
small in terms of $\zeta$. Let $\mathcal F$ be any family of $1\le h\le c_2k$ disjoint paths covering
$U'$, with ends in $U'$, and avoiding $R\cup U_0\cup T_0\cup\{x\}$. If $U_0\ne\varnothing$, add a
placeholder with the two prescribed ends in $U_0$. Arrange these objects in a linear order. There are at
most $h$ gaps between consecutive objects. For each gap choose a different neighbour in $R$ of each of
its two ends, and prescribe the pair joining those neighbours. A singleton lying between two gaps
contributes separate end occurrences to them. Every end has at least $\zeta k$ neighbours in $R$, so
these choices can be made successively. In particular the at most $2h$ selected neighbours are distinct.
By taking $c_2\le\zeta/100$, Lemma~\ref{lem:sparse-linkage} in $G[R]$ supplies disjoint joining paths of
total order $O(h+\ell h/k)$, with constants independent of $\mathcal F$. If there is only one object, no
joins are needed.

If $U_0=\varnothing$, these joins already give a path containing $U$ with distinct ends in $U$. When
there is only one object, it is not a singleton because it covers $U'=U$ and $k\to\infty$. Now suppose
$U_0\ne\varnothing$. Let $I\subseteq R$ be the union of the paths supplied by
Lemma~\ref{lem:sparse-linkage}, before adjoining their end edges to the ordered objects. Order
$U_0\setminus I$ with the two prescribed ends first and last. Both belong to $U_0\setminus I$ because
they were removed from $R$. Each consecutive pair has at least
\[
(1-2\sqrt\gamma-2\rho)|T_0|>|U_0|
\]
common neighbours in $T_0\setminus R_g$ for large $k$. Indeed, each vertex of $U_0$ misses at most
$\sqrt\gamma|T_0|$ vertices of $T_0$, at most $2\rho|T_0|$ belong to $R_g$, and $|T_0|-|U_0|\ge\xi k-1$
with $(2\sqrt\gamma+2\rho)|T_0|<\xi k/2$. Fill the at most $|U_0|-1$ gaps greedily with distinct such
neighbours. The resulting path fills the placeholder. Its internal vertices avoid the earlier forest,
which avoids $U_0\cup T_0$, and all interiors of the joins, since the new vertices of $U_0$ avoid $I$ and
those of $T_0$ lie outside $R_g$. Every vertex of $U_0$ now lies on this path or on a join.

The completed path contains every vertex of $U$ and has distinct ends in $U$. Adding $x$ and the two
edges to these ends gives the required cycle. The joins use $O(h+\ell h/k)$ vertices, the path through
$U_0$ uses $O(k)$ vertices, and adding $x$ uses one vertex. Consequently there is a fixed constant
$\Gamma>0$ such that the closing construction adds at most $\Gamma(k+\ell h/k)$ vertices to $\mathcal F$.
The sets and constants used here are fixed before $\mathcal F$ is chosen.

Finally, suppose that $n=o(k^2)$ on a subsequence. Since $\lambda>0$ is fixed,
\eqref{eq:tour-buffer-order} gives $p\le3n/(2\lambda k)=o(k)$. Alternation along the covering paths gives
$|Y|=k'-p$, so their total order is $k'+|Y|=2k'-p\le2k=o(\ell)$, where the last estimate uses
$k=o(\ell)$. The path cover satisfies the avoidance requirements. Its vertices in $U'$ lie outside $J$,
while its vertices in $B'$ avoid $R_g\cup T_0\cup\{x\}$. The closing construction therefore gives a cycle
through $x$ and $U$ of order $O(k+\ell p/k)=o(\ell)$, contradicting the observation at the start of
Section~\ref{sec:light}. This proves $n=\Omega(k^2)$.
\end{proof}

We record which choices in the preceding construction depend on the sample. This matters in the
next section, where we join some of the covering paths after the sample has been exposed and
then close the resulting family through the same reserve.

\begin{corollary}\label{cor:cover-reserve}
There are fixed positive constants $\rho,\zeta,\lambda,c_2,\Gamma$ with the following property. For $x$
and $U=N(x)$ as above, one can fix sets $U_0\subsetneq U$ and $T_0\subseteq B\setminus\{x\}$ with
$|T_0|\le k$ before taking a $\rho$-sample $R_g$. Put $U'=U\setminus U_0$. With probability tending to
one, the following hold.
\begin{enumerate}
\item $\kappa(G[R_g])\ge\zeta k$ and $|N(v)\cap R_g|\ge\zeta k$ for every $v\in V(G)$.
\item There are a reserve $R\subseteq R_g$ and a family of disjoint paths of total order at most $2k$
covering $U'$, with ends in $U'$ and avoiding $R\cup U_0\cup T_0\cup\{x\}$. Each end occurrence has a set
of at least $\lambda k/3$ neighbours, called its buffer. The buffers are pairwise disjoint and avoid the
paths, $R_g$, $T_0$ and $x$. A singleton has two end occurrences.
\item Any family of $1\le h\le c_2k$ disjoint paths covering $U'$, having ends in $U'$ and avoiding
$R\cup U_0\cup T_0\cup\{x\}$, can be extended to a cycle through $x$ and $U$ by adding at most
$\Gamma(k+\ell h/k)$ vertices.
\end{enumerate}
The reserve, the initial paths and their buffers can be chosen as functions of $R_g$ alone once the
initial sets have been fixed. Every initial covering path $P$ satisfies $V(P)\cap R_g\subseteq U'$.
\end{corollary}
\begin{proof}
Use the choices in the proof of Proposition~\ref{prop:tour-order}. Choose $J,U_0,T_0$ and, when present,
the prescribed ends in $U_0$ before sampling. The connectivity, degree and intersection conditions in
that construction hold simultaneously with probability tending to one. For each $R_g$ satisfying them,
take the reserve $R$ specified there. Break ties in the selection of the cover and its buffers by a fixed
total order on the choices. The initial paths then depend only on $R_g$, have total order $2|U'|-p\le2k$,
and avoid $R$ since $U'$ lies outside $J$ and $B'$ avoids $R_g$. The construction of the closing
path applies with this same
$R$ to every family satisfying the hypotheses in part~3, including one chosen after $R_g$ has been exposed.
\end{proof}

Combining the order estimates now yields $k=O(\ell^{3/4})$. Otherwise, pass to a subsequence with
$k/\ell^{3/4}\to\infty$. Then $k/\sqrt \ell\to\infty$, so Proposition~\ref{prop:tour-order} and
Lemma~\ref{lem:sparse-order} give
\[
0<c_3\le\frac{n}{k^2}=O\!\left(\frac{\ell}{k^2}+\frac{\ell^3}{k^4}\right)=o(1),
\]
a contradiction.

\section{Joining the cover and completing the proof}\label{sec:layers}

Corollary~\ref{cor:cover-reserve} supplies a path cover of $U'\subseteq N(x)$ and a reserve for
closing it. For a cover of $h\le c_2k$ paths, closing it adds at most $\Gamma(k+\ell h/k)$ vertices. As $k=o(\ell)$, it suffices to reduce $h$ to a sufficiently small fraction of $k$ while
keeping the total order of the enlarged cover a sufficiently small fraction of $\ell$. We obtain both
bounds in Proposition~\ref{prop:tour-finish} by joining paths in successive layers. The joins will
avoid the reserve. Since the paths and the vertices they use are chosen after the random vertex
classes have been exposed, we first prove estimates that hold simultaneously for all the deletion sets
the construction may produce.

\subsection{Random induced subgraphs after vertex deletions}\label{sec:sampling}

Set $m=\lceil\log(2n)\rceil$. By Lemma~\ref{lem:c-minconnect}, $k\ge\ell^a$ for some absolute $a>0$.
Together with $\log n=O((\log\ell)^2)$ from Lemma~\ref{lem:c-order}, this gives $m=O((\log k)^2)$. The
final estimate of Section~\ref{sec:neighbourhood} gives $k=O(\ell^{3/4})$. Consequently $m^d=o(k)$ and
$km^d=o(\ell)$ for every fixed $d>0$.

Fix $p\in(0,1)$. The estimates for a $p$-sample in the next two lemmas are uniform over the specified deletion sets. The first lemma gives a subgraph of large minimum degree in which we
will find small clique models. The second ensures that even after deleting the models and a
separator, a single component contains almost all remaining vertices. Neighbours in this component
will link terminals from opposite sides of a proposed separation.

\begin{lemma}\label{lem:sparse-peel}
There is a constant $c_p>0$ such that a $p$-sample $H$ has the following property with probability
tending to one. For every $F\subseteq V(G)$ with $|F|\le km^2$, repeatedly delete a vertex of degree
less than $c_pk$ from $H-F$ until no such vertex remains, and call the resulting induced subgraph $J$.
Then $|V(H-F)\setminus V(J)|=O_p(km^4)$. Moreover, at most $O_p(km^8)$ vertices $v\in V(G)\setminus(F\cup V(J))$ satisfy $N_G(v)\cap V(J)=\varnothing$.
\end{lemma}
\begin{proof}
Fix a sample satisfying the properties used to obtain~\eqref{eq:sample-charge}, and take $c_p=a_p/20$.
For any permitted $F$, write $Z=V(H-F)\setminus V(J)$. Counting each edge with an end in $Z$ when its
first end is deleted gives at most $c_pk|Z|$ such edges of $H-F$. Hence
\[
\sum_{z\in Z}d_{H-F}(z)\le2c_pk|Z|.
\]
At least half the vertices of $Z$ therefore have degree at most $4c_pk<a_pk/2$ in $H-F$.
Applying~\eqref{eq:sample-charge} with $D=F$ gives $|Z|=O_p(|F|^2/k)=O_p(km^4)$.

Since $|F\cup Z|=O_p(km^4)=o(\ell)$, apply~\eqref{eq:sample-charge} again with $D=F\cup Z$. Every
vertex with no neighbour in $J=H-(F\cup Z)$ satisfies its hypothesis. The bound is $O_p(|F\cup
Z|^2/k)=O_p(km^8)$, proving the second assertion (in fact, even without excluding the vertices of
$F\cup V(J)$). All choices of $F$ are covered by the same sample event.
\end{proof}

The degree bound controls individual components of the subgraph obtained after the deletions. To
obtain one component containing almost all of the sample, we expose additional vertices in independent
stages.

\begin{lemma}\label{lem:sparse-macro}
Let $H$ be a $p$-sample. With probability tending to one, for every $F\subseteq V(G)$ with $|F|\le
km^2$, there is a component $K$ of $H-F$ with $|V(H-F)\setminus V(K)|=O_p(k^{3/2})$.
\end{lemma}
\begin{proof}
We expose the sample in stages. The first stage supplies a core of large minimum degree. Later
independent samples merge its components. We give each component a weight by assigning vertices of the
original graph to the core. A partition of large weight on both sides can then be tested against the
separator estimate in $G$.

Expose $H=G[X_0\cup\cdots\cup X_{j+1}]$ using independent vertex samples, where $j=\lceil3m\rceil+10$,
the density of $X_0$ is $p/2$, and the other densities are $q$, with $(1-p/2)(1-q)^{j+1}=1-p$. Thus
each vertex belongs to the union with probability $p$, independently of the other vertices. For fixed
$p$, the equation gives $q=\Theta_p(1/m)$. Condition on a choice of $X_0$ for which
Lemma~\ref{lem:sparse-peel} holds for every permitted deletion set with sampling density $p/2$. This
event has probability tending to one. The remaining samples are independent of $X_0$ and still have
density $q$.

Fix for now one permitted $F$ and let $J$ be its core in $G[X_0]-F$. Let $D$ consist of $F$, the
peeled vertices, and the vertices outside $F\cup V(J)$ having no neighbour in $J$. The two bounds in
Lemma~\ref{lem:sparse-peel} give $|D|=O_p(km^8)$. The core is nonempty, since otherwise $D=V(G)$,
contradicting $n=\Omega(k^2)$ and $m^8=o(k)$. By construction, $D$ is disjoint from $J$ and every
vertex of $G-D$ outside $J$ has a neighbour in $J$. Define a map $\phi:V(G)\setminus D\to V(J)$ by
assigning each such vertex to a neighbour in $J$ and each vertex of $J$ to itself. Choose the core and
the map by fixed rules depending only on $X_0$ and $F$. Hence $D$ and $\phi$ are fixed during all
later exposures for this $F$.

For $0\le i\le j+1$, put $J_i=G[(X_0\cup\cdots\cup X_i)\setminus D]$.
Every vertex of $J_i$ lies in the same component of $J_i$ as its image under $\phi$, since the image
lies in $J\subseteq J_i$ and is either the vertex itself or its neighbour. Give a component $K$ weight
$|\phi^{-1}(V(K)\cap V(J))|$. The weights sum to $n-|D|$, because the component intersections with $J$
partition $V(J)$. Each component contains a whole component of $J$, which has minimum degree at least
$ak$ for $a=c_{p/2}>0$. Hence each weight is at least $ak$. Adding a sample can merge components but
cannot create one containing no earlier vertex, because every newly sampled vertex outside $D$ is
adjacent to its image in $J$ (or already belongs to $J$). When components merge, their weights add. In
particular, the total weight remains constant.

Set $b=k^{3/2}$ and $s_0=\lceil k^{9/8}\rceil$. Our aim is to leave less than $b$ weight outside one
component. Across any partition with weight at least $b$ on both sides we shall find a matching of
$s_0$ edges. The inequality $s_0^2/k=o(b)$ makes the separator estimate applicable, and $s_0/m^2\gg
km^3$ will give the union bound over deletion sets.

Consider any partition of the components of $J_i$ into two groups of weight at least $b$. Partition
$V(G)\setminus D$ into the two sets whose images in $J$ belong to the respective groups. These sets
have sizes equal to the group weights. We claim there is a matching of $s_0$ edges between them in
$G-D$. Otherwise every maximal matching between the two sets has fewer than $s_0$ edges. Its endpoints
meet every edge between them. Delete those endpoints together with $D$, obtaining a separator of size
$s=O_p(s_0)$ that leaves at least $b-2s_0$ vertices on each side. A separator of size less than $k$ is
impossible by connectivity. Since $|D|=o(s_0)$, $s_0=o(k^2)$, and $k=O(\ell^{3/4})$ gives
$s_0=O(\ell^{27/32})=o(\ell)$, we have $k\le s=o(\min(\ell,k^2))$. Lemma~\ref{lem:sparse-light}
applies and bounds the vertices outside the heavy component by $O_p(s^2/k)=O_p(k^{5/4})=o(b)$. The
heavy component must lie on one side of the separator, so the other side contradicts this bound. This
proves the claim.

If $X_{i+1}$ contains both ends of one matching edge, both ends are in $J_{i+1}$. Each end is equal or
adjacent to its image in $J$, so the edge gives a walk in $J_{i+1}$ between the two images. The edge
therefore joins a component from each of the two groups. Since the matching edges are disjoint, the
events that their two ends are sampled are mutually independent. Conditional on the previous samples,
the probability of failing to merge across this partition is at most
\[
(1-q^2)^{s_0}\le\exp\bigl(-\Omega_p(k^{9/8}/m^2)\bigr).
\]
This estimate holds for every previous history because we choose the matching as a function of that
history before exposing $X_{i+1}$. Different partitions may use edges of the same matching or the same
new sample. We use the bound for each such partition separately and sum their failure probabilities.

We use these matchings to reduce the number of components. Put $h=\lceil b/(ak)\rceil+2=O_p(\sqrt{k})$. In each of the first $j$ steps, when there are $r\ge2h$
components, test every partition with exactly $h$ components on one side. Since both sides contain at
least $h$ components, both weights are at least $hak>b$. Call a test successful if a merger takes
place across that partition. If $h$ old components each stayed separate from all other old components,
choosing these $h$ on one side would give a failed test. Hence after a successful step fewer than $h$
components consist of a single old component, and each other component contains at least two old ones.
Thus the new number is at most $h+(r-h)/2=(r+h)/2$. If $r<2h$, the number cannot increase. Writing
$r'$ for the new count gives $\max\{r'-2h,0\}\le\tfrac12\max\{r-2h,0\}$ on a successful step.
Initially there are at most $n$ components. Since $n/2^j<1$, at most $2h+2$ components remain after
these steps.

In the final step test every partition of these remaining components with both weights at least $b$.
Any partition of the final components with weight at least $b$ on both sides would have been tested as
a partition of the earlier components, with no merger across it. Thus success in every test excludes
such a final partition. The total weight is $n-|D|\ge3b$ for large $k$. If all final components
weighed less than $b$, collecting them until first reaching $b$ would give a group of weight less than
$2b$ and a complement of weight at least $b$, a contradiction. A component of largest weight therefore
has weight at least $b$, and its complement has weight less than $b$.

Every vertex of $J_{j+1}=H-D$ is counted in its component's weight, even though that weight may also
count unsampled vertices. Hence fewer than $b$ vertices of $H-D$ lie outside the component just found.
Restoring the vertices of $H\cap(D\setminus F)$ gives $H-F$. The component containing the one just
found can only grow, and at most $|D|$ extra vertices can lie outside it. The desired defect is thus
at most $b+|D|=O_p(k^{3/2})$.

We finally verify that the estimates hold simultaneously for all permitted deletion sets. There are $n^{O(km^2)}$ choices of $F$ (including vertices outside the sample). For each fixed $F$
there are at most $n^h$ tests in each early step, and at most $2^{2h+2}$ final tests provided the
early steps succeeded. Condition on any successful history when bounding the next step's failure
probability. The union bound within that step uses the conditional estimate above, regardless of which
components and matchings have been determined by the earlier samples. For each fixed $F$, sum first
over the possible first failing steps, then take the union over $F$, still conditional only on the
first-stage choice of $X_0$. For example, a bound before taking logarithms is the number of possible
sets $F$ times
\[
\bigl(jn^h+2^{2h+2}\bigr)(1-q^2)^{s_0}.
\]
The first term in parentheses bounds the number of early tests along each successful history, and the
second bounds the number of tests at the last stage. These are uniform upper bounds at each exposure,
so one can sum the conditional failure probabilities without summing over histories. Using $\log n\le
m$, the failure probability over all $F$ is at most
\[
\exp\bigl(O_p(km^3+\sqrt{k}\,m)-\Omega_p(k^{9/8}/m^2)\bigr)=o(1).
\]
Indeed, the ratio of the negative exponent in magnitude to $km^3$ is of order
$k^{1/8}/m^5=(k/m^{40})^{1/8}\to\infty$. The initial conditioning event also has probability tending
to one. This proves the simultaneous assertion for the entire sample $H$, including deletion sets that
may later be chosen as functions of $H$.
\end{proof}

\subsection{Layered joins and the final cycle}\label{sec:join}

We divide the covering paths into a fixed number of layers and join exits of each layer to entrances
of the next. If all consecutive layers are joined by full matchings, the layered paths form as many
chains as there are paths in one layer. Any paths set aside in forming the layers remain separate. We
must also control the vertices used by the joins. We make the joins outside the full sample $R_g$,
keeping the reserve $R\subseteq R_g$ available for the final closure. The connectivity and
neighbourhood guarantees for $R_g$ allow us to apply Lemma~\ref{lem:sparse-closing} in a bounded
number of groups. Thus every family of at most $k$ disjoint paths outside $R_g$ has total order $O(\ell)$. To select
joins using only a small fraction of this bound, we build a small clique model at each end to
provide many possible terminals and then average over matchings between consecutive layers.

\begin{lemma}\label{lem:tour-local}
For every integer $q\ge2$ there are constants $a_q,b_q>0$ with the following property. Let $D$ be a graph with $|D|\le n$ and $\delta(D)\ge a_q$, and put $m=\lceil\log(2n)\rceil$.
For every vertex $w$ of $D$, the ball of radius $2m$ about $w$ contains a $K_q$ minor whose branches
together have at most $b_qm$ vertices, and one of whose branches contains $w$.
\end{lemma}
\begin{proof}
By the small-minor theorem of Fiorini, Joret, Theis and Wood (Theorem~\ref{tool:small-model}),
sufficiently large average degree (depending only on $q$) guarantees a $K_q$ minor whose branches have
total order $O_q(\log n)$. We first find a subgraph of sufficiently large average degree within
distance $2m$ of $w$.

Write $d=\delta(D)$, and let $B_i$ be the vertex set of the ball of radius $i$ about $w$. Every edge
incident with a vertex of $B_i$ has both ends in $B_{i+1}$. Thus $D[B_{i+1}]$ has at least $d|B_i|/2$
edges. If its average degree is less than $d/2$, then $|B_{i+1}|>2|B_i|$. Since $2^{2m}>n$, these
strict doublings cannot occur for all $0\le i<2m$. Some ball of radius at most $2m$ therefore has
average degree at least $d/2$.

Choose $a_q$ large enough that the cited theorem applies at average degree $a_q/2$. It gives a $K_q$
minor of total order $O_q(m)$ in this ball. Take a shortest path from $w$ to the union of its
branches, of length at most $2m$. Its only contact with the union is its last vertex. Add this path to
the branch it reaches (if $w$ is already in a branch, no addition is needed). This preserves the minor
and keeps all its vertices in the ball of radius $2m$. Choosing $b_q$ to include the at most $2m$
added vertices proves the lemma.
\end{proof}

To bound the total order of the connecting paths, we merge paths inside the branches until the
path-packing bound applies. We then use this bound on the weights of the original paths to choose a
matching.

\begin{lemma}\label{lem:tour-matching}
Let $s,r$ be positive integers, let $Q$ be a graph in which every family of at most $2s$ disjoint
paths has total order at most $b$, and let $0\le d\le rs$ be an integer. Suppose $Q$ contains $2s$
disjoint $K_r$ minors, $s$ red and $s$ blue, with one terminal chosen in each branch. Let $\mathcal P$
be a family of $rs-d$ disjoint paths from red to blue terminals, whose interiors avoid all the
branches. Then at least $s-d$ paths of $\mathcal P$ can be chosen so that their ends belong to
pairwise distinct minors and their total order is at most $b/r$.
\end{lemma}
\begin{proof}
Start with the paths of $\mathcal P$. Whenever two different current paths have ends in the same
minor, join those ends by a path inside their two branches and an edge between these branches.
Initially, each branch containing an end meets the union of the current paths only at its own
terminal. The two branches used in a join contain no other used vertices, and their terminals become
internal vertices of the merged path. Every branch containing a remaining end still meets the paths
only at its own terminal. Both branches used in the join are therefore unavailable for later joins. It
follows that each operation preserves disjointness and every vertex of the original paths, and
decreases the number of paths by one.

At termination a minor containing an end of a remaining path cannot contain an end of another
remaining path. Assign to each remaining path a minor containing one of its ends. These minors are
distinct, so there are at most $2s$ remaining paths. This assignment also works for a path with both
ends in the same minor. The path-packing hypothesis now gives
\[
\sum_{P\in\mathcal P}|V(P)|\le b.
\]

Form a bipartite multigraph on the original red and blue minors, with an edge of weight $|V(P)|$ for
every original path $P\in\mathcal P$. Parallel edges are allowed. Its maximum degree is at most $r$,
because each minor has $r$ terminals and the paths are disjoint. There are exactly $d$ unused
terminals on each side. Pair these red and blue terminals arbitrarily and add the corresponding $d$
dummy edges, of weight zero. The resulting bipartite multigraph is $r$-regular.

There are exactly $s$ vertices on each side, so the multigraph conclusion of Theorem~\ref{tool:hall}
partitions all its edges, with multiplicities, into $r$ perfect matchings. Their total weight is at
most $b$, so one has weight at most $b/r$. At most $d$ of its $s$ edges are dummy edges. Discarding
them leaves at least $s-d$ original edges. The corresponding original paths give the required family,
since each minor is incident with at most one edge of the matching.
\end{proof}

\begin{proposition}\label{prop:tour-finish}
There is no sequence of $2$-connected counterexamples as in Section~\ref{sec:structure} with
$k=o(\ell)$ and $\ell\to\infty$.
\end{proposition}
\begin{proof}
Suppose such a sequence exists. Take a vertex $x$ of degree $k$, let $U=N(x)$, and fix the sets
$U_0,T_0$ and constants $\rho,\zeta,\lambda,c_2,\Gamma$ of Corollary~\ref{cor:cover-reserve}. Put
$U'=U\setminus U_0$. Let $c>0$ be the constant in the short-cycle obstruction of
Section~\ref{sec:light}. Choose $0<\varepsilon<\min\{c_2,c/(6\Gamma)\}$. The closing construction
adds at most $\Gamma(k+\ell h/k)<c\ell/3$ vertices to an eligible forest of $h\le\varepsilon k$ paths
for all large $\ell$, since $k=o(\ell)$. We shall construct such a forest of order less than
$c\ell/3$.

Call $R_g$ admissible when it has all the properties in Corollary~\ref{cor:cover-reserve}. For each
admissible $R_g$, any family of at most $k$ disjoint paths in $G-R_g$ has total order at most $\Xi
\ell$ for a fixed constant $\Xi$. Indeed, $\kappa(G[R_g])\ge\zeta k$ and $|N(v)\cap R_g|\ge\zeta k$ for every $v\in V(G)$. Put $u=\lfloor\zeta
k/44\rfloor$. For large $k$ we have $u\ge2$, $22u\le\zeta k$ and $2u\le\zeta k$. Partition the paths
into a bounded number of groups of at most $u-1$ paths each and apply Lemma~\ref{lem:sparse-closing}
to each group.

Choose an integer $t>2/\varepsilon$ and an integer $r\ge2$ with $r>4t\Xi/c$. We shall put the paths
into $t$ equal layers, apart from fewer than $t$ leftover paths. If there are $s$ paths per layer and
all $s$ joins are made between each pair of consecutive layers, the $ts$ paths form just $s$ chains.
Each missing join leaves one additional chain. To keep the joins disjoint, we use a separate set of
vertices for each of the $t-1$ pairs of consecutive layers. Independently assign each vertex to $R_g$
with probability $\rho$ or to one of $H_1,\ldots,H_{t-1}$ with probability $p=(1-\rho)/(t-1)$ each.
Write $H_i$ also for the graph induced by its assigned vertices.

For each admissible $R_g$, choose the reserve $R$, the initial forest and its buffers as functions of
$R_g$ alone, as in Corollary~\ref{cor:cover-reserve}. Each end occurrence has a buffer of at least
$\lambda k/3$ unused neighbours outside $R_g$, and all these buffers are disjoint. Conditional on
$R_g$, each buffer vertex is assigned independently and uniformly to the other $t-1$ classes. For each
admissible $R_g$, the conditional probability that any buffer has fewer than $\lambda k/(6(t-1))$
vertices in any $H_i$ is at most $2k(t-1)\exp(-\Omega_t(k))$, by Theorem~\ref{tool:chernoff} and a
union bound over at most $2k$ end occurrences and $t-1$ classes. Unconditionally, $R_g$ is admissible
with probability tending to one, and each $H_i$ has the marginal distribution of a $p$-sample, hence
satisfies Lemmas~\ref{lem:sparse-peel} and~\ref{lem:sparse-macro} with probability tending to one.
Taking the union of the failure events gives a partition with all these properties.

We first join paths whose buffers are close. Start with the initial forest, and throughout this step let $F$ consist of all its current vertices
together with $U\cup T_0\cup\{x\}$. Whenever the buffers at ends of two different current paths are
joined by a path of length at most $10m$ in some $H_i-F$, add this path and the two end edges to the
forest. The joining path lies outside the forest, and its buffer vertices are neighbours of the
intended ends. Thus it merges the two paths into a simple path. The unused end occurrences keep their
original buffers, even if some of their buffer vertices have since been used. These vertices are
excluded by $F$. After at most $k$ joins the process stops. The initial forest has order at most $2k$.
Each join adds at most $10m+1$ vertices, and $|U|+|T_0|=O(k)$ by Corollary~\ref{cor:cover-reserve}.
Thus the final forbidden set $F$ has size $O(km)$. Its definition includes the entire current forest,
regardless of the partition classes of its vertices. In every $H_i-F$, the remaining buffers of any
two different forest paths are now at distance greater than $10m$ whenever both are nonempty.

We now divide the remaining paths into layers and construct joins between consecutive layers. Let $b\le k$ be the current number of paths, and write $b=ts+e$ with $0\le e<t$. Set aside $e$ paths,
divide the others into $t$ layers of $s$ paths each, and orient them arbitrarily. The two end
occurrences on a singleton serve as its entrance and exit. If $s=0$, the forest already has fewer than
$t$ paths and no further joins are needed. Otherwise fix $i<t$. The $s$ exits of layer $i$ and the $s$
entrances of layer $i+1$ belong to $2s$ different paths. We shall join at least
$s-O_{p,r}(m^4+\sqrt{k})$ pairs of these ends within $H_i$, adding at most $\Xi \ell/r+O_r(km)$
vertices.

Put $H=H_i$. By Lemma~\ref{lem:sparse-peel}, $H-F$ has an induced subgraph $D$ with $\delta(D)\ge c_pk$ and $|V(H-F)\setminus V(D)|=O_p(km^4)$. A buffer missing $D$ has all of its
$\Omega_t(k)$ vertices in $H$ among those omitted vertices and $F$. Since the buffers are disjoint,
only $O_t(m^4)$ of the designated end occurrences have this problem. Discard these occurrences for
this pair of layers. On the larger side discard just enough further occurrences to leave the same
number $s'\ge s-O_t(m^4)$ on each side. If $s'=0$, then $s=O_t(m^4)$, and the required bound holds
even with no joins. In the remaining argument assume $s'>0$.

For each of the $2s'$ remaining ends $v$, choose a centre $w_v$ in its buffer in $D$. Distinct centres
are more than $10m$ apart in $H-F$, by the stopping rule. Since $r$ is fixed and $\delta(D)\ge
c_pk\to\infty$, the degree hypothesis of Lemma~\ref{lem:tour-local} holds for $q=r+1$ for all large
$k$. That lemma gives a $K_{r+1}$ minor of order $O_r(m)$ inside the ball of radius $2m$ about $w_v$
in $D$. Denote the union of its branches by $W_v$, and label the branch containing $w_v$ as $L_{v,0}$.
Choose one terminal in each of the other $r$ branches. The branch $L_{v,0}$ is reserved for attaching
the forest end to a selected terminal. A vertex shared by two sets $W_v$ would give a path of length
at most $4m$ between their centres in $H-F$, contrary to the stopping rule. The sets $W_v$ are
therefore disjoint. For the same reason the neighbourhoods in $D$ of terminals from different minors
are disjoint, since a common neighbour would give a path of length at most $4m+2$ between the centres.
In particular every terminal has at least $c_pk$ neighbours in $D$.

Colour the exit minors red and the entrance minors blue. Write $T_R,T_B$ for their terminal sets,
$T=T_R\cup T_B$, and $W=\bigcup_v W_v$. Let $S$ be a minimum $T_R$--$T_B$ separator in
$(H-F)-(W\setminus T)$, allowing terminals in $S$. Deleting the $rs'$ red terminals already separates
the two colours, so $|S|\le rs'$. The set $X=F\cup W\cup S$ has size $O_r(km)<km^2$, so
Lemma~\ref{lem:sparse-macro} gives a component $K$ of $H-X$ with $|V(H-X)\setminus V(K)|=O_p(k^{3/2})$. The component estimate holds simultaneously for every allowed deletion set,
including this choice of $X$ determined by $H$. Also $K$ avoids all the models, including their
terminals. Call a minor bad if some terminal has no neighbour in $K$. Choose one such terminal per bad
minor. Their neighbourhoods in $D$ are disjoint, each has size at least $c_pk$, and all lie in
$X\cup(V(H-X)\setminus V(K))$. Since $|X|=O_r(km)$, the size of this containing set is
$O_r(km)+O_p(k^{3/2})$. If there are $f$ bad minors, counting the chosen neighbourhoods gives
\[
f c_p k\le |X|+|V(H-X)\setminus V(K)|=O_r(km)+O_p(k^{3/2}).
\]
It follows that $f=O_{p,r}(m+\sqrt{k})=O_{p,r}(\sqrt{k})$. If terminals outside $S$ survived on good
minors of both colours, their neighbours in $K$ would join them in the graph separated by $S$. Hence
$S$ includes all $r$ terminals on every good minor of one colour. There are at least $s'-f$ good
minors of that colour, so $r(s'-f)\le |S|\le rs'$. As $r$ is fixed, this gives $|S|=rs'-d$ with $0\le
d=O_{p,r}(\sqrt{k})$.

Apply the set version of Theorem~\ref{tool:menger} in $(H-F)-(W\setminus T)$ with end sets $T_R,T_B$.
By the choice of $S$, it gives $rs'-d$ disjoint red--blue paths. Orient each path from red to blue.
Keep the portion from the last red terminal preceding its first blue terminal to that blue terminal.
This retains the number of paths and leaves no internal terminal. Their interiors then avoid $F\cup
W$. The $r$ terminal branches in each model (omitting its reserved branch) form a $K_r$ minor. These
minors and the joining paths lie in $G-R_g$, where every family of at most $2s'\le k$ disjoint paths
has total order at most $\Xi \ell$. Lemma~\ref{lem:tour-matching} supplies at least $s'-d$ paths of
total order at most $\Xi \ell/r$, with all their ends in distinct minors. In each selected model,
extend the selected terminal to its centre using a path in its own branch, an edge to $L_{v,0}$ and a
path in $L_{v,0}$, then add the buffer edge $w_vv$. The selected joining paths have interiors outside
$W$, and at most one terminal is selected per model, so these extensions are disjoint and avoid the
forest except at the intended ends. At each of the at most $2s'$ selected models, the extension uses
at most $|W_v|=O_r(m)$ vertices of that model. Thus these extensions add $O_r(s'm)=O_r(km)$ vertices
in total. Since $s'\ge s-O_t(m^4)$ and $d=O_{p,r}(\sqrt{k})$, this proves both the claimed number of
joins and their cost.

Use these joins for every pair of consecutive layers, keeping the forbidden set $F$ from the start of
the layering step fixed. Their internal vertices lie in the disjoint sets $V(H_i)\setminus F$, so
joins for different pairs of layers meet only at their ends on the forest present at the start of the
layering step, and two joins can use the same end vertex only when that forest path is a singleton
serving as both entrance and exit. In that case its two end occurrences have different buffers, and
the joins lie in different pools. Each forest path has at most one join entering and one leaving.
Contracting each oriented forest path to a vertex gives a graph of indegree and outdegree at most one
in which every join increases the layer index. An undirected cycle in this graph would have one
incoming and one outgoing edge at every vertex and hence would be directed. Strict increase of the
layer index rules this out. As every vertex has undirected degree at most two, the components are
paths, including isolated vertices. Consequently every join reduces the number of forest paths by one
and the resulting number $h$ satisfies
\[
1\le h\le b-(t-1)s+O_{p,r}(m^4+\sqrt{k})
=s+e+O_{p,r}(m^4+\sqrt{k})
\le k/t+o(k)<\varepsilon k.
\]
This estimate also holds when $s=0$. The lower bound follows because the forest still covers the nonempty set $U'$.

The initial forest and all nearby joins use $O(km)$ vertices. The $t-1$ families of joins between
layers use at most $(t-1)\Xi \ell/r+O_{t,r}(km)$ further vertices. Since $km=o(\ell)$ and
$t\Xi/r<c/4$, the final forest has order less than $c\ell/3$. Its ends are original ends in $U'$. The
initial forest avoids $R\cup U_0\cup T_0\cup\{x\}$, and the added vertices lie outside $R_g$ and avoid
$U\cup T_0\cup\{x\}$. The forest still covers $U'$, so Corollary~\ref{cor:cover-reserve} applies since $h<\varepsilon k<c_2k$, and adds at most
$\Gamma(k+\ell h/k)<c\ell/3$ vertices by our choice of $\varepsilon$ and $k=o(\ell)$. The resulting
cycle has order less than $c\ell$ and contains $x$ together with all of $U=N(x)$, contrary to the
short-cycle obstruction of Section~\ref{sec:light}.
\end{proof}

\begin{proof}[Proof of Theorem~\ref{thm:main}]
If counterexamples existed for arbitrarily large $\ell$, Corollary~\ref{cor:forcing-parity} would give
a sequence of $2$-connected bipartite counterexamples with $\tau_\ell(G)=\ell+1$.
Proposition~\ref{prop:dense-exclusion} gives $k=o(\ell)$, and Proposition~\ref{prop:tour-finish}
excludes this sequence.
\end{proof}
\section*{Acknowledgments}
On-Hei Solomon Lo is supported by the Fundamental Research Funds for the Central Universities. Fuhong Ma is supported by the National Natural Science Foundation of China grant~12401458 and the Natural Science Foundation of Shandong Province grant~ZR2024QA239. 

\section*{Declaration of AI assistance}
ChatGPT (OpenAI) was used to assist in exploring proof strategies, checking mathematical arguments, and refining the exposition of this paper. The authors have independently verified all proofs and take full responsibility for the mathematical content of the manuscript.


\begin{thebibliography}{10}

\bibitem{cBBR}
E.~Birmel{\'e}, J.~A. Bondy, and B.~A. Reed.
\newblock The {Erd{\H{o}}s--P{\'o}sa} property for long circuits.
\newblock {\em Combinatorica}, 27(2):135--145, 2007.

\bibitem{BollobasThomasonLinked}
B.~Bollob{\'a}s and A.~Thomason.
\newblock Highly linked graphs.
\newblock {\em Combinatorica}, 16(3):313--320, 1996.

\bibitem{cBondy}
A.~Bondy.
\newblock Beautiful conjectures in graph theory.
\newblock {\em European Journal of Combinatorics}, 37:4--23, 2014.

\bibitem{cBM}
J.~A. Bondy and U.~S.~R. Murty.
\newblock {\em Graph Theory}, volume 244 of {\em Graduate Texts in
  Mathematics}.
\newblock Springer, 2008.

\bibitem{CHGGHK}
K.~Censor-Hillel, M.~Ghaffari, G.~Giakkoupis, B.~Haeupler, and F.~Kuhn.
\newblock Tight bounds on vertex connectivity under vertex sampling.
\newblock In {\em Proceedings of the Twenty-Sixth Annual ACM--SIAM Symposium on
  Discrete Algorithms}, pages 2006--2018. SIAM, 2015.

\bibitem{cEP}
P.~Erd{\H{o}}s and L.~P{\'o}sa.
\newblock On independent circuits contained in a graph.
\newblock {\em Canadian Journal of Mathematics}, 17:347--352, 1965.

\bibitem{cFH}
S.~Fiorini and A.~Herinckx.
\newblock A tighter {Erd{\H{o}}s--P{\'o}sa} function for long cycles.
\newblock {\em Journal of Graph Theory}, 77(2):111--116, 2014.

\bibitem{fFJTW}
S.~Fiorini, G.~Joret, D.~O. Theis, and D.~R. Wood.
\newblock Small minors in dense graphs.
\newblock {\em European Journal of Combinatorics}, 33(6):1226--1245, 2012.

\bibitem{cGallai}
T.~Gallai.
\newblock {Maximum-Minimum S{\"a}tze und verallgemeinerte Faktoren von
  Graphen}.
\newblock {\em Acta Mathematica Academiae Scientiarum Hungaricae}, 12:131--173,
  1961.

\bibitem{fGHOR}
J.~P. Gollin, K.~Hendrey, S.-i. Oum, and B.~Reed.
\newblock Linear bounds on treewidth in terms of excluded planar minors.
\newblock {\em The Electronic Journal of Combinatorics}, 32(4):P4.68, 2025.

\bibitem{fGSTW}
M.~Gorsky, G.~Stamoulis, D.~M. Thilikos, and S.~Wiederrecht.
\newblock Catching rats in {$H$}-minor-free graphs.
\newblock In {\em Proceedings of the 2026 Annual ACM--SIAM Symposium on
  Discrete Algorithms}, pages 4644--4659. SIAM, 2026.

\bibitem{cJW}
B.~Jackson and N.~C. Wormald.
\newblock Longest cycles in {$3$}-connected graphs of bounded maximum degree.
\newblock In R.~S. Rees, editor, {\em Graphs, Matrices, and Designs}, volume
  139 of {\em Lecture Notes in Pure and Applied Mathematics}, pages 237--254.
  Marcel Dekker, 1993.

\bibitem{cJLR}
S.~Janson, T.~{\L}uczak, and A.~Ruci{\'n}ski.
\newblock {\em Random Graphs}.
\newblock John Wiley \& Sons, 2000.

\bibitem{cLovasz}
L.~Lov{\'a}sz.
\newblock On graphs not containing independent circuits.
\newblock {\em Matematikai Lapok}, 16:289--299, 1965.
\newblock In Hungarian.

\bibitem{cMZ}
J.~Ma and C.~Zu.
\newblock Towards a conjecture of {Birmel{\'e}--Bondy--Reed} on the
  {Erd{\H{o}}s--P{\'o}sa} property of long cycles.
\newblock {\em Journal of Graph Theory}, 103(1):148--158, 2023.

\bibitem{cMRS}
D.~Meierling, D.~Rautenbach, and T.~Sasse.
\newblock The {Erd{\H{o}}s--P{\'o}sa} property for long circuits.
\newblock {\em Journal of Graph Theory}, 77(4):251--259, 2014.

\bibitem{cMNSW}
F.~Mousset, A.~Noever, N.~{\v{S}}kori{\'c}, and F.~Weissenberger.
\newblock A tight {Erd{\H{o}}s--P{\'o}sa} function for long cycles.
\newblock {\em Journal of Combinatorial Theory, Series B}, 125:21--32, 2017.

\bibitem{fST}
P.~D. Seymour and R.~Thomas.
\newblock Graph searching and a min-max theorem for tree-width.
\newblock {\em Journal of Combinatorial Theory, Series B}, 58(1):22--33, 1993.

\bibitem{cThomassen}
C.~Thomassen.
\newblock On the presence of disjoint subgraphs of a specified type.
\newblock {\em Journal of Graph Theory}, 12(1):101--111, 1988.

\end{thebibliography}
\end{document}